\documentclass{amsart}
\usepackage[english]{babel}
\usepackage{csquotes}
\usepackage[style=alphabetic,
            isbn=false,
            doi=false,
            url=false,
            backend=bibtex,
            maxnames=5,
            maxalphanames = 5,
            giveninits=true
]{biblatex}
\AtEveryBibitem{\clearlist{language}}
\bibliography{bibliography}
\usepackage{amsmath,amsfonts,amsthm,mathtools, amssymb}
\usepackage{xcolor}
\usepackage{tikz-cd}
\usepackage{hyperref}
\usepackage{aliascnt}
\usepackage{xparse}
\usepackage{tensor}
\usepackage{caption}
\usepackage{longtable}
\usepackage{tabto}
\usepackage{imakeidx}
\usepackage{dsfont}
\usepackage{mathrsfs}

 \RequirePackage{filecontents}
\indexsetup{level=\subsection*,toclevel=\paragraph,headers={ \MakeUppercase{Euler sequence on strata}}{\MakeUppercase{Euler sequence on strata}}, noclearpage,firstpagestyle=headings}
\makeindex[name=graph,title=Graphs and levels,columns=1,columnseprule,options=-s Idx.ist]

\usepackage{tikz}
\usetikzlibrary{matrix,arrows,calc}
\usetikzlibrary{positioning}
\usetikzlibrary{decorations.pathreplacing,decorations.markings,decorations.pathmorphing}
\usetikzlibrary{positioning,arrows,patterns}
\usetikzlibrary{cd}
\usetikzlibrary{intersections}

\tikzset{
	every loop/.style={very thick},
	comp/.style={circle,fill,black,,inner sep=0pt,minimum size=5pt},
	order bottom left/.style={pos=.05,left,font=\tiny},
	order top left/.style={pos=.9,left,font=\tiny},
	order bottom right/.style={pos=.05,right,font=\tiny},
	order top right/.style={pos=.9,right,font=\tiny},
	order node dis/.style={text width=.75cm},
	circled number/.style={circle, draw, inner sep=0pt, minimum size=12pt},
	below left with distance/.style={below left,text height=10pt},
    below right with distance/.style={below right,text height=10pt}
	}

\makeatletter
\ifcsname phantomsection\endcsname
    \newcommand*{\@gobblenexttocentry}[9]{}
\else
    \newcommand*{\@gobblenexttocentry}[4]{}
\fi
\newcommand*{\addsubsection}{%
    \addtocontents{toc}{\protect\@gobblenexttocentry}%
    \subsection*}
\makeatother

\begin{document}

\def\subsectionautorefname{Section}
\def\subsubsectionautorefname{Section}
\def\sectionautorefname{Section}
\def\equationautorefname~#1\null{(#1)\null}

\newcommand{\mynewtheorem}[4]{
  \if\relax\detokenize{#3}\relax 
    \if\relax\detokenize{#4}\relax 
      \newtheorem{#1}{#2}
    \else
      \newtheorem{#1}{#2}[#4]
    \fi
  \else
    \newaliascnt{#1}{#3}
    \newtheorem{#1}[#1]{#2}
    \aliascntresetthe{#1}
  \fi
  \expandafter\def\csname #1autorefname\endcsname{#2}
}

\mynewtheorem{theorem}{Theorem}{}{section}
\mynewtheorem{lemma}{Lemma}{theorem}{}
\mynewtheorem{rem}{Remark}{lemma}{}
\mynewtheorem{prop}{Proposition}{lemma}{}
\mynewtheorem{cor}{Corollary}{lemma}{}
\mynewtheorem{definition}{Definition}{lemma}{}
\mynewtheorem{question}{Question}{lemma}{}
\mynewtheorem{assumption}{Assumption}{lemma}{}
\mynewtheorem{example}{Example}{lemma}{}


\def\defbb#1{\expandafter\def\csname b#1\endcsname{\mathbb{#1}}}
\def\defcal#1{\expandafter\def\csname c#1\endcsname{\mathcal{#1}}}
\def\deffrak#1{\expandafter\def\csname frak#1\endcsname{\mathfrak{#1}}}
\def\defop#1{\expandafter\def\csname#1\endcsname{\operatorname{#1}}}
\def\defbf#1{\expandafter\def\csname b#1\endcsname{\mathbf{#1}}}

\makeatletter
\def\defcals#1{\@defcals#1\@nil}
\def\@defcals#1{\ifx#1\@nil\else\defcal{#1}\expandafter\@defcals\fi}
\def\deffraks#1{\@deffraks#1\@nil}
\def\@deffraks#1{\ifx#1\@nil\else\deffrak{#1}\expandafter\@deffraks\fi}
\def\defbbs#1{\@defbbs#1\@nil}
\def\@defbbs#1{\ifx#1\@nil\else\defbb{#1}\expandafter\@defbbs\fi}
\def\defbfs#1{\@defbfs#1\@nil}
\def\@defbfs#1{\ifx#1\@nil\else\defbf{#1}\expandafter\@defbfs\fi}
\def\defops#1{\@defops#1,\@nil}
\def\@defops#1,#2\@nil{\if\relax#1\relax\else\defop{#1}\fi\if\relax#2\relax\else\expandafter\@defops#2\@nil\fi}
\makeatother

\defbbs{ZHQCNPAKLRVWG}
\defcals{ABCDOPGQMNXYLSTRAEHWZKFIL}
\deffraks{apijklmnopqueRC}
\defops{IVC, PGL,SL,mod,Spec,Re,Gal,Tr,End,GL,Hom,PSL,H,div,Aut,rk,Mod,R,T,Tr,Mat,Vol,MV,Res,vol,Z,diag,Hyp,hyp,hl,ord,Im,ev,U,dev,c,CH,fin,pr,Pic,lcm,ch,td,LG,id,Sym,Aut,Log,tw,Ch,vp,stat,ver,Fix,asc,Sch,All,Conn,sq,Wall,Type,np,sun,conv,KP}
\defbfs{uvzwp} 

\def\ep{\varepsilon}
\def\ve{\varepsilon}
\def\abs#1{\lvert#1\rvert}
\def\dd{\mathrm{d}}
\def\WP{\mathrm{WP}}
\def\inj{\hookrightarrow}
\def\eq{=}

\def\i{\mathrm{i}}
\def\e{\mathrm{e}}
\def\st{\mathrm{st}}
\def\ct{\mathrm{ct}}
\def\ab{\mathrm{ab}}
\def\na{\mathrm{na}}
\def\red{\mathrm{red}}
\def\SStar{\mathrm{SStar}}
\def\SF{\mathrm{SF}}
\def\SSStar{\mathrm{SSStar}}

\def\uC{\underline{\bC}}
\def\ol{\overline}
  
\def\Vrel{\bV^{\mathrm{rel}}}
\def\Wrel{\bW^{\mathrm{rel}}}
\def\twolev{\mathrm{LG_1(B)}}

\def\be{\begin{equation}}   \def\ee{\end{equation}}     \def\bes{\begin{equation*}}    \def\ees{\end{equation*}}
\def\ba{\be\begin{aligned}} \def\ea{\end{aligned}\ee}   \def\bas{\bes\begin{aligned}}  \def\eas{\end{aligned}\ees}
\def\={\;=\;}  \def\+{\,+\,} \def\m{\,-\,}

\newcommand*{\proj}{\mathbb{P}}
\newcommand{\barmoduli}[1][g]{{\overline{\mathcal M}}_{#1}}
\newcommand{\moduli}[1][g]{{\mathcal M}_{#1}}
\newcommand{\omoduli}[1][g]{{\Omega\mathcal M}_{#1}}
\newcommand{\komoduli}[1][g]{{\Omega\mathcal M}^{\otimes k}_{#1}}
\newcommand{\modulin}[1][g,n]{{\mathcal M}_{#1}}
\newcommand{\omodulin}[1][g,n]{{\Omega\mathcal M}_{#1}}
\newcommand{\zomoduli}[1][]{{\mathcal H}_{#1}}
\newcommand{\barzomoduli}[1][]{{\overline{\mathcal H}_{#1}}}
\newcommand{\pomoduli}[1][g]{{\proj\Omega\mathcal M}_{#1}}
\newcommand{\pomodulin}[1][g,n]{{\proj\Omega\mathcal M}_{#1}}
\newcommand{\pobarmoduli}[1][g]{{\proj\Omega\overline{\mathcal M}}_{#1}}
\newcommand{\pobarmodulin}[1][g,n]{{\proj\Omega\overline{\mathcal M}}_{#1}}
\newcommand{\potmoduli}[1][g]{\proj\Omega\tilde{\mathcal{M}}_{#1}}
\newcommand{\obarmoduli}[1][g]{{\Omega\overline{\mathcal M}}_{#1}}
\newcommand{\obarmodulio}[1][g]{{\Omega\overline{\mathcal M}}_{#1}^{0}}
\newcommand{\otmoduli}[1][g]{\Omega\tilde{\mathcal{M}}_{#1}}
\newcommand{\pom}[1][g]{\proj\Omega{\mathcal M}_{#1}}
\newcommand{\pobarm}[1][g]{\proj\Omega\overline{\mathcal M}_{#1}}
\newcommand{\pobarmn}[1][g,n]{\proj\Omega\overline{\mathcal M}_{#1}}
\newcommand{\princbound}{\partial\mathcal{H}}
\newcommand{\omoduliinc}[2][g,n]{{\Omega\mathcal M}_{#1}^{{\rm inc}}(#2)}
\newcommand{\obarmoduliinc}[2][g,n]{{\Omega\overline{\mathcal M}}_{#1}^{{\rm inc}}(#2)}
\newcommand{\pobarmoduliinc}[2][g,n]{{\proj\Omega\overline{\mathcal M}}_{#1}^{{\rm inc}}(#2)}
\newcommand{\otildemoduliinc}[2][g,n]{{\Omega\widetilde{\mathcal M}}_{#1}^{{\rm inc}}(#2)}
\newcommand{\potildemoduliinc}[2][g,n]{{\proj\Omega\widetilde{\mathcal M}}_{#1}^{{\rm inc}}(#2)}
\newcommand{\omoduliincp}[2][g,\lbrace n \rbrace]{{\Omega\mathcal M}_{#1}^{{\rm inc}}(#2)}
\newcommand{\obarmoduliincp}[2][g,\lbrace n \rbrace]{{\Omega\overline{\mathcal M}}_{#1}^{{\rm inc}}(#2)}
\newcommand{\obarmodulin}[1][g,n]{{\Omega\overline{\mathcal M}}_{#1}}
\newcommand{\LTH}[1][g,n]{{K \overline{\mathcal M}}_{#1}}
\newcommand{\PLS}[1][g,n]{{\bP\Xi \mathcal M}_{#1}}

\DeclareDocumentCommand{\LMS}{ O{\mu} O{g,n} O{}}{\Xi\overline{\mathcal{M}}^{#3}_{#2}(#1)}
\DeclareDocumentCommand{\Romod}{ O{\mu} O{g,n} O{}}{\Omega\mathcal{M}^{#3}_{#2}(#1)}

\newcommand*{\Tw}[1][\Lambda]{\mathrm{Tw}_{#1}}  
\newcommand*{\sTw}[1][\Lambda]{\mathrm{Tw}_{#1}^s}  

\newcommand{\bfa}{{\bf a}}
\newcommand{\bfb}{{\bf b}}
\newcommand{\bfB}{{\bf B}}
\newcommand{\bfd}{{\bf d}}
\newcommand{\bfe}{{\bf e}}
\newcommand{\bff}{{\bf f}}
\newcommand{\bfg}{{\bf g}}
\newcommand{\bfh}{{\bf h}}
\newcommand{\bfj}{{\bf j}}
\newcommand{\bfm}{{\bf m}}
\newcommand{\bfn}{{\bf n}}
\newcommand{\bfp}{{\bf p}}
\newcommand{\bfq}{{\bf q}}
\newcommand{\bfr}{{\bf r}}
\newcommand{\bfs}{{\bf s}}
\newcommand{\bft}{{\bf t}}
\newcommand{\bfT}{{\bf T}}
\newcommand{\bfP}{{\bf P}}
\newcommand{\bfR}{{\bf R}}
\newcommand{\bfU}{{\bf U}}
\newcommand{\bfu}{{\bf u}}
\newcommand{\bfw}{{\bf w}}
\newcommand{\bfx}{{\bf x}}
\newcommand{\bfy}{{\bf y}}
\newcommand{\bfz}{{\bf z}}

\newcommand{\bfl}{{\boldsymbol{\ell}}}
\newcommand{\bfmu}{{\boldsymbol{\mu}}}
\newcommand{\bfeta}{{\boldsymbol{\eta}}}
\newcommand{\bftau}{{\boldsymbol{\tau}}}
\newcommand{\bfomega}{{\boldsymbol{\omega}}}
\newcommand{\bfsigma}{{\boldsymbol{\sigma}}}
\newcommand{\bfalpha}{{\boldsymbol{\alpha}}}
\newcommand{\bfbeta}{{\boldsymbol{\beta}}}
\newcommand{\bfdelta}{{\boldsymbol{\delta}}}
\newcommand{\bfzeta}{{\boldsymbol{\zeta}}}
\newcommand{\bfrho}{{\boldsymbol{\rho}}}
\newcommand{\bfvarepsilon}{{\boldsymbol{\varepsilon}}}
\newcommand{\bfnu}{{\boldsymbol{\nu}}}

\newcommand{\wh}{\widehat}
\newcommand{\wt}{\widetilde}

\newcommand{\ps}{\mathrm{ps}}  
\newcommand{\Ecut}{E_{\rm cut}}
\newcommand{\tdpm}[1][{\Gamma}]{\mathfrak{W}_{\operatorname{pm}}(#1)}
\newcommand{\tdps}[1][{\Gamma}]{\mathfrak{W}_{\operatorname{ps}}(#1)}

\newlength{\halfbls}\setlength{\halfbls}{.5\baselineskip}

\newcommand*{\Teichmuller}{Teich\-m\"uller\xspace}

\newcommand{\bd}[1]{{\mathbf{#1}}}
\newcommand{\cat}[1]{\bd{#1}}
\DeclareDocumentCommand{\MSmu}{ O{\mu} }{\mathcal{MS}_{#1}}
\DeclareDocumentCommand{\MS}{ O{\mu} }{\mathcal{MS}}
\DeclareDocumentCommand{\GMSmu}{ O{\mu} }{\mathcal{GMS}_{#1}}
\DeclareDocumentCommand{\GMS}{ O{\mu} }{\mathcal{GMS}}
\def\GRC{\mathrm{GRC}}
\def\DRL{\mathsf{DRL}}
\def\DR{\mathsf{DR}}
\def\logDR{\mathsf{logDR}}
\def\rel{\mathrm{rel}}
\newcommand{\trop}{\mathsf{trop}}

\newcommand{\Picabs}{\mathfrak{Pic}}
\newcommand{\Picrel}{\on{Pic}}

\newcommand{\ghost}{\overline{\mathsf{M}}}
\newcommand{\M}{\mathsf{M}}
\newcommand{\ul}[1]{{\underline{#1}}}

\newcommand{\kernel}{\operatorname{ker}}
\newcommand{\coker}{\operatorname{coker}}



\title[KdV for completed Masur-Veech volumes]{KdV for completed Masur-Veech volumes \\ and the  ADGZZ large genus conjecture \\ for REL Zero}

\begin{abstract}
  We prove that the generating series of completed quadratic Masur-Veech volumes with odd orders of zeros are the log of a tau-function for the KdV hierarchy. As a consequence we give a proof of the Aggarwal-Delecroix-Goujard-Zograf-Zorich conjecture for the large genus limits of (completed and usual) Masur-Veech volumes.
  \par
The proof relies on the identification of volumes with top Chiodo classes. We moreover show the monomiality in the auxiliary spin parameter, a full wall-crossing formula and a closed formula in the all-but-one-negative chamber for those top Chiodo classes.
\par
Key for large genus asymptotics are two ways to express tau-functions as regularized matrix determinants together with the rapid growth of the volumes.
  \end{abstract}

\author{Martin M\"oller}
\thanks{Research is supported  
  by the DFG-project MO 1884/3-1 and the Collaborative Research Centre
TRR 326 ``Geometry and Arithmetic of Uniformized Structures.''}
\address{
Institut f\"ur Mathematik, Goethe--Universit\"at Frankfurt,
Robert-Mayer-Str. 6--8,
60325 Frankfurt am Main, Germany
}
\email{moeller@math.uni-frankfurt.de}

\author{Miguel Prado}
\email{prado@math.uni-frankfurt.de}

\maketitle

\tableofcontents


\section{Introduction}
\label{sec:introduction}

The goal of this paper is to prove conjectures on large genus limits of Masur-Veech volumes of strata of quadratic differentials. Our proof relies on properties of Chiodo classes and their dependence on the weighting parameter~$r$. The link between these two worlds is the space of generalized multi-scale $k$-differentials, and completed volumes on them. The key result is that these completed volumes are coefficients of a $\tau$-function for the KdV hierarchy. We will now introduce these concepts, aiming at the case $k=2$ for volumes, but proving the structure results for Chiodo classes for any~$k$, in particular also for $k<0$.
\par
\medskip
\paragraph{\textbf{Masur-Veech volumes and their large genus limits}} Throughout
we let $\mu =(m_1,\ldots,m_n)$ be the \emph{type} of a $k$-differential on a curve of genus~$g$ with $n$~marked points, that is, $m_i \in \bZ$ with $\sum_i m_i =k(2g-2)$ for $k \in \bZ$. Our main interest is in the moduli space of projectivized $k$-differentials $\bP \komoduli[g,n](\mu)$ with zeros and poles of orders prescribed by $\mu$. For the case of abelian and quadratic differentials, i.e. for $k=1$ or $k=2$ and all $m_i > -k$ this space carries a finite volume form, the Masur-Veech volume, which is a key quantity for application in the dynamics of the Teichmüller geodesic flow. Efficiently computing this quantity, in particular in a way that allows one to control the large genus asymptotics, has been a long-term challenge, driven e.g.\ by recent work on random and large genus surfaces, see \cite{MRR,DGZZrandom,DGZZmeanderhigher}.
\par
For abelian differentials the first effective formula was given in the case of strata with a single zero $\mu=(2g-2)$, the case of no relative periods (or \emph{REL zero}) by Sauvaget \cite{SauvagetMinimal}. It was complemented by recursion formulas reducing to lower REL to establish generating series of volumes and large genus limits in \cite{CMSZ, SauvagetLarge} for any stratum of abelian differentials. These papers rely on the interplay between intersection theory and properties of quasimodular forms. See also \cite{Agg20} for an alternative approach using direct estimates of Eskin-Okounkov's counting \cite{EO01} of square-tiled surfaces.
\par
For quadratic differentials there is a similar conjecture by Aggarwal-Delecroix-Goujard-Zograf-Zorich \cite{ADGZZconj} stating a uniform limit as $(g,n)$ grows. The main goal of this paper is to prove this ADGZZ-conjecture in the case REL zero, which for quadratic differentials is the large regime of types with odd order zeros only. Previously, the large genus limit was only proven for the principal strata $\mu = (1^{4g-4+n},-1^n)$ by Aggarwal \cite{Agg21} using completely different techniques, namely the \cite{DGZZrandom}-reduction to sums of psi-class intersection numbers (i.e.\ Witten--Kontse\-vich's correlators) and a fine analysis of their asymptotics. 
For limits as the number~$n$ of marked points grows while fixing~$g$ see also \cite{CMSprincipal,RZmanysimple}.
\par
\medskip
\paragraph{\textbf{The double ramification cycles and completed volumes}} The space of generalized multi-scale differentials $\GMS_\mu$ (also called the DR-locus e.g.\ in \cite{ChiodoHolmes}) is the locus inside the rubber moduli space $\bP\cat{Rub}$ where the twisted relative $k$-canonical bundle
\be
\cL \,:= \, \cL_\mu \,:= \,\omega_{\rel}^{\otimes k}\bigl(-\sum_{i=1}^n m_i z_i\bigr)
\ee
on the universal curve with sections~$z_i$ becomes trivial. Here $p: \bP\cat{Rub} \to \barmoduli$ is a log blowup of the boundary, Marcus--Wise' stack of (projectivized) rubber curves \cite{MarcusWiselog}. The space~$\GMS_\mu$ contains a compactification of $\bP \komoduli[g,n](\mu)$, but also other components that lie entirely of the boundary of $\moduli[g,n]$.
\par
In \cite{MPcomplete} we introduced the \emph{completed volume} $\ol{\vol}(\mu)$ of quadratic differential strata with REL zero and showed that it agrees with an object introduced in \cite{DGY} using ribbon graphs and counting via Kontsevich polynomials that bears the same name. It is defined as the intersection
\be \label{eq:completedvol}
\ol{\vol}(\mu) \= \int_{\barmoduli[g,n]} p_*(\logDR_\cL \cdot (-\eta)^{2g-3+n})
\ee
of the log-DR cycle $\logDR_\cL$ (see Section~\ref{sec:coarsesupport}) against the top power of the tautological class $\eta = c_1(\cO_{\cP\cat{Rub}}(-1))$. In \cite{MPcomplete} we gave an explicit formula for the difference to the volume in terms of certain integrals on 'special star-shaped graphs' and 'sunflower graphs'. The key observation in retrospect is that the difference to the true volume is negligible in the large genus limit.  This is the content of the proof of Theorem~\ref{thm:backtoMV} in Section~\ref{thm:backtoMV}. It does depend on a priori-estimates of completed volume asymptotics and so we restate its consequences below of after having these asymptotics at our disposal.
\par
\medskip
\paragraph{\textbf{Chiodo classes}} The right hand side in the integral~\eqref{eq:completedvol} has an independent description in terms of Chiodo classes. This is the Hodge-DR conjecture from \cite{To2} proven by Chiodo-Holmes \cite{ChiodoHolmes}.  Let 
\[
\epsilon_r \colon \barmoduli[g,n]^{\cL,1/r} \to \barmoduli[g,n]
\]
be the forgetful map from the moduli stack of $r$-th roots of the line bundle~$\cL$ on an $r$-twisted curve (i.e. having a stack with stabilizers of order~$r$ at all nodes). We denote by $\pi: \cX \to \barmoduli[g,n]$ the universal family and its pullbacks, and by $\cT = \cT_r$ the universal $r$-th root of~$\cL$. Then for $e\geq 0$ the \emph{Chiodo class}
\[
\mathsf C^e_{g,n}(r,k,\mu) \= r^{2e+1-2g}\epsilon_{r*}c_e(-R\pi_* \cT) \in \CH^e(\barmoduli[g,n]).
\]
is eventually a polynomial in $r$, see \cite[Proposition 3]{JPPZ}. Chiodo--Holmes prove \cite[Main Theorem~2]{ChiodoHolmes} that for any $0 \leq u \leq 2g-3+n$ the equality
\be \label{eq:HodgeDR}
r^{-u}\, \mathsf C^{g+u}_{g,n}(r,k,\mu)|_{r=0} \=  p_*(\logDR_\cL \cdot (-\eta)^{u}) \in \CH^{g+u}(\barmoduli[g,n])
\ee
holds. For the case $u=2g-3+n$ of principal interest for completed volumes we drop the superscript of the Chiodo class and strengthen this result in two ways:
\par
\begin{theorem} \label{thm:intromain} The top Chiodo class $\mathsf C_{g,n}(r,k,\mu) := \mathsf C^{3g-3+n}_{g,n}(r,k,\mu)$ is eventually (not just a polynomial but) a monomial in~$r$ and there is an explicit lower bound for the region of monomiality. More precisely, let 
\be \label{eq:M}
M \,:=\, M(k,\mu) \= (2g-2+n)|k| + \sum_i |m_i+k|.
\ee
Then for every integer $r> M(k,\mu)$ there exists a top Chiodo coefficient
$\mathsf C_{g,n}(k,\mu)$ such that
\be\label{eq:monomial}
\int_{\barmoduli[g,n]} \mathsf C_{g,n}(r,k,\mu) \= r^{2g-3+n} \,\mathsf C_{g,n}(k,\mu)\,.
\ee
\end{theorem}
In the quadratic case $k=2$ we henceforth use the notions of top Chiodo coefficient and completed volume interchangeably, i.e., 
\be
\ol{\vol}(\mu) \= C_{g,n}(2,\mu)\,.
\ee
\par
The proof of this theorem consists of two steps. First we show the result in the opposite regime of what we are interested in, namely for~$k \leq 0$. We work on intermediate section spaces (see Section~\ref{sec:sectionspaces}) for the line bundle~$\cL$ and in particular for~$\cT_r$. On these spaces we can see the $r$-dependence and have both ingredients for the right hand side of~\eqref{eq:HodgeDR}, the tautological class, and a virtual fundamental class, providing a weak substitute for $\logDR_\cL$. Key here is that all the boundary where these classes differ is killed by intersection with $\eta^{2g-3+n}$. Second we propagate the result to~$k>0$ using the wall-and-chamber structure of $\mathsf C_{g,n}(k,\mu)$ in the parameter space of~$\mu$ as described in Proposition~\ref{prop:introWC} below.
\par
It seems interesting to determine the precise degrees of terms that appear in $\mathsf C^{g+u}_{g,n}(r,k,\mu)$. The constant term was shown to vanish for $u>0$ in \cite{CJ18}. See also the sequel to \cite[Corollary~4.2]{FWY} for partial subdegree bounds. For example we conjecture that for the next-to-top $u=2g-3+n-1$ the classes $\mathsf C^{g+u}_{g,n}(r,k,\mu)$ are binomials for $r\gg 0$.
\par
\medskip
\paragraph{\textbf{Wall crossing and the all-but-one-negative chamber}} The starting point for the wall-crossing formulae is the Pixton-type expression of the full Chiodo class as a sum over stable graphs with vertex-, marked point- and edge-polynomials in psi-classes, and arguments running over all edge weightings~$w_e$ mod~$r$ (originally in \cite{JPPZ}, restated as Proposition~\ref{prop:DRgraph}). These weightings are required to sum up at all vertices to a quantity depending on~$\mu$. This gives a wall-and-chamber structure on the space of all parameters~$(\mu,k)$. It is folklore that the walls are given by the set of all cuts of the stable graphs and that Chiodo classes are polynomials in~$\mu$ in the complement of those walls. For lack of a citable reference we give a proof in Proposition~\ref{prop:chamber-polynomiality}.
\par
When crossing a wall given by a cut the difference of full Chiodo polynomials exhibits a pleasant recursive structure, involving the Chiodo polynomials on the two sides of the cut with one additional parameter (besides the $m_i$'s) for each edge crossing the cut. The $r$-dependent result in Proposition~\ref{prop:wall-crossing} helps to complete the proof of Theorem~\ref{thm:intromain}. As a consequence also the top Chiodo coefficients inherit the recursive wall-crossing structure, as follows.
\par
\begin{prop} \label{prop:introWC} The difference of the polynomials computing $\mathsf C_{g,n}(k,\mu)$ on the two sides of a wall~$\sigma$ other than~$\{k=0\}$ given by cutting a stable graph~$\Gamma$ into a connected subgraph with vertices~$V_1$ and its complement is given by 
\[
\begin{aligned}
\Delta\mathsf C_{g,n}(k,\mu) \={}&
\sum_{\text{cut~$V_1$} \atop \text{with wall $\sigma$}}\frac{1}{q!}
\sum_{\substack{t_1,\ldots,t_q\in\mathbb Z_{>-k}\\
                 t_1+\cdots+t_q=\sigma-kq}}
\left(\prod_{j=1}^q t_j+k \right)\\
&\quad\cdot
\mathsf C_{h_1,|I_1|+q}\bigl(k,(\mu_{I_1},\boldsymbol t)\bigr) \mathsf C_{h_2,|I_2|+q} \bigl(k,(\mu_{I_2},-\boldsymbol t -2k)\bigr).
\end{aligned}
\]
\end{prop}
The reader may want to compare the proposition with the wall-crossing formula for double Hurwitz numbers in \cite[Theorem~1.5]{CJM} that exhibits the same structure. However we could not spot similarities in the proofs besides the general use of polytopes.
\par
The main tool in the proof is Berline-Vergne's formula \cite{BV} for the weighted count of lattice points in a polytope depending on parameters. The edge-polynomials in the Pixton-type formula have this shape, the~$w_e$ are constrained by such a polytope depending on $(k,\mu)$. Once the parameters move across a 'wall', i.e., where the shape of the polytope changes, the count can still be evaluated using the initial polynomials, but now counting over a 'virtual' (signed) polytope, see Definition~\ref{def:continuation} and Lemma~\ref{le:E-wallcrossing} for the starting point. Most of Section~\ref{sec:integerpoints} then goes into the simplification of this expression for the special polytope we have here, derived from 'flows' in a (stable) graph, where we can moreover suppose that the 'edge capacities' are large, thanks to the hypothesis $r>M$ in Theorem~\ref{thm:intromain}. The analogous statement for the wall $k=0$ requires a more technical version of the same idea, see Proposition~\ref{prop:rooted-wall-crossing}, due to several cuts defining the same wall.
\par
Given any wall-crossing structure one needs a place to start. In our case it is the case $m_i \leq -k$ for all~$i$ but $i=1$ and for $k>0$, quite at the opposite end of what we are interested in for Masur-Veech volumes. In Theorem~\ref{thm:allbutoneneg} we show that the top Chiodo coefficients can be computed as
\be \label{eq:introminimalchamber}
C_{g,n}(k;\mu) \,=\, \prod_{j=0}^{N-2}(m_1-jk) \cdot [z^{2g}]  \frac{S(kz)^{m_1/k-N+1}\prod_{i=2}^n S((m_i+k) z)}{S(z)}
\ee
in this chamber, where $ S(z) \= \sinh(z/2)/(z/2)$.  The proof uses Zvonkine's orbifold  ELSV-formula for orbifold spin Hurwitz numbers, which we can apply thanks to the condition $m_i < -k$ after a shift of parameters. To evaluate the formula, we have to compute those Hurwitz numbers explicitly using Fock space calculus, completing formulas in \cite{SSZ,KLPS19} that address this task though not in closed form.
\par
\medskip
\paragraph{\textbf{Top Chiodo coefficients are a $\tau$-function for KdV}}
Witten's conjecture \cite{Witten2dgrav}, now Kontsevich's theorem \cite{KontAiry} (with many alternative proofs, e.g.\ \cite{MirzWKconj,KazLando}) states that the generating function of intersection numbers of $\psi$-classes is the log of a $\tau$-function for the KdV hierarchy. This hierarchy is an infinite collection of partial differential equations for a function ('solution'~$U$) in a countable number of variables. We summarize this background in Section~\ref{sec:KdV}. 
\par
The central result in this paper is that the completed volumes or top quadratic Chiodo coefficients are also coefficients of the log of a $\tau$-function for KdV. That is we specialize to \emph{the quadratic case $k=2$ from now on.} For Witten--Kontsevich the unique $\tau$-function corresponds to the unique solution of KdV with
\be
U(t_0) \= t_0
\ee
normalized at the one-point function. Completed volumes are governed by the next simplest solution:
\par
\begin{theorem} \label{thm:introKdV}
  The completed volumes with all $m_i$ odd are the coefficients of the log of a $\tau$-function for KdV corresponding to the unique solution with 
\be
U(t_0) \= \frac{t_0^2}{2}\,.
\ee
\end{theorem}
\par
For Witten--Kontsevich $\int_{M_{0,3}} 1 = 1$ is responsible for the initial term, for completed volumes it is the pillowcase volume $\Vol((-1)^4) = 2\pi^2$. The precise statement of this theorem, including prefactors in the normalization of the completed volumes is given in Theorem~\ref{thm:kdv}.
\par
The proof is best approached by recalling the various expressions for the $n$-point functions of a $\tau$-function of the KP hierarchy. Each point~$W$ of the Sato Grassmannian determines such a $\tau$-function, and the points with $z^2 W \subset W$ give a solution which is $2$-reduced and thus a solution to the KdV hierarchy. The $\tau$-functions are the regularized determinants of matrices involving the affine coordinates on one hand and universal polynomials in complete symmetric polynomials on the other. Extracting coefficients of the log of this can be expressed in two ways.
\par
The first way leads to a sum of products of (infinite) matrices, alternating between projection operators and shifts by a power of~$z$. It is this expression that connects to the wall crossing formula as can be seen from the shape of the following intermediate step.
\par
\begin{theorem} \label{thm:intromatrixproduct} The generating function of
quadratic ($k=2$) top Chiodo coefficients 
  \be
  \mathsf C(\bfs) \= \sum_{n \geq 2} \frac{1}{n!} \sum_{\mu} \Bigl(\prod_{i=1}^n a_i \Bigr) \mathsf C_{g,n}(2, \mu) s_{a_1} s_{a_2} \cdots s_{a_n} \qquad \in \bQ[[s_1,s_2,\ldots]]\,
  \ee
is the regularized logarithm of the infinite matrix determinant
  \be
\mathsf C(s) \= \log \det\Bigl( P \exp\bigl(\sum_{a \geq 1} s_a L^a\bigr) P \Bigr)
\ee
where the (Hessenberg) matrix~$L$ is defined in~\eqref{eq:defL}
\end{theorem}
\par
The coefficients of~$L$ are expressions in the function~$S$ from~\eqref{eq:introminimalchamber}. Rewriting this formula in the all-but-one-negative chamber and the wall-crossing Proposition~\ref{prop:introWC} in the form of the theorem is the content of Section~\ref{sec:WCblock}. The first step is to group the stable graphs from the Pixton-type formula into blocks, each of which has a tuple of entries that belong to this  all-but-one-negative chamber. Regrouping the summation allows to replace the graph summation by a summation over all cyclically ordered partitions ('blocks') of the entries of~$\mu$. This sum over all cyclic orderings is the same as taking the trace of a matrix product as it appears when expanding the $\log \det$ of the theorem, and one has to design the matrix~$L$ so that it encodes what is picked up in each term of the rewritten wall-crossing formula.
\par
The reader may want to compare this to \cite{YZZ} and \cite{GSV} that derive differential equations for uncompleted volumes of quadratic differentials restricted to the subseries of strata $\mu = (-1^n,1^{4g-4+n})$, and to \cite{SauVirt} for differential equations for the series of minimal strata of abelian differentials.
\par
\medskip
\paragraph{\textbf{Asymptotics}} The second way of extracting coefficients of the $\tau$-function involves directly the affine coordinates of the point $W^L$ specified by the matrix~$L$ in the Sato Grassmannian and evaluation of the universal polynomials as products of Schur functions of hooks. The precise formula is in Theorem~\ref{thm:ChiodoHook}, similar to several versions in the literature e.g.\ in \cite{YangZhou,GNYZ}. 
\par
The affine coordinates of~$W^L$ are easily derived from a one-parameter generating series, the completed volumes of the strata with one simple pole and one zero of (high) order~$4g-3$. This series is rapidly divergent, roughly like $2g!$, and as in the case of abelian differentials (see \cite{CMZquasi}) this is key to the subsequent asymptotics results! (For comparison observe that e.g.\ \cite{GNYZ} in their asymptotic analysis of Br\'ezin--Gross--Witten numbers, related to the KdV-solution for $U(x) = 1/(8(1-x)^2)$, also start with a similar formula for the $n$-point function but then use the methods of \cite{Agg21}, directly exploiting Virasoro constraints to get upper and lower bounds. The relation to the rapid divergence of the affine coordinates is less prominent in their proof. Both remarks also apply to the asymptotics of Witten-Kontsevich in \cite{GYZ}.)
\par
We now focus our attention exclusively on the finite area case $m_i \geq -1$. The initial expressions in the Pixton-type formula in Proposition~\ref{prop:DRgraph} have massive cancellations, and so do the intermediate formulas described so far. The formula in Theorem~\ref{thm:ChiodoHook} is still an alternating sum, but numerical simulations quickly reveal that the term for $\ell=1$ dominates. In fact, for a fixed number of singularities~$n$ the remaining terms become exponentially smaller as the dimension~$N$ grows.
\par
For growing~$n$ the situation is more subtle and requires fine estimates of coefficient extractions in products of Schur hook functions. We propose to use Cauchy's formula for picking the coefficients, estimate the integrand to get simpler expressions and then tune the radii of integration to get a bound still dominated by the $\ell=1$-term.
\par
The following result combines Theorem~\ref{thm:backtoMV} and Theorem~\ref{thm:finewith23error} and gives the proof of the \cite{ADGZZconj}-conjecture for REL zero, less strict on the number~$p$ of poles than their proposal $p \in O(\log(g))$, and with a definitive error rate.  Take the Masur-Veech volume~$\Vol(\mu)$, normalized as in e.g.\ \cite{Goujardexplicit}, let $\ol{\Vol}(\mu)$ be the completed volume, and normalize both with the same prefactor ${\mathfrak{vol}}(\mu) = \frac{\pi}{4} \prod_{i=1}\frac{m_i+2}{2^{m_i+2}} \Vol(\mu)$ and similarly for $\ol{\mathfrak{vol}}(\mu)$.
\par
\begin{theorem} \label{thm:introdADGZZ}
There exists a constant $C$ such that renormalized Masur-Veech volumes and renormalized completed volumes tend to one with error rate
\be
|{\mathfrak{vol}}(\mu) -1 | \leq C \cdot N^{-2/3}, \qquad
|\ol{\mathfrak{vol}}(\mu) -1 | \leq C \cdot N^{-2/3} \,.
\ee
for all types of strata~$\mu$ with all $m_i$ odd and $p \leq \sqrt[3]{N}$ poles.
\end{theorem}
\par
The polar condition in the theorem cannot be relaxed completely. The error rate can be sharpened for $n$ bounded to a full expansion in $1/g$, and possibly to $1/N$ in general under suitable hypotheses on the number of poles, see the comments related to the asymptotics in Section~\ref{sec:asymptotics}.
\par
\medskip
\paragraph{\textbf{AI-disclosure and acknowledgements}} The authors were working on the wall-crossing formula when David Holmes shared with us an unreviewed AI-proof of our monomiality conjecture from~\cite{MPcomplete} that was essentially correct after filling gaps. We thought that this would be a side-line to our main goal, but it turned out to help a lot. We are deeply grateful to David Holmes for this support. Most of the remaining steps, generating function rewritings, and in particular estimates for asymptotics, profited from conversations with ChatGPT and Claude. All the formulas for completed volumes were checked with AI-assistance to agree, in particular the final formula used for asymptotics was used to create the table in the appendix, cross-checking also~\cite{MPcomplete} with Goujard's table \cite{Goujardexplicit}, spotting three typos there. The presentation of the results is entirely due to the authors.



\section{Monomiality of Chiodo classes for negative~$k$}
\label{sec:negativek}

In this section we take the following step towards our first main theorem that
top Choido classes are a monomial in~$r$.
\par
\begin{prop} \label{prop:monoforkneg}
The conclusion of Theorem~\ref{thm:intromain} holds for $k \leq 0$ and if $r > 2M$.
\end{prop}

\subsection{Interpolating using projectivized section spaces}
\label{sec:sectionspaces}

\begin{figure}[h]
%
\begin{tikzcd}[row sep=2.8em,column sep=3.2em]
{} & \GMS(\mu) & \bP\cat{Rub} & {} \\
\mathbb{P}\Gamma(\mathcal{T}_r) & \mathbb{P}\Gamma(\mathcal{L}) & {} & \mathbb{P}(\mathcal{H}_{k_+}) \\
\overline{\mathcal{M}}_{g,n}^{\mathcal{L},\,1/r} & {} & \overline{\mathcal{M}}_{g,n} & {}
\arrow[from=1-3,to=3-3]
\arrow[from=1-2,to=1-3,hook]
\arrow[from=1-2,to=2-2,"\rho"']
\arrow[from=1-2,to=2-4,"\rho"{pos=0.68},crossing over]
\arrow[from=2-1,to=2-2,"f_r"]
\arrow[from=2-1,to=3-1,"q_r"']
\arrow[from=2-2,to=2-4,hook,"i"{pos=0.3},crossing over]
\arrow[from=2-2,to=3-3,"q_{\mathcal L}"']
\arrow[from=2-4,to=3-3,"q"]
\arrow[from=3-1,to=3-3]
\end{tikzcd}

\caption{Spaces interpolating between~$\GMS$ and $\overline{\mathcal{M}}_{g,n}^{\mathcal{L},\,1/r}$} \label{cap:interpolating}
\end{figure}
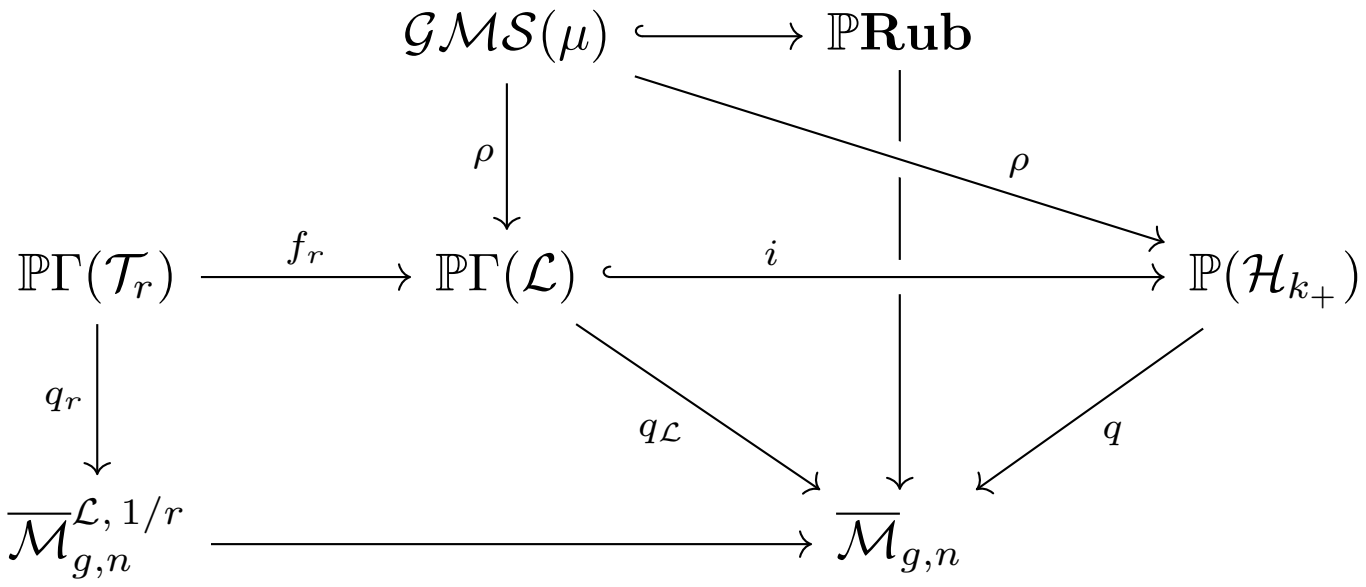

In this section we introduce a space that interpolates between the space $\GMS_\mu$ of generalized multi-scale differentials, where the class~$\logDR_\cL$ is defined and the space $\barmoduli[g,n]^{\cL,1/r}$ that dictates the $r$-dependence of the Chiodo class. We aim for a simple space where the class~$\eta$ is defined. See Figure~\ref{cap:interpolating} below that summarizes the situation. The main interpolation statement is the combination of Equation~\eqref{eq:derivedpushfwd}, Proposition~\ref{prop:ZcompU} and Proposition~\ref{prop:ZlogDR}.
\par
\smallskip
In \cite{To2} it was shown that there is a map to the (polar part-twisted) $k$-Hodge bundle 
\be \label{eq:defrho}
\rho: \GMS(\mu) \to \bP(\cH_{k,+}), \qquad \cH_+ = \pi_*\omega^{\otimes k}_{\cX/\barmoduli[g,n]}\bigl(- \sum_{i:m_i <0} m_i z_i\bigr) 
\ee
and that the class $\eta$ is the pullback of $\eta = \c_1(\cO(- 1))$ on this space.
\par
We define the \emph{projectivized section space  $\bP\Gamma(\cL(\mu))$ (or just $\bP\Gamma(\cL)$)} to be the stack whose $S$-valued objects are a family of pointed curves $\pi: \cX \to S$, a line bundle~$\cF$ on~$S$ and a map $s: \pi^*\cF \to \cL$ that is non-zero on every geometric fiber of~$\pi$.
\par
Recall that $\cT_r$ denotes the universal $r$-th root of~$\cL$ over the moduli stack~$\barmoduli[g,n]^{\cL,1/r}$. We thus define similarly the \emph{projectivized section space   $\bP\Gamma(\cT_r)$}, now consisting of families or $r$-twisted curves, a line bundle~$\cF$ and a map $s: \pi^* \cF \to \cT_r$, again non-zero on every geometric fiber of~$\pi$.
\par
Both spaces come with a universal line bundle, which we write simply as~$\cO_\cL(-1)$ and $\cO_{\cT}(-1)$. Abbreviate $\eta_\cL = c_1(\cO_\cL(-1))$ and $\eta_\cT = c_1(\cO_\cT(-1))$.
\par
There is an inclusion $\iota: \bP\Gamma(\cL) \to  \bP(\cH_{k,+})$ and the map~$\rho$ factors through this inclusion. We abuse the letter~$\rho$ for the first factor, too and write $\eta = \eta_\cL = c_1(\cO(-1))$ for the tautogical class on any the two spaces and on $\GMS(\mu)$. This notation is compatible under $\rho$-pullback.
\par
We record the properties that make these spaces useful for our purpose. 
\par
\begin{prop} \label{prop:virtclassT}
The forgetful map $q = q_{\cT}: \bP\Gamma(\cT_r) \to \barmoduli[g,n]^{\cL,1/r}$ is proper and this section space carries a class $[Z_\cT]$ of relative virtual dimension~$-g$ (i.e. in $\CH_{2g-3+n}( \bP\Gamma(\cT_r))$ such that the Chern classes of the direct image can be represented as
\be \label{eq:derivedpushfwd}
c_{g+u}(-R\pi_* \cT_r(\mu)) \= (-1)^u q_*(\eta_\cT^u \cdot [Z_\cT])\,.
\ee
Similarly, the map $q = q_{\cL}: \bP\Gamma(\cL) \to \barmoduli[g,n]$ is proper and there is a class $[Z_\cL] \in \CH_{2g-3+n}( \bP\Gamma(\cL))$ such that
\be \label{eq:Lderivedpushfwd}
c_{g+u}(-R\pi_* \cL(\mu)) \= (-1)^u q_*(\eta^u \cdot [Z_\cL])\,.
\ee
\end{prop}
\par
The construction in the proof justifies that we call $[Z_\cT]$ and $[Z_{\cL}]$ \emph{virtual fundamental classes} of the zero locus of the tautological section associated with a two-term presentation of the derived push-forward.
\par
Comparison between these spaces is based on:
\par
\begin{prop} \label{prop:fpower}
Raising the section to the $r$-th power defines a map
\be
f_r: \bP\Gamma(\cT_r) \to  \bP\Gamma(\cL) \quad \text{such that} \quad
f_r^* \eta \= r \cdot \eta_\cT \,.
\ee
\end{prop}
\par
For the proofs we recall from \cite{Chiodo} that an $r$-twisted $n$-pointed stable curve curve $(\pi: \cX \to B, \bfz)$ is proper flat  DM-stack over~$B$ such that the underlying coarse space is an $n$-pointed stable curve, such that stabilizers are trivial away from the nodes, and such that the nodes \'etale locally over $B = \Spec A$ have the presentation
\be \label{eq:murbalanced}
\Bigl[\Spec A[u,v]/\langle uv = \tau \rangle \Big/ \mu_r \Bigr], \qquad \tau \in A, \qquad \mu_r \ni \zeta \mapsto (\zeta u, \zeta^{-1} v) 
\ee
where the requirement about the local $\mu_r$-action is referred to as 'balanced. In particular the underyling coarse curve is $\Spec A[x,y]/\langle xy = t \rangle$ with $x = u^r$, $y=v^r$ and $t = \tau^r$.
\par
If $\cT$ is a line bundle on an $r$-twisted stable curve, the degree of~$\cT$ on every component of the normalization belongs to $\tfrac1r\bZ$. However, the total degree of~$\cT$ is an integer.
\par
\begin{proof}[Proof of Proposition~\ref{prop:virtclassT}] We start with~$\cL := \cL(\mu)$. Restrict everything in the subsequent steps to a sufficiently small open~$S$ (i.e., take an \'etale scheme chart of the base stack, and then an appropriate Zariski open). Take a sufficiently relatively ample effective divisor~$D$ that is flat over~$S$ and consider the $\pi$-pushforward of the exact sequence $0 \to \cL(-D) \to \cL \to \cL|_D \to 0$. Cohomology vanishing implies that
\be \label{eq:RpiLpres}
R\pi_*\cL \= [E^0 \xrightarrow{\phi}  E^1], \qquad E^0 = \pi_* \cL|_D, \quad E^1 \= R^1 \pi_* \cL(-D) 
\ee
in the derived category on~$S$. The vanishing locus of the induced map $\sigma_\phi: \cO(-1) \to q_0^*E^0 \to q_0^*E^1$ on the projective bundle $q_0:\bP(E^0) \to S$ are precisely the (one-dimensional spaces of) restrictions to~$D$ which are in the kernel of the connecting map to $R^1\pi_*\cL(-D)$, i.e., this is the space $\bP\Gamma(\cL)$. We may equivalently view $\sigma_{\phi}$ as a section of $q_0^*E^1 \otimes \cO(1)$ and define
\be \label{eq:ZLdef}
Z_\cL \= \sigma_0^! \sigma_{\phi}(\bP(E^0)) \qquad \in \CH_{2g-3+n}(\bP\Gamma(\cL)|_S)
\= \CH_{2g-3+n}(Z(\sigma_\phi))
\ee
to be the Gysin pullback along the zero section of (or localized top Chern class associated with) $\sigma_{\phi}$. To justify the dimension statement of the cycle class let $a = \rk(E^0)$ and observe that $b= \rk(E^1) = a + g - 1$, since $\chi(\cL|_X) = 1-g$ for any fiber~$X$ of~$\pi$. Relative dimension~$-g$ now follows because of projectivization.
\par
To see that this construction is independent of the choice of the presentation, suppose first that the alternative presentation is $[E^0 \oplus F \xrightarrow{\phi \oplus \mathrm{id}_F}  E^1 \oplus F]$. Then the zero section has two components, and the vanishing locus of the second component is just the zero locus $\bP(E^0) \subset \bP(E^0 \oplus F)$. Its normal bundle is $q_0^* F \otimes \cO(1)$ restricted to that locus. Now compute the Gysin pullback as composition to see that this gives the same class $Z_\cL$.
\par
Second, if the alternative presentation is some general $[F^0 \to F^1]$ compare both of them inside $[E^0 \oplus F^1 \xrightarrow{\phi \oplus \mathrm{id}_{F^1}}  E^1 \oplus F^1]$ which has an obvious split embedding of the first presentation. For the alternative presentation, construct a split embedding using a homotopy equivalence between the two complexes.
\par
The projective section space carries its natural relative perfect obstruction theory, obtained from the obstruction theory of nonzero sections (\cite[Proposition]{CL12} working out the required special case of the more general \cite{BF97}) by quotienting scalar multiplication. Locally, in a presentation of the right derived image it is the standard obstruction theory of the tautological zero scheme in~$\bP(E^0)$. Consequently, the global class can be restricts to the localized top Chern class constructed above.
\par
It remains to justify~\eqref{eq:derivedpushfwd} and ~\eqref{eq:Lderivedpushfwd}.
Write $\iota: \bP\Gamma(\cL) \to \bP(E^0)$ for the inclusion and let $\eta_0 = \cO_{\bP(E^0)}(-1)$. Then the pushforward of a localized top Chern class \cite[Proposition~14.1]{Fulton} is  $\iota_* [Z_\cL] = c_b(q_0^*E^1 \otimes \cO(1)) = \sum_j c_j(E^1) (-\eta_0)^{b-j}$. Since $\eta = \iota^* \eta_0$ we conclude
\bes
q_*(\eta^u \cdot [Z_\cL]) \= (-1)^u \sum_{j=0}^{a+g-1} c_j(E^1)s_{g+u-j}(E^0) \= (-1)^u c_{g+u}(E^1 - E^0) 
\ees
by the projection formula and since $(-1)^u q_* \eta^u = s_{u-1+a}(E^0)$ gives the Segre classes of~$E^0$. This is~\eqref{eq:Lderivedpushfwd}.
\par
We repeat the same construction for~$\cT_r$. Since the total (orbifold) degree of~$\cT$ is zero, again $\chi(\cT_r|_X) = 1-g$. With $\phi_\cT: E_\cT^0 \to E_\cT^1$ obtained locally as above but using~$\cT_r$ we let $Z_\cT \= \sigma_0^! \sigma_{\phi_\cT}(\bP(E^0))$ and obtain also~\eqref{eq:derivedpushfwd} by the same calculation.
\end{proof}
\par
\begin{proof}[Proof of Proposition~\ref{prop:fpower}] Taking the $r$-th power of the map $\pi^* \cF \to \cT_r$ gives a map $\pi^*\cF^{\otimes r} \to \cT_r^{\otimes r} = \cL$, which obviously descends to the underlying coarse space of the $r$-twisted curve. This defines~$f_r$. By construction $f_r^* \cO_{\bP\Gamma(\cL)}(-1) = \cO_{\bP\Gamma(\cT_r)}(-1)^{\otimes r}$, which gives the second claim.
\end{proof}
\par
\par

\subsection{A coarse support description}
\label{sec:coarsesupport}

We can associate with points in the section spaces  $\bP\Gamma(\cL)$ or $\bP\Gamma(\cT_r)$ not just a stable graph but a coarse form of a level graph in the sense of \cite{LMS,To2}. We recall some of terminology starting with the space of generalized multi-scale differentials $\GMS(\mu)$ from these sources and refer to loc.~cit.\ and \cite{MPcomplete} for conversions of log language to multi-scale terminology.
\par
Consider a family $(\pi: \cX \to B, \beta, \cF, \varphi)$ in $\GMS(\mu)$ where
$\beta : \cX \to \bG_m^\trop$ is a map to the tropical multiplicative group, $\cF$ is a line bundle on the base and $\varphi: \pi^*\cF \to \cL(-\beta)$ an isomorphism. Over a sufficiently small base ('nuclear') we can associate the structure of a \emph{level graph} on the dual graph~$\Gamma$ of the special fiber. Vertices are assigned with a level in $\{0,-1,-2,\ldots\} = L(\Gamma)$. Zero is the top level, which contains precisely the components where the section of the dualizing sheaf~$\omega_0$ associated with~$\phi$ (see \cite{To2} or the summary in \cite{MPcomplete}) is non-vanishing. The edges of~$\Gamma$ are equipped with an integer $\kappa_e \geq 0$ that record the vanishing order of the sections of the relative dualizing sheaf~$(\omega_i)_{i \in L(\Gamma)}$ at the various levels at the branches of this node: $\kappa_e \geq 1$ if and only if the edge~$e$ is \emph{vertical}, i.e., between two vertices on different levels. The section~$\omega_i$  has a zero of order~$\kappa_e$ at the top end~$q_e^+$ of~$e$ and $\omega_j$ has a pole of order $-\kappa_e$ at the bottom end~$q_e^-$ if~$e$ connectes levels~$i$ and~$j$. Non-vertical edges are called \emph{horizontal}.
\par
For the section spaces $\bP\Gamma(\cL)$ and $\bP\Gamma(\cT_r)$ we can use approximately the same terminology as for $\GMS(\mu)$ for every fiber $(X,\bfz,s)$ or family over sufficiently small base: We call the subcurve where the~$s$ is generically non-vanishing the \emph{top level} curve. The subcurve where~$s$ is the zero map is called the \emph{lower level} curve. (We cannot make a fine distinction of the lower levels here.) The terminology of \emph{horizontal and vertical edges}
is used in the same way. The dual graph $\Gamma$ of~$X$ thus gets a level graph structure with at most two levels, which we provide with the enhancements~$\kappa_e$. They are required to be zero for horizontal edges. On the image of~$f_r$ described in Proposition~\ref{prop:CharofW} below this indeed the vanishing order of~$s$ (as section of $\omega_{\log}^{\otimes k}$ on the branch at the upper end~$q_e^+$).
\par
We can now define $D_{\ver} \subset \bP \cL(\mu)$ as the \emph{total vertical locus}, the locus where the level graph does have two levels, i.e. where~$s$ does vanish on some component.
\par
\begin{prop} \label{prop:ZcompU}
The open $U := \bP\Gamma(\cL) \setminus D_{\ver}$ is in the image of~$f_r$ and the classes $Z_\cT,Z_\cL$ of both section spaces are related by
\be
r (f_r)_*[Z_{\cT}]|_{U} \= [Z_\cL]|_U
\qquad \in \CH_{2g-3+n}(U)
\ee
for every $r \geq 1$.
\end{prop}
\par
We remark that~$U$ will in general not be dense in $\bP \cL(\mu)$ and that this section space is not equidimensional in general.
\par
\begin{proof} Let $B \subset \barmoduli[g,n]$ be the open locus where~$\cL$ has degree zero on every irreducible component. On~$U$ the section~$s$ is non-zero on every component, so $\cL$ has non-negative degree on every component. As the total degree is zero, all these degrees vanish and~$s$ trivializes~$\cL$. The forgetful map $U \to \barmoduli$ thus factors through~$B$ and is one-to-one onto its image in~$B$. Conversely, over $B$ a non-zero section is nowhere vanishing on every component where it is not identically zero, hence non-zero at the nodes of such a component. Since the fibers are connected, it is nowhere vanishing. Hence $U = B \times_{\barmoduli[g,n]} \bP\Gamma(\cL)$. Abuse the letter $\epsilon: B' = B[r]:=\epsilon_r^{-1}(B) \to B$ for the restriction of $\epsilon_r$ and write~$U'$ and~$\cL'$ for the pullbacks. Given the trivialization of~$\cL'$ with universal bundle $\cF$ over~$U$, a section of $\cT_r$ whose $r$-th power trivializes $\cL'$ is nowhere vanishing. Hence we can identify $f_r^{-1}(U)$ with the open and closed substack of~$U'$ where the root~$\cT_r$ is the pullback of a line bundle on the base and we can factor~$f_r$ as $F: f_r^{-1}(U) \to U'$ and the lift of~$\epsilon$. In particular~$U$ is in the image of~$f_r$. This substack has degree~$1/r$ over~$U$, since the trivial root has automorphism group~$\mu_r$. This allows to work over a fixed base~$B'$ and we aim to show that $F^*[Z_{\cL'}] = [Z_{\cT}]$. Pushforward then gives the proposition, since $\epsilon_r$ is flat, so $[Z_{\cL'}]=\epsilon^*[Z_\cL]$ by pulling back the presentations~\eqref{eq:RpiLpres} and so 
 \bes
r(f_r)_*[Z_\cT] \;=\; r\,\epsilon_*F_*F^*[Z_{\cL'}] \;=\; r\,\epsilon_*\big(\epsilon^*[Z_\cL]\big|_{F(f_r^{-1}(U))}\big)\;=\;[Z_\cL]|_U \,.
\ees
\par
In the sequel we may also have to restrict to open subsets~$S \subset B$ as in the proof of Proposition~\ref{prop:virtclassT}. We will do so tacitly, as the cycle class in the end does not depend on the presentations and is the restriction of the global perfect obstruction theory. We also drop all primes from now on.
\par
Choose as in~\eqref{eq:RpiLpres} a  relative divisor~$D$ for~$\cT_r$ consisting of sections of~$\pi$ in the smooth locus and of positive degree on every component. Since over~$B$ both~$\cT_r$ and~$\cL$ have degree zero on every component, $D$ is sufficiently positive for both, and hence
\bas
R\pi_*\cT_r &\= [E_\cT^0 \xrightarrow{\phi_\cT}  E_\cT^1], \qquad E_\cT^0 = \pi_* \cT_r|_D, \quad E_\cT^1 \= R^1 \pi_* \cT_r(-D)  \\
R\pi_*\cL &\= [E_\cL^0 \xrightarrow{\phi_\cL}  E_\cL^1], \qquad E_\cL^0 = \pi_* \cL|_{D}, \quad E_\cL^1 \= R^1 \pi_* \cL(-D) \,.
\eas
Now compare the constructions that lead to $[Z_\cL]$ in~\eqref{eq:ZLdef} with this presentation. Raising sections to the $r$-th power defines a map
\bes
\wt{F}: \bP(E^0_\cT) \to \bP(E^0_\cL), \qquad q_\cT: \bP(E^0_\cT) \to B, \quad
q_\cL: \bP(E^0_\cL) \to B,
\ees
and we have sections
\bes
\sigma_{\phi_\cT}: \bP(E^0_\cT)  \to q_\cT^*E_\cT^1 \otimes \cO(1), \qquad \sigma_{\phi_\cL}: \bP(E^0_\cL) \to q_\cL^*E_\cL^1 \otimes \cO(1)\,.
\ees
\par
We analyze the local picture to compare these. Write $s_1,\ldots,s_d$ for the sections that~$D$ is made of, write $\tau$ for a local trivializing section of~$\cT_r$, hence $\cL$ is trivialized by~$\tau^r$. A point of $\mathbb P(E^0_\cT)$ is then $[x_1:\dots:x_d]$, where the tautological section is $s=\sum_j x_j\,\tau(s_j)$ and the map $\widetilde F$ is given by $[x_1:\dots:x_d]\mapsto[x_1^r:\dots:x_d^r]$. The kernel of $\phi_\cT$ is the image of $\pi_*\cT_r$ under restriction to~$D$. Hence~$\phi_\cT$ has constant rank $d-1$ and factors as $E^0_\cT\to E^0_\cT/\pi_*\cT_r\hookrightarrow E^1_\cT$. So the zero set of~$\sigma_{\phi_\cT}$ equals the zero set of the induced section of $(E^0_\cT/\pi_*\cT_r)\otimes\mathcal O(1)$. The same argument with $\tau^r$ applies to $\phi_\cL$ and we deduce
\bes
Z(\sigma_{\phi_\cT})\=\{x_1=\dots=x_d\},\qquad
\widetilde F^{-1}(Z(\sigma_{\phi_\cL})) \= \{x_1^r=\dots=x_d^r\}.
\ees
Near $Z(\sigma_{\phi_\cT})$ on a chart with $x_1\neq0$ we see that $x_j^r-x_1^r\equiv r x_1^{r-1}(x_j-x_1)$ modulo $(x_j-x_1)^2$. We conclude:
\par
Over $U'$ the preimage $\widetilde F^{-1}(Z(\sigma_{\phi_\cL}))$ is the disjoint union of $Z(\sigma_{\phi_\cT})$ and a closed subset~$N$.  On $Z(\sigma_{\phi_\cT})$ 
\bes
\wt{F}^*\, \sigma_{\phi_\cL} \,\equiv\, \psi \circ \sigma_{\phi_\cT} :  \bP(E^0_\cT)  \to q_\cT^*E_\cL^1 \otimes \cO(r)
\ees
modulo the square of the ideal of $Z(\sigma_{\phi_\cT})$, where $\psi$ is the isomorphism $\psi: q_\cT^*E_\cT^1 \otimes \cO(1) \to q_\cT^*E_\cL^1 \otimes \cO(r)$ given by multiplication with $r x_1^{r-1} = r s^{r-1}$. Now the compatibility of localized top Chern classes with flat pullback  and the fact that such a class only depends on the zero scheme and on the section modulo the square of its ideal \cite[Section~14.1]{Fulton} implies
\bes
F^* [Z_\cL] \= F^* \sigma_0^! \sigma_{\phi_\cL}(\bP(E^0_\cL))|_{N^c}
\= \sigma_0^!(\psi \circ \sigma_{\phi_\cT})(\bP(E^0_\cT))
\= \sigma_0^! \sigma_{\phi_\cT}(\bP(E^0_\cT)) 
\= [Z_\cT] 
\ees
as desired.
\end{proof}
\par
The next step is to characterize the image of $f_r$. This now depends on~$r$ beginlarge enough in terms of~$M$ as in~\eqref{eq:M}.
\par
\begin{prop} \label{prop:CharofW}
Suppose that $r > 2M$. Then a pointed curve $(\pi: \cX \to S,\bfz, s)$ with section~$s$ is in the image of~$f_r$ if and only if
\begin{itemize}
\item[i)] the restriction of $\sigma$ to~$\cX^\top$ vanishes at most at the vertical nodes and there the total vanishing order is bounded by~$M$, and
\item[ii)] for every connected component $Y$ in a fiber of $\cX^\bot$ the degree of the restriction is $\deg(\cL|_Y) = - \sum_{e \vdash Y} \kappa_e < 0$.
\end{itemize}
In particular the image $W = W_r$ of $f_r$ is independent of~$r$ in the given range and contains the pure horizontal locus ~$\bP \cL(\mu) \setminus D_{\ver}$.
\end{prop}
\par
\begin{proof} We write the statements pointwise, for $S = \Spec(\ol{k})$. It will be obvious that the arguments genearlize to families. Suppose that $(X,\bfz,s)$ is in the image of~$f_r$ and let $s_\cT$ denote the section of this preimage. Since~$s$ considered as section of~$\omega_{\rel}^{\otimes k}$ may have poles only along the marked points, the total degree of~$\cL$ restricted to any component of~$X^\top$ is at most~$M$. If~$s$ had a zero in the interior, so does its $f_r$-preimage~$s_\cT$, but this means that $s$ has a zero of order divisible by~$r$, contradicting~$r > 2M$. The same argument applies at a horizontal node where the~$f_r$-preimage has trivial $\mu_r$-action. In case of non-trivial~$\mu_r$-action, the orders of~$s_\cT$ at the two branches add up to zero mod~$r$ by~\eqref{eq:murbalanced}, which is again too large.
\par
For the second condition, consider any vertical edge~$e$ at a component~$Y$ of~$\cX^\bot$. At the node at the top end of~$e$ the section~$s$ vanishes to some order~$\kappa_e$. Hence the character of~$\mu_r$ at this node is congruent to~$\kappa_e$ mod~$r$ there, hence to~$-\kappa_e$ on the bottom end of the edge. Adding these congruences up we find that
\be
\deg(\cL|_Y) + \sum_{e \vdash Y} \kappa_e \,\equiv \, 0 \mod r
\ee
since the total degree of~$\cT_r$ on that component is an integer. Since $r>2M$ this congruence must again be an equality.
\par
For the converse, suppose we are given $(X,\bfz,s)$ satisfying~i) and~ii). On $X^\top$ the section~$\sigma$ identifies $\cL|_{X^\top}$ with $\cO_{X^\top}(+\sum_{e \vdash X^\top} \kappa_e q^+_e)$. To construct an $f_r$-preimage take the $r$-twisted curve~$X_r$ with trivial character along the horizontal nodes, with  $\zeta \mapsto \zeta^{\kappa_e}$ on the top end of a vertical node and the inverse on the bottom end. We may now extract an $r$-th root of~$\cL$ on each component of the normalization of~$X_r$ (vanishing to order $\kappa_e$ in the coordinate~$u$ on the top end of a vertical node and to order $-\kappa_e$ in~$v$) since by hypothesis and this choice the degree is divisible by~$r$ on every component and since multiplication by~$r$ is surjective on $\Picabs$. The choice of the characters and the degrees implies that this line bundle on the normalization descends to a line bundle~$\cT_r$ on~$X_r$. The zero section on~$X^\bot$ glues to any $r$-th root section on~$X^\top$ by the vanishing orders we imposed.
\end{proof}
\par
At that stage, having identified~$W$, we can also compare the constructions of the virtual fundamental classes. We denote by $\Picabs$ the relative Picard variety over~$\barmoduli[g,n]$ and tacitly also its pullback, and we let $\Picabs^0$ be the subfunctor consisting of line bundles of (total) degree~$0$ and retain the notation after base changes.
\par
Recall that $\logDR_\cL = \sigma_0^! \sigma_\cL$ is the Gysin pullback along the zero section~$\sigma_0$ of Abel-Jacobi map $\sigma_\cL : \bP\cat{Rub} \to \Pic$ (the pullback of the relative Picard scheme to $\bP\cat{Rub}$) associated with~$\cL$. The following statement requires thus to compare this Gysin pullback with the one in Proposition~\ref{prop:virtclassT} over the locus where the section is everywhere non-vanishing.
\par
\begin{prop} \label{prop:ZlogDR}
The map~$\rho: \GMS(\mu) \to \bP(\cH_{k,+})$ factors through $W \subset \bP\cL(\mu)$ and
\be
\rho_* \logDR_\cL|_U \= [Z_\cL]|_U
\ee
\end{prop}
\par
\begin{proof} Let $B$ be as in Proposition~\ref{prop:ZcompU} and start with the identification  $U = B \times_{\barmoduli[g,n]} \bP\Gamma(\cL)$. We claim that
\be
B \times_{\barmoduli[g,n]} \bP\Gamma(\cL) \,\cong\, B \times_{\Picabs^0,\bar{\sigma}_0,\bar{\sigma}_\cL} B \,=:\, U'
\ee
where the second fiber product is for the two maps $\bar{\sigma}_0,\bar{\sigma}_\cL: B \to \Picabs^0$, induced by the zero section and by~$\cL$. In fact, for any test family $(\pi: X \to S,\bfz,s)$ with moduli map $S \to B \to \barmoduli[g,n]$ over the left we already know by the identification with~$U$ that $s: \pi^* \cF \to \cL$ is an isomorphism and thus $\bar{\sigma}_0|_S = \bar{\sigma}_\cL|_S$. Conversely, we send any $S$-point of the right hand side to $\cF = \pi_* \cL|_S$ and $s = \mathrm{ev}: \pi^* \pi_* \cL|_S \to \cL|_S$, which is an isomorphism as this can be checked locally, and thus $\cL|_S$ has degree zero on every component.
\par
Since $\rho$ is an isomorphism over~$U$ it thus suffices to prove that
\be
[Z'_\cL] \,:=\, \bar{\sigma}_0^! \bar{\sigma}_\cL(B) \= [Z_\cL]|_U \qquad \in \CH_{2g-3+n}(U')\,.
\ee
under this identification. For this purpose take the Poincar\'e bundle $\cP$ on~$\cX_{\Picabs^0} := \cX \times_B \Picabs^0$, rigidified along some section~$z_1$ of~$\cX$. Write $\wt{\sigma_\cL}: \cX \to \cX_{\Picabs^0}$ for the map induced by~$\bar{\sigma}_\cL$. By construction the pullback $\wt{\sigma}_\cL^* \cP \cong \cL \otimes \pi^* (z_1^* \cL)^{-1}$ agrees with~$\cL$ up to a bundle on the base. (To check this equality compare moduli maps to $\Picabs^0$ and ridification.) This implies by the projection formula for the cartesian square over~$\sigma_\cL$ that
\be
R\pi_* \cL \= (L\ \ol{\sigma}_\cL^* R\pi_* \cP) \otimes \cN \qquad \text{where $\cN = z_1^* \cL$}\,.
\ee
Choosing a two-term presentation $R\pi_* \cP = [E^0_\cP \xrightarrow{\phi_\cP} E^1_\cP]$ by locally free bundles gives a presentation 
\be
R\pi_* \cL \= [\ol{\sigma}_\cL^* E^0_\cP \otimes \cN \to  \ol{\sigma}_\cL^* E^1_\cP \otimes \cN] \,=: [\wt E^0 \xrightarrow{\wt\phi} \wt E^1]\,.
\ee
\par
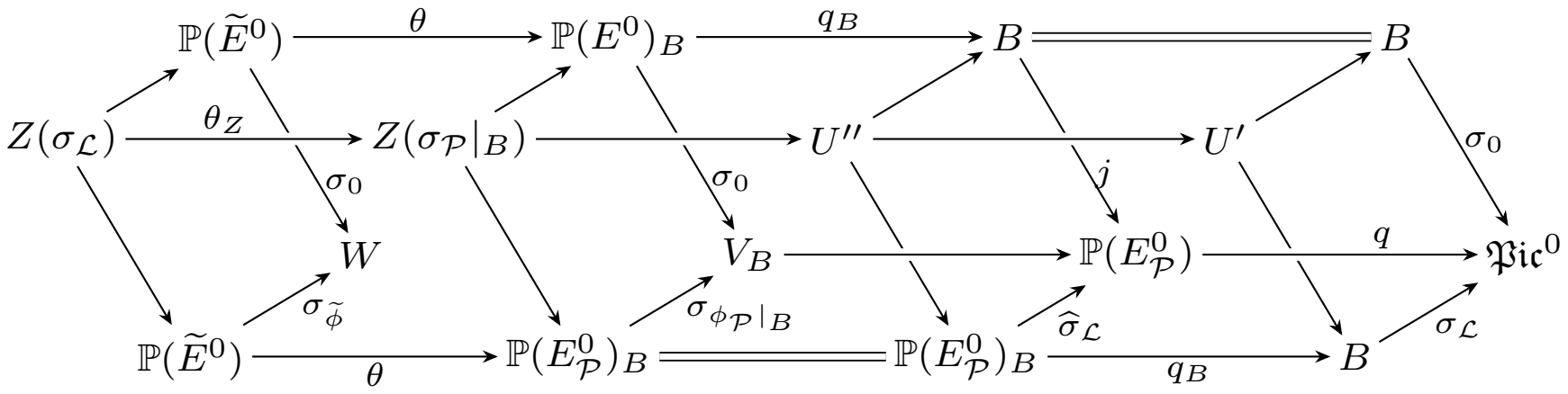
\begin{figure}[ht]
\begin{tikzpicture}[
  font=\footnotesize,
  >={Stealth[length=3.2pt,width=2.6pt]},
  every node/.style={inner sep=1.5pt},
  lab/.style={font=\scriptsize,inner sep=1pt},
  ar/.style={->,line width=0.4pt},
  cross/.style={->,line width=0.4pt,preaction={draw=white,-,line width=2.6pt}},
  eq/.style={-,double,double distance=1.3pt,line width=0.35pt,preaction={draw=white,-,line width=3pt}},
]
\def\ux{1.25}\def\uy{0.75}  
\def\vx{0.95}\def\vy{-1.6}  
\def\D{2.85}                 

\foreach \k/\Z/\T/\Bo/\R in {
  0/{Z(\sigma_{\mathcal L})}/{\mathbb P(\widetilde{E}^0)}/{\mathbb P(\widetilde{E}^0)}/{W},
  1/{Z(\sigma_{\mathcal P}|_B)}/{\mathbb P(E^0)_B}/{\mathbb P(E_\cP^0)_B}/{V_B},
  2/{U''}/{B}/{\mathbb P(E_\cP^0)_B}/{\mathbb P(E_\cP^0)},
  3/{U'}/{B}/{B}/{\Picabs^0}}
{
  \node (Z\k) at (\k*\D,0) {$\Z$};
  \node (T\k) at (\k*\D+\ux,\uy) {$\T$};
  \node (B\k) at (\k*\D+\vx,\vy) {$\Bo$};
  \node (R\k) at (\k*\D+\ux+\vx,\uy+\vy) {$\R$};
  \draw[ar] (Z\k) -- (T\k);
  \draw[ar] (Z\k) -- (B\k);
  \draw[ar] (T\k) -- (R\k);
  \draw[ar] (B\k) -- (R\k);
}

\path (T0) -- node[lab,right,pos=0.7] {$\sigma_0$} (R0);
\path (B0) -- node[lab,below right,pos=0.6] {$\sigma_{\wt{\phi}}$} (R0);

\path (T1) -- node[lab,right,pos=0.7] {$\sigma_0$} (R1);
\path (B1) -- node[lab,below right,pos=0.6] {$\sigma_{\phi_\cP|_B}$} (R1);

\path (T2) -- node[lab,right,pos = 0.7] {$j$} (R2);
\path (B2) -- node[lab,below right] {$\wh{\sigma}_{\mathcal L}$} (R2);

%
\path (T3) -- node[lab,right] {$\sigma_0$} (R3);
\path (B3) -- node[lab,below right] {$\sigma_{\mathcal L}$} (R3);

\draw[cross] (T0) -- node[lab,above] {$\theta$} (T1);
\draw[cross] (T1) -- node[lab,above] {$q_B$} (T2);
\draw[cross] (T2) -- (T3);

\draw[cross] (Z0) -- node[lab,above,pos=0.42] {$\theta_Z$} (Z1);
\draw[cross] (Z1) -- (Z2);
\draw[cross] (Z2) -- (Z3);

\draw[cross] (R1) -- (R2);
\draw[cross] (R2) -- node[lab,above,pos=0.65] {$q$} (R3);

\draw[cross] (B0) -- node[lab,below] {$\theta$} (B1);
\draw[eq] (B1) -- (B2);
\draw[eq] (T2) -- (T3);
\draw[cross] (B2) -- node[lab,below] {$q_B$} (B3);
\end{tikzpicture}
\caption{Four fiber squares}

\end{figure}
\par
We explain all the objects in the four-fibre-square diagram. The rightmost square was defined above. We start with the projective bundle $q: \bP(E^0_\cP) \to \Picabs^0$. On it consider the vector bundle $V = q^* E^1_\cP \otimes \cO(1)$ with zero section $\sigma_0$ and with section $\sigma_{\phi_\cP}$ as in the proof of Proposition~\ref{prop:ZcompU}. In the whole diagram a subscript~$B$ denotes base change via $\sigma_\cL: B \to \Picabs^0$ or a map induced from it by base change. The first (leftmost) fiber square uses the projective bundle $\wt{q}: \bP(\wt{E^0}) \to B$ with  $W = \wt{q}^* \wt{E}^1 \otimes \cO(1)$ and the diagonal downward arrow is the zero section and the diagonal upward arrow the section induced by the presentation map $\wt{\phi}$. For the third fiber square the map $\wt{\sigma}_\cL$ is constructed by making the bottom parallelogram a fiber product.
\par
We claim that there is a natural map $j:B \to \bP(E^0_\cP)$ that factors over an isomorphism $j_0: B \to Z(\sigma_{\phi_\cP})$. In fact, just as we argued before~\eqref{eq:ZLdef} the zero locus  $Z(\sigma_{\phi_\cP})$ represents projective sections now of~$\cP$ and over the multi-degree zero locus~$B$ these are isomorphism. So $Z(\sigma_{\phi_\cP}) \to \Picabs^0$ and $\sigma_0: B \to \Picabs^0$ have the same ($T$-valued) points (for any~$T$). This gives~$j_0$ and~$j$ by composition. We define $U''$ as the fiber product of~$j$ and $\wh{\sigma}_{\cL}$.  In the second fiber product we abbreviated $\sigma_{\phi_\cP|_B} := \sigma_{\phi_\cP} \circ \wh{\sigma_\cL}$. This completes the diagram description.
\par
For all those four fiber products the (refined) Gysin pullback along the diagonal downward arrows (all of them are regular embeddings) of the diagonal upward arrow define a class on the fiber product that we denote with brackets around the fiber product. For the leftmost square this is $[Z(\sigma_{\wt{\phi}})]= [Z_\cL]$ on~$U$ by definition in Proposition~\ref{prop:virtclassT}. For the righmost square this is $[U''] = [Z'_\cL]$. We claim that the horizontal arrows betwen the fiber products are isomorphisms and they identify those Gysin pullbacks. This claim then obviously implies the proposition.
\par
The map~$\theta$ is the natural isomorphism betwen projective bundles where the underlying vector bundle differ only by a twist of a line bundle pulled back from teh base. The map~$\theta$ also identifies~$W$ with the pullback~$V_B$ of~$V$ via $\wh{\sigma}_\cL$ since the $\wt{q}^*\cN$-twists in $E^0_\cP$ and $\cO(1)$ cancel each other, resulting in the isomorphism $\theta_Z$. For such a diagram the Gysin pullbacks are obviously isomorphic.
\par
Comparing the last two fiber squares the isomorphism $\lambda: U'' \to U'$ given by $((b_1,y),b_2) \mapsto (b_1,b_2)$ with inverse $(b_1,b_2) \mapsto ((b_1,j(b_2),b_2))$ follows from directly from unwinding the definition. Since $\sigma_0 = q \circ j$ we deduce the identifications of Gysin pullbacks
\bes
({\sigma_0)^!_{\sigma_\cL}[B] \= \lambda_* j^!_{\wh{\sigma}_\cL} q_B^* [B] \= \lambda_*j^!_{\wh{\sigma}_\cL}}[\bP(E^0_\cP)_B]\,.
\ees
Last we compare the second and third fiber squares. Given a ($T$-valued) point~$y$ of $\bP(E^0)_B$ it has $\sigma_{\phi_\cP|_B}(y) = \sigma_{\phi_\cP} \circ \wh{\sigma_\cL}(y) =0$ (and thus gives a point of the second fiber square) if and only if $\wh{\sigma_\cL}(y)$ is in the zero locus of $\sigma_{\phi_\cP}$ which is $j_0(B)$(and thus the composition with $j_0^{-1}$ gives the map to~$B$ that certifies this as point of~$U''$. To see that this isomorphisms of the two fiber products gives an identification of the Gysin pullbacks observe that those are given by the intersecting the cone inside $\bP(E^0_\cP)_B$ with the normal bundle to~$j$ resp.\ with the normal bundle to the zero section, i.e.\ $j^* V$. Those bundles agree, the isomorphism of their duals is induced by $\sigma_{\Phi_\cP}^\vee: V^\vee \to \cO_{\cP(E^0_\cP)}$ after restriction to $Z(\sigma_{\Phi_\cP}) = j_0(B)$.
\end{proof}

\subsection{The case $k < 0$}

For strata of quadratic differentials we determined in \cite[Proposition~5.4]{MPcomplete} which level graphs are not killed by intersection with $\xi^{2g-3+n}$. Roughly, almost all of the top level components must be powers of abelian differentials, using that their codimension is $g-1$ rather than~$g$ in the ambient moduli space. This kind of argument also works in the section spaces and for $k \leq 0$ the abelian exceptional case cannot occur, providing contradictions. We now elaborate on the details.
\par
Let $g^\top$ and $n^\top$ be genus and number of marked points on top level, similarly define $(g^\bot,n^\bot)$. Let $|E^{\ver}|$ be the number of vertical edges and $h=h^1(\ol{\Gamma})$ of the graph~$\ol{\Gamma}$ where horizontal edges have been contracted.  Finally, let $p^\top$ and $p^\bot$ be the number of components on top and bottom level.
\par
For fixed enhancements~$\kappa$ on a two-level graph~$\Gamma$ that satisfies the conditions of Proposition~\ref{prop:CharofW} and each top level component~$Y$ (i.e.\ possibly with horizontal nodes) consider the space of twisted $k$-differentials, i.e.\ sections of $\cL|_Y(-\sum_{e \vdash Y} \kappa_e)$ up to rescaling. For a given pointed curve there is at most one such twisted $k$-differential. So this space embeds into some $\moduli[g_Y,n_Y]$. Let $c_Y$ be the codimension of the given component.
\par
The closures~$W_{\Gamma,\kappa}$  of the subspace of~$W$ with those enhancements admits (after a finite cover to level all edges, irrelevant for all subsequent dimension considerations) a product decomposition $W_{\Gamma,\kappa} = W^\top_{\Gamma,\kappa} \times W^\bot_{\Gamma,\kappa}$ into the parameter spaces for top and bottom level. On top level, these parametrize twisted $k$-differentials, hence with fiber dimension $p^\top-1$ over the image in the products of $\moduli[g_Y,n_Y]$'s. The bottom level pieces vary independently in their pointed moduli spaces.
\par
\begin{lemma} The top level dimension compares to the stratum dimension as
\be \label{eq:dimWGamma}
\dim(W^\top_{\Gamma,\kappa}) - (2g-3+n) \=   \sum_{Y \subset X^\top} (g_Y - c_Y)
+ (2p^\bot - 2g^\bot - n^\bot - |E^{\ver}|)\,.
\ee
\end{lemma}
\par
\begin{proof} We compute $h = 1 + |E^{\ver}| - p^\top -p^\bot$ on~$\Gamma$ and record the obvious equalities
\bas
\dim(W^\top_{\Gamma,\kappa}) &\= p^\top - 1 + \sum_{Y \subset X^\top} (3g_Y - 3 + n_Y - c_Y) \\
n + 2|E^{\ver}| &\= \sum_Y n_Y, \qquad 
g \= h + \sum_Y g_Y
\eas
Adding them up and substituting $2g-3+n = 2g-3+n^\top+n^\bot$ gives the claim.
\end{proof}
\par
\begin{prop} \label{prop:knegetakill}
If $k<0$ then the intersection with $\eta^{2g-3+n}$ kills every codimension~$g$ cycle supported on $W \cap D_{\ver}$, equivalently any class in $\CH_{2g-3+n}(W \setminus U)$.
\end{prop}
\par
\begin{proof} Adding up the stability constraint for each bottom level vertex gives
\bes 2p^\bot - 2g^\bot - n^\bot - |E^{\ver}| \leq -p^\bot < 0\,.
\ees
It now suffices to observe that the terms $g_Y -c_Y$ on the right hand side of~\eqref{eq:dimWGamma} are non-positive. For this, dualize and consider the twisted differentials appearing in the description of $W^\top_{\Gamma,\kappa}$ as $-k$-differentials with zeros and poles interchanged. Since these are never of holomorphic type, the usual dimension estimates (e.g.\ \cite[Section~2]{kdiff}) imply $c_Y \geq g_Y$. Since $\eta$ is pullback from the top level moduli space, the dimension computation~\eqref{eq:dimWGamma} implies the claim.
\end{proof}

\subsection{The case $k = 0$ and conclusion}

The case $k=0$ has another exception similar to holomorphic abelian differentials: If $\mu \neq (0^n)$, then the functions are non-constant and a Riemann-Hurwitz argument shows that the codimension of the corresponding irreducible component~$Y$ in the ambient $\moduli[g',n']$ is $c_Y = g$. But if $\mu = (0^n)$ this bound fails dramatically, as $c_Y = 0$. This problem can indeed arise if there is a component on top level that has no markings and no vertical but only horizontal edges. The problem is remedied by the fact that on such components~$\xi$ is trivial. We organize this in the following proof by contracting exceptional components at the expense of~$\eta$-powers.
\par
\begin{prop} \label{prop:kzeroakill} 
The conclusion of Proposition~\ref{prop:knegetakill} still holds for $k=0$.
\end{prop}
\par
\begin{proof} Consider an irreducible closed substack $V \subset W_{\Gamma,\kappa} \subset W \setminus U$. If its generic point does not parametrize exceptional components use the argument in the proof of Proposition~\ref{prop:knegetakill}. Thus suppose otherwise and let~$Y$ be one such exceptional component. We may assume that $g(Y)>0$, since otherwise the preceding argument still works.
\par
We claim that we may trade one power of~$-\eta$ for restriction to a codimension one locus in some finite cover of~$V$ where the exceptional irreducible component~$Y$ is moved to some connected component of the lower level~$X^\bot$. Using the claim, repeat the process for all top level exceptional components. Observe that by Proposition~\ref{prop:CharofW}~ii) each such connected component also contains a marking. The process terminates, the latest after $t \leq g$ steps (and we have enough powers of~$eta$ at our disposal, as the exceptions to $2g-3+n \geq g$ are ruled out by the marking observation). At the end $c_Y \geq g_Y$ for every top level component and now~\eqref{eq:dimWGamma} gives 
\bes
\dim(W^\top_{\Gamma,\kappa}) - (2g-3+n) \leq -2g^\bot \leq 2t
\ees
and so taking the intersection with $\eta^{2g-3+n-t}$ gives zero.
\par
To justify the claim consider the clutching map given by the partial normalization at the nodes adjacent to the component~$Y$. Pull back the projectivized section space of the pullback of~$\cL$ via this clutching map and let $\wt{V}$ any closed substack mapping generically finitely onto~$V$, calling the map~$\theta$. On the component $\cY \to \wt{V}$ corresponding to~$Y$ of the pullback universal family the line bundle~$\cL$ is trivial and the universal section is a section $\cO(-1) \to \pi_*\cL|_Y = \cO_{\wt{V}}$ whose zero locus is $Z_{\Gamma,\kappa}$ the subscheme of sections that vanish along~$Y$. 
\end{proof}
\par
\begin{proof}[Proof of Proposition~\ref{prop:monoforkneg}]
Setting $u=2g-3+n$, the definition of the Chiodo class is the first equality sign in the following chain:
\bas
\mathsf C^{3g-3+n}_{g,n}(r,k,\mu)
&\= r^{4g-5+2n}\epsilon_{r*}c_{3g-3+n}(-R\pi_* \cT) \\
&\= (-1)^u r^{4g-5+2n} (q_r)*(\eta_\cT^u \cdot [Z_\cT]) \\
&\= (-1)^u  r^{2g-3+n} (q_\cL)*(\eta_\cL^u \cdot [Z_\cL]) \\
&\=  (-1)^u r^{2g-3+n} p_*(\logDR_\cL \cdot \eta^{u}) \,.
\eas
For the second equality we use Proposition~\ref{prop:fpower} and Proposition~\ref{prop:ZcompU} and the two statements Proposition~\ref{prop:knegetakill} and Proposition~\ref{prop:kzeroakill} for $k\leq 0$ only cycles supported in~$U$ matter. For the last we use them again together with Proposition~\ref{prop:ZlogDR} and the compatibility of the tautological class stated along with~\eqref{eq:defrho}. See Figure~\ref{cap:interpolating} for notation and compatibility of push-forward maps.
\end{proof}



\section{Wall crossing structure for top Chiodo coefficients}
\label{sec:chiodo}

In this section we study the wall-crossing for Chiodo coefficients. This will serve three purposes. First, it will complete the proof of monomiality, extending from $k \leq 0$ to general~$k$, starting with the $r$-dependent wall-crossing formula Proposition~\ref{prop:wall-crossing}. Second, the wall-crossing formula in the final form of Corollary~\ref{cor:coefficient-wall-crossing} will be the starting point of the rewritings towards KdV in the subsequent sections. Third, we will reduce the lower bound for~$r$ in the polynomiality to the bound $M(k,\mu)$ claimed in Theorem~\ref{thm:intromain}.
\par
In this section we work in the logarithmic convention using $A=(a_1,\ldots,a_n)$ for the type, where $a_i = m_i + k$ so that $k(2g-2+n) = \sum_i a_i$. Let $d= 3g-3+n$.

\subsection{From Pixton's graph formula to the wall-crossing}

The starting point is the following Pixton-type graph formula for the Chiodo classes stated by \cite[Proposition~4, Corollary~4]{JPPZ}, whose notation we will explain subsequently.
\par
\begin{prop}\label{prop:DRgraph}
  For any integral type $(k,A)$ and any integer $r>0$ large enough,
    \ba\label{eq:pixton-formula}
            \mathsf{C}_{g,n}(r,k,A)  \= & r^{2d} \sum_{\Gamma}\frac{r^{-h^1(\Gamma)}}{|\Aut(\Gamma)|} \sum_{\substack{0\leq w_e<r \\ \partial \bfw \equiv \bfdelta \ (r)}} \xi_{\Gamma} \int_{\barmoduli[g,n]} \\
            & \prod_{v \in V(\Gamma)}  \mathcal{V}_v(k/r) \prod_{i=1}^n e^{\cA(a_i/r;\psi_i)}\prod_{e=(h,h') \in E(\Gamma)} \cE(w_e/r;\psi_h,\psi_{h'})\,.
 \ea
where the sum runs over all dual stable graphs $\Gamma$ occurring in the boundary of $\barmoduli[g,n]$ and over all weightings~$\bfw = (w_e)_{e \in E(\Gamma)}$ congruent to the degree vector~$\bfdelta$ as defined below.
\end{prop}
\par
Abbreviate the summands on the right hand side by $\mathsf C_\Gamma(r,k,A)$. At every vertex $v \in V(\Gamma)$ we denote by $g_v$ the genus of the curve it represents, and by~$n_v$ the number of markings and edges connected to it and we let $\xi_\Gamma$ be the clutching map from the product of the moduli spaces $\barmoduli[g_v,n_v]$.
\par
For each vertex~$v$ we define $N_v=2g_v-2+n>0$ to be the local unprojectivized dimension and 
\be
\delta_v \= kN_v-\sum_{i\in v}a_i, \qquad \bfdelta\=(\delta_v)_{v\in V(\Gamma)}
\ee
to be the \emph{vertex degree} and \emph{multidegree vector} respectively. By definition their sum over all vertices vanishes, $\sum_{v}\delta_v \= 0$. On every edge $e$, we fix once per graph an auxiliary orientation and associate a weight $0\leq w_e < r$, where the \emph{weighting} $\bfw=(w_e)_{e\in E(\Gamma)}$ satisfies that on every vertex 
\[
(\partial \bfw)_v \= \sum_{e\text{ leaving }v} w_e - \sum_{e\text{ entering }v}w_e \equiv \delta_v \ (\mod r)\,.
\]
The functions associated to the vertices, marked points, and edges for every choice of weights are
\begin{align*}
    \mathcal{V}_v(z) & \= \exp \Bigg(\sum_{m\geq 1}\frac{(-1)^mB_{m+1}(z)}{m(m+1)}\kappa_m(v)\Bigg)\\
    \cA(z;\psi) & \= \sum_{m\geq 1}\frac{(-1)^{m-1}B_{m+1}(z)}{m(m+1)}\psi^m\\
    \cE(z;\psi,\psi') & \= \frac{1-\exp(\cA(z;\psi)+\cA(1-z;\psi'))}{\psi+\psi'}.
\end{align*}
where $B_m(z)$ is the $m$th Bernoulli polynomial, $\kappa_m(v)$ is the logarithmic $m$th kappa class on $\barmoduli[g_v,n_v]$, the psi-class $\psi_i$ corresponds to the marking $z_i$, and the psi-classes $\psi_h, \ \psi_{h'}$ correspond to the half edges forming the edge $e=(h,h')$.
\par
\medskip
\paragraph{\textbf{Graph theory terminology}} We define a \textit{cut} on the graph $\Gamma$ as a division of the vertices into two non-empty sets $V(\Gamma)\=V_1\sqcup V_2$ such that the subgraph $\Gamma_i=\Gamma|_{V_i}$ restricted to each $V_i$ is connected. We call $\Gamma_1,\Gamma_2$ the \textit{shores} of the cut. We define the \emph{subgraph genus} of $\Gamma_i$
to be $h_i=h^1(\Gamma_i)+\sum_{v\in V_i}g_v$. We index by $I_i$ the markings lying in $V_i$, and assume that there are $q$ \emph{cut edges} joining $V_1$ and $V_2$. These quantities obviously satisfy that $g = h_1 +h_2 +(q-1)$. We call $(h_1,I_1,q)$ a \emph{cut parameter}. An edge is called \emph{internal} if both endpoints belong to the same shore~$V_i$.
\par
\medskip
\paragraph{\textbf{The $r$-dependent wall crossing formula}} Consider the
space
\be
\Type(g,n) \= \Bigl\{(k;A=(a_1,\ldots,a_n))\in \mathbb{R}^{n+1}: \sum_{i=1}^n a_i \= k(2g-2+n)\Bigr\}
\ee
of \emph{real types} of strata. Inside this space we define for each cut~$V_1$ the \emph{wall}
\be \label{eq:walleq}
\sigma(V_1) \= \sigma(h_1,I_1,q) \= \Bigl\{(k;A):  k(2h_1-2+q+|I_1|) - \sum_{i\in I_1} a_i = 0\Bigr\} \subset \Type(g,n)
\ee
and abuse this notation also for the linear form whose vanishing locus is the wall. For each such wall~$\sigma = \sigma(h,I,q)$ there are in general several cuts~$V_1$ (not just~$V_1$ and~$V_1^c$) such that $\sigma(V_1) = \sigma$. We denote the union of these walls by
\be
\Wall(g,n) \=  \bigcup_{\text{$V_1$ cut}} \sigma(V_1) \,.
\ee
\par
A chamber is a connected component of the real space
$\Type(g,n)\setminus\Wall(g,n)$. By \cite[Proposition~3']{JPPZ} the Chiodo coefficient $\mathsf{C}_{g,n}(r,k,A)$ is for fixed $(k,A)$ a polynomial for $r$ large enough. We need the following more precise statement, folklore but we are not aware of a proof in the literature. Let $d=3g-3+n$.
\par
\begin{prop}\label{prop:chamber-polynomiality}
The Chiodo  coefficient $\mathsf{C}_{g,n}(r,k,A)$ of Proposition~\eqref{prop:DRgraph} is a piecewise polynomial with respect to $\Wall(g,n)$, more precisely on each chamber~$F$ there is a polynomial $\mathsf{C}^{F,j}_{g,n}(k,A)$  of degree $\leq 2d-j$ for every $0\leq j\leq 2d$, such that for every integral type $(k,A)$ in~$F$ and every $r>M(k,A)$
    \be
    \mathsf{C}_{g,n}(r,k,A) \= \sum_{j=0}^{2d}  \mathsf{C}^{F,j}_{g,n}(k,A) r^j
    \ee
    These polynomials agree on walls adjacent to two chambers.
\end{prop}
\par
For the proof we use a result of Berline and Vergne describing how a sum over lattice points changes when the equations defining the polytope vary \cite[Theorem~5.1(ii)--(iii)]{BV}. Let $T$ be a $m\times s$ full rank integer matrix and consider the closed polyhedron
\[
Q_\beta\=\{x\in\mathbb R_{\ge0}^{s}:Tx=\beta\} \qquad \text{for $\beta \in \bR^m$.}
\]
Assume that $\ker T\cap\mathbb R_{\ge0}^{s}=\{0\}$, so that every nonempty $Q_\beta$ is bounded. Assume also that $T$ is totally unimodular, meaning that every square minor is $0$, $1$ or $-1$. For a polynomial~$p$ of degree at most $D$, the sum
\[
P(\beta) \= \sum_{x\in Q_\beta\cap\mathbb Z^s}p(x)
\]
is polynomial in the parameter $\beta$ on each chamber, with degree at most $D+s-\operatorname{rank}T$. Here a wall is the span of any $m-1$ linearly independent columns of~$T$ and a chamber is a connected component of the complement of the walls. Total unimodularity ensures that the resulting functions are polynomials rather than just quasipolynomials.
\par
\begin{proof}[Proof of Proposition~\ref{prop:chamber-polynomiality}]
Fix a stable graph $\Gamma$. Expanding the factors $\mathcal V_v(k/r)$, $e^{\cA(a_i/r;\psi_i)}$ and $\cE(w_e/r;\psi_h,\psi_{h'})$, and integrating, gives
\begin{equation}\label{eq:weights-sum}
\mathsf C_\Gamma(r,k,A) \= \frac{r^{-h^1(\Gamma)}}{|\Aut(\Gamma)|}
\sum_{\substack{0\le w_e<r\\                 \partial\bfw\equiv\bfdelta\pmod r}}
W_\Gamma(r,k,A,\bfw),
\end{equation}
where $W_\Gamma$ is a polynomial in the displayed variables of total degree at most $2d$. Indeed, a vertex or marking term of codimension $m$ contains products of Bernoulli polynomials $\prod_{i=1}^{\ell}B_{j_i+1}(z)$ with $\sum_i j_i=m$ and $j_i\ge1$, hence has degree $m+\ell\le2m$ in $z$. An edge term of $\psi$-degree~$m$ contributes to codimension $m+1$ has degree at most $2(m+1)$ because of the numerator of~$\cE$. Every monomial of total degree~$j$ in the fractions $k/r$, $a_i/r$ and $w_e/r$ has denominator~$r^j$ and numerator of degree~$j$. Since $j\le2d$, multiplication by $r^{2d}$ gives a polynomial in $r,k,A,\bfw$ of total degree~$2d$.
\par
Assume $r>M(k,A)$ as in~\eqref{eq:M}. Every vertex subset $U$ satisfies
\[
|\delta(U)| \,:=\, |\sum_{v \in U} \delta_v |
\,\le\, M(k,A)<r.
\]
Write $\partial\bfw=\bfdelta+r\bfnu$. The bound $|(\partial\bfw)_v|\le |E(\Gamma)|r$ shows that all possible $\bfnu$ belong to the fixed finite set
\[
\mathcal N_\Gamma :=\Bigl\{\bfnu\in\mathbb Z^{V(\Gamma)}:
\sum_v\nu_v=0,\quad |\nu_v|\le |E(\Gamma)|+1 \Big\},
\]
independently of $(r,k,A)$. For each such $\bfnu$, define the closed \emph{flow polytope}
\begin{equation}\label{eq:flow-polytope}
    P_{\bfnu}(\bfdelta) \= \{\bfw\in[0,r]^{E(\Gamma)}:
    \partial\bfw=\bfdelta+r\bfnu\}
\end{equation}
thinking of the weights as flows through pipes of capacity~$r$ with prescribed (positive or negative) defect at each vertex. The flow polytope has dimension at most $h^1(\Gamma)$, since $\Gamma$ is connected and hence its incidence matrix has rank $|V(\Gamma)|-1$.
\par
To apply \cite[Theorem~5.1(ii)]{BV}, introduce $\bfz=r\mathbf1-\bfw$, so that the bounds $0\le w_e\le r$ become $\bfw,\bfz\ge0$ and   $\bfw+\bfz=r\mathbf1$. Let $B$ be the incidence matrix with one redundant vertex row removed, and define
\[
T:=\begin{pmatrix}B&0\\ I_{|E(\Gamma)|} &I_{|E(\Gamma)|} \end{pmatrix}.
\]
The flow polytope is therefore described by
\[
T\begin{pmatrix}\bfw\\ \bfz\end{pmatrix}
\=
\begin{pmatrix}
(\bfdelta+r\bfnu)_{\mathrm{red}}\\
r\mathbf1
\end{pmatrix},
\qquad \bfw,\bfz\ge0,
\]
where $\mathrm{red}$ indicates the omitted vertex entry. Since~$T$ has full row rank and is totally unimodular, the hypotheses of Berline-Vergne are met.
\par
We now identify the possible walls. Let $\bfw=(w_e)$ be a vertex of the flow polytope~$P_{\bfnu}$. The edges satisfying $0<w_e<r$ form a forest, since in the presence of a cycle we can write~$\bfw$ as a non-trivial convex combination by perturbing~$\bfw$ by a small amount around the cycles. Thus all vertices of any~$P_\bfnu$ can be found by choosing a spanning tree and assigning $0$ or $r$ to each edge outside it. For each such choice, the flow equations uniquely determine the weights on the tree. Cutting a tree edge~$e$ and summing the flow equations over the vertices~$V_1$ of one shore gives
\[
w_e\=\pm\delta(V_1)+r\ell,\qquad \ell\in\mathbb Z,
\]
because every other edge joining the two shores has already been assigned weight $0$ or $r$. As we vary the parameters on the tree edges, the solution satisfies the bounds $0\le w_e\le r$ until one of the weights on the tree reaches an endpoint, $0$ or $r$. Thus the set of parameter values for which these bounds hold can change only along equations $\delta(V_1)+r\ell=0$. The bound $|\delta(V_1)|<r$ forces $\ell=0$ and we obtain one of the walls as in~\eqref{eq:walleq}
\par
If the summation in~\eqref{eq:weights-sum} was over $0 \leq w_e \leq r$ we could, for $(k,A)$ in the interior of a chamber $F$ and $r>M(k,A)$, now apply \cite[Theorem~5.1(ii)]{BV} to give a polynomial of degree at most $2d+h^1(\Gamma)$ for each $\bfnu\in\mathcal N_\Gamma$. Summing over the elements of $\mathcal N_\Gamma$ and multiplying by $r^{-h^1(\Gamma)}$ yields a Laurent polynomial whose $r^j$-coefficient has degree at most $2d-j$. If additionally $(k,A)$ is integral, \cite[Proposition~$3''$]{JPPZ}, applied to the coefficients of $W_\Gamma$ in $r$, gives eventual divisibility by $r^{h^1(\Gamma)}$. Summing over $\Gamma$ would prove all the assertions, given that \cite{BV} also includes the boundary extension agreement.
\par
To deal with the half-open cone condition $w_e < r$, we apply the following rewriting. Since $B_j(0)=B_j(1)$ for $j\ge2$, the edge factors satisfy $\cE(0;\psi,\psi')=\cE(1;\psi,\psi')$. Expand their product using the trivial sum decomposition
\[
\cE(w_e/r;\psi,\psi')
\=
\cE(0;\psi,\psi')
+
\bigl(\cE(w_e/r;\psi,\psi')-\cE(0;\psi,\psi')\bigr).
\]
In each term, let~$\Gamma_1 \subset \Gamma$ be the subgraph with all vertices but only the edges where the first summand has been picked. For the edges in~$\Gamma_1$ we may specify~$w_e$ arbitrarily on the complement of a spanning forest, so there are $r^{h^1(\Gamma_1)}$ choices. On the remaining edges the condition $\partial \bfw = \bfdelta \mod r$ becomes the (term-dependent) condition
\[ \sum_{e\text{ leaving }U}w_e - \sum_{e\text{ entering }U}w_e
\equiv \sum_{v\in U}\delta_v \pmod r \quad \text{for every component~$U$ of~$\Gamma$.}
\]
We gained that those remaining edge factors vanish at $w_e=0,r$, so allowing $w_e=r$ to have a closed polytope does not change the sum.  Writing $r^{-h^1(\Gamma)} = r^{-h^1(\Gamma_1)} r^{-h^1(\Gamma/\Gamma_1 )}$, the first factor cancels the choices on the edges of~$\Gamma_1$ and leaves as second factor the term by which we have automatic divisibility when considering the choices on the remaining edges as assignment for the quotient graph $\Gamma/\Gamma_1$.
\end{proof}
\par
Given the chamber-wise polynomiality, we next determine
\par
 \begin{prop}\label{prop:wall-crossing} The wall crossing function for $\mathsf{C}_{g,n}(r,k,A)$ for a wall $\sigma=0$ other than $\{k=0\}$, crossed at a point lying on no other distinct wall, is given by
    \[
    \Delta\mathsf{C}_{g,n}\=\sum_{(h_1,I_1,q)}\frac{r}{q!}\sum_{\substack{t_1\ldots,t_q>0\\t_1+\cdots+t_q=\sigma}}\Bigg(\prod_{i=1}^q t_i\Bigg)\mathsf{C}_{h_1,|I_1|+q}(r,k,(A_{I_1},\bold{t}))\mathsf{C}_{h_2,|I_2|+q}(r,k,(A_{I_2},-\bold{t}))
    \]
    where $\bold{t}=(t_1\ldots,t_q)$, and $A_{I_i}$ are the restriction of the types to~$V_i$ respectively. The outer sum runs over the cut parameters such that $\sigma(h_1,I_1,q)=\sigma$.
\end{prop}
 \par
For the proof we need some preparation in the next subsection.
 
\subsection{Integer points on polytopes}
\label{sec:integerpoints}

For fixed $\Gamma$, only the edge-weight sums of the terms $\cE(w_e/r; \psi, \psi')$ in \eqref{eq:pixton-formula} have wall crossings. We prove Proposition~\ref{prop:wall-crossing} by focusing on them. We treat them coefficientwise in the half-edge psi-classes. For an edge $e=(h,h')$ and nonnegative integers $p_e,q_e$, set
\[
\cE_{p_e,q_e}(w,r)
\=
[\psi^{p_e}(\psi')^{q_e}]
\cE(w/r;\psi,\psi').
\]
Writing $\bfp =((p_e,q_e))_{e\in E(\Gamma)}$, define
\begin{equation}\label{eq:E-definition}
    E_{\Gamma,\bfp}(\bfdelta,r)
    \=
    r^{-h^1(\Gamma)}
    \sum_{\substack{0\le w_e<r\\
                    \partial\bfw\equiv\bfdelta\mod r}}
    \prod_e\cE_{p_e,q_e}(w_e,r).
\end{equation}
Indeed, for a fixed stable graph~$\Gamma$ the contribution to~\eqref{eq:pixton-formula}  is
\begin{equation}\label{eq:graph-E-reduction}
    \begin{aligned}
        \mathsf C_\Gamma(r,k,A)
        \={}&
        \frac{r^{2d}}{|\Aut(\Gamma)|}
        \sum_{\bfp}E_{\Gamma,\bfp}(\bfdelta,r)\\
        &\quad\cdot
        \int_{\prod_v\barmoduli[g_v,n_v]}
        \prod_v\mathcal V_v(k/r)
        \prod_{i=1}^n e^{\cA(a_i/r;\psi_i)}
        \prod_{e=(h,h')}\psi_h^{p_e}\psi_{h'}^{q_e}.
    \end{aligned}
\end{equation}
The integral $E_{\Gamma,\bfd}$ is multiplied by is a polynomial in $k/r,A/r$, so it suffices to study \eqref{eq:E-definition}. In the end only choices~$\bfp$ with $\sum_e(p_e+q_e)\le d -|E(\Gamma)|$ will contribute. 
\par
To study the wall-crossing we parametrize a segment across a wall. Choose a real vector $\bfvarepsilon$ of total sum zero and write
\[
\bfdelta^s \=\bfdelta^0+s\bfvarepsilon,\qquad -1\le s\le1,
\quad \text{with end points $\bfdelta^\pm \=\bfdelta^0\pm\bfvarepsilon$.}
\]
In the sequel we assume moreover that $\bfdelta^+$ is integral and
\begin{equation}\label{eq:general-crossing}
|\bfdelta^s(U)|<r\quad \text{if } \varnothing\ne U\subsetneq V(\Gamma),
\quad \text{and} \quad
\bfdelta^s(U)\ne0\quad \text{if }
0<|s|\le 1, 
\end{equation}
i.e., the segment $\bfdelta^s$ meets walls only at $s=0$, though more than one cut may define this wall. Our wall crossing goal is to find simple expressions for
\be\label{eq:E-jump-definition}
\Delta E_{\Gamma,\bfp}(\bfdelta^+,r)
\= E^+_{\Gamma,\bfp}(\bfdelta^+,r) - E^-_{\Gamma,\bfp}(\bfdelta^+,r).
\ee
\par
Berline--Vergne's analytic continuation \cite[Theorem~5.1(ii)--(iii)]{BV} provides a general answer for this. We abbreviate $P_{\bfnu}^\pm=P_{\bfnu}(\bfdelta^\pm)$ for the flow polytopes at the endpoints of the segment.
\par
\begin{definition}\label{def:continuation}
For each nonempty face $F$ of $P_{\bfnu}^-$ define the corresponding (possibly unbounded) \emph{virtual polytope} 
\begin{equation}\label{eq:face-region}
C_F^+
\=
\left\{
\bfw \in\mathbb R^{E(\Gamma)}
\;\middle|\;
\begin{aligned}
\partial\bfw &=\bfdelta^++r\bfnu,\\
w_e&\ge0 &&\text{if }F\subseteq\{w_e=0\}\\
w_e&\le r &&\text{if }F\subseteq\{w_e=r\}
\end{aligned}
\right\}
\end{equation}
by retaining the flow equation at the new parameter $\bfdelta^+$ and precisely the boundary equations that hold on~$F$. Then define the \emph{analytic continuation of the indicator function} to be
\begin{equation}\label{eq:continued-indicator}
\chi^-_{\bfnu}(\bfw)
    \=
    \sum_{\varnothing\ne F\le P_{\bfnu}^-}
    (-1)^{\dim F}\mathbf1_{C_F^+}(\bfw)\,.
    \end{equation}
\end{definition}
\par
We can then evaluate~$E^-_{\Gamma,\bfp}(r,\cdot)$ at the point~$\bfdelta^+$ using this analytic continuation:
\par
\begin{lemma}\label{le:E-wallcrossing}
Suppose that $\cE_{p_e,q_e}(z,r)$ vanishes at $z=0$ and $z=r$ for every $e$. Then the wall crossing of the edge coefficients is
\begin{equation}\label{eqn:E-wallcrossing}
\Delta E_{\Gamma,\bfp} (\bfdelta^+,r)
\= r^{-h^1(\Gamma)}
\sum_{\substack{\bfw\in\mathbb Z^{E(\Gamma)}\\
                \partial\bfw \equiv\bfdelta^+\mod r}} \,
L(\bfw)\prod_e \cE_{p_e,q_e}(w_e,r)\,,
\end{equation}
where
$\bfnu(\bfw)\= (\partial\bfw-\bfdelta^+)/{r}$ and
$L(\bfw) \=
\mathbf1_{[0,r]^{E(\Gamma)}}(\bfw) -\chi^-_{\bfnu(\bfw)}(\bfw)\,.$
\end{lemma}
\par
\begin{proof}
By the vanishing hypothesis we can work with the closed polytope with bounds $0\le w_e\le r$. By \cite[Theorem~5.1(ii)--(iii)]{BV} and the total unimodularity of the matrix~$T$ verified in Proposition~\ref{prop:chamber-polynomiality}, the negative-chamber polynomial evaluated at $\bfdelta^+$ is 
    \begin{equation}\label{eq:Eminus-continuation}
    E^-_{\Gamma,\bfp}(\bfdelta^+,r)
    \=
    r^{-h^1(\Gamma)}
    \sum_{\bfnu\in\mathcal N_\Gamma}
    \sum_{\substack{\bfw\in\mathbb Z^{E(\Gamma)}\\
                    \partial\bfw=\bfdelta^++r\bfnu}}
    \chi^-_{\bfnu}(\bfw)
    \prod_e\cE_{p_e,q_e}(w_e,r),
    \end{equation}
Here $\mathcal N_\Gamma$ is the finite set defined in Proposition~\ref{prop:chamber-polynomiality}. The expression for $E^+$ replaces $\chi^-_{\bfnu}$ by the box indicator. Outside $\mathcal N_\Gamma$, the negative polytope $P_\nu^-$ is empty. Subtract the two expressions to get the claimed formula.
\end{proof}
\par
In this lemma the $\bfw$-dependence is already (almost) exclusively in the function $L(\bfw)$, which in our case is much simpler than in the general case of Berline-Vergne. First, this is particularly striking in the case when the wall is determined by a unique cut, see~\eqref{eq:Lforsimplecut} below, which can already be seen experimentally testing a multi-banana graph~$\Gamma$. Second, we can use that~$r$ is large compared to the parameters of the cut, resulting in only two solutions for~$w_e$ in~\eqref{eq:weconstraints}. Third and most important, the equations are determined by a flow in a graph, so that a graphic matroid is in the background, which we use already in the passage to~\eqref{eq:Farkasapplied}.
\par
Concretely, to evaluate $\chi^-_{\bfnu}$ we need to know on which side of the faces of $P_\bfnu^-$ a given point~$\bfw$ lies. This is the setting of Farkas' lemma (e.g.\ \cite[Corollary~7.1d, p.~89]{Sch86}), which states that a real system of linear equations $Tx=\beta$ has a non-negative solution $x\ge0$ if and only if
\be \label{eq:Farkas}
y^{\mathsf T}\beta\ge0
\qquad\text{for every $y$ satisfying $T^{\mathsf T}y\ge0$.}
\ee
In our particular setting introduce as above $\bfz=r\mathbf1-\bfw$. The equations and bounds defining $P_{\bfnu}(\bfdelta^s)$ become
\begin{equation}\label{eq:yz-coordinates}
\partial\bfw \=\bfdelta^s+r\bfnu,
\qquad
\bfw+\bfz \= r\mathbf1,
\qquad
\bfw,\bfz\ge0\,.
\end{equation}
Consequently, setting 
\[
x\=(\bfw,\bfz),\qquad Tx \=(\partial\bfw,\bfw+\bfz), \qquad
\beta^s\=(\bfdelta^s+r\bfnu,r\mathbf1),
\]
then the dual variables are $y\=(\bfu,\bfzeta)$. With $u_e=u_{\mathrm{tail}(e)}-u_{\mathrm{head}(e)}$ we have $T^{\mathsf T} y=(u_e+\zeta_e,\zeta_e)_{e\in E}$. Adding a constant to $\bu$ changes neither $T^{\mathsf T} y$ nor $y^{\mathsf T}\beta^s$, since $\sum_v(\delta^s_v+r\nu_v)=0$. So we may take $(\bfu,\bfzeta)\in W:=(\bR^V/\bR\mathbf 1)\times\bR^E$.
\par
Now~\eqref{eq:Farkas} says that $P_{\bfnu}(\bfdelta^s)\neq\emptyset$ if and only if
\be \label{eq:Farkasapplied}
\lambda^s(\bfu,\bfzeta)\geq 0
\quad \text{for all $(\bfu,\bfzeta)\in W$ with} \quad
(u_e+\zeta_e, \zeta_e)_{e \in E} \geq 0
\ee
where 
\ba  \label{eq:deflambda}
\lambda^s(\bfu,\bfzeta) \=
y^T \beta \= \sum_vu_v(\delta_v^s+r\nu_v)+r\sum_e\zeta_e \,.
\ea
For later use we note that if $(\bw,\bz)$ satisfies the equalities~\eqref{eq:yz-coordinates}, then 
\be \label{eq:lambdarewrite}
\lambda^s(\bfu,\bfzeta) \= \sum_e\bigl((u_e+\zeta_e)w_e+\zeta_e z_e\bigr)\,.
\ee
We have thus translated the core problem into cone geometry for which
we need some notation and a preliminary lemma. Let $\mathscr C(W)$ be the real span of indicators of closed polyhedral cones in~$W$. For such a cone $C$, define
\[
C^*\=\{\lambda\in W^*:\lambda(v)\geq0
      \text{ for all }v\in C\}.
\]
A cone $H$ is \emph{pointed} if $H\cap(-H)=\{0\}$, and $\operatorname{relint}H$ denotes its interior in its linear span. The first statement in the following lemma is Lawrence's polarity theorem \cite[Theorem~16, p.~323]{L88}.
\par
\begin{lemma}\label{le:cone-duality}
    There is a unique linear map
    \[
    \mathcal D:\mathscr C(V)\longrightarrow\mathscr C(V^*),
    \qquad
    \mathcal D(\mathbf1_C)=\mathbf1_{C^*}.
    \]
If $H \subset W$ is a nonzero closed pointed polyhedral cone, then
for any $\lambda \in W^*$
    \begin{equation}\label{eq:cone-relint-duality}
    \mathcal D(\mathbf1_{\operatorname{relint}H})(\lambda)
    \=
    (-1)^{\dim H}
    \mathbf1_{\{
    \lambda(v)<0\text{ for all }v\in H\setminus\{0\}
    \}}.
    \end{equation}
    For $H=\{0\}$, the image is $1$.
\end{lemma}
\par
\begin{proof}
For the second, suppose $H\ne\{0\}$ and put $h=\dim H$. Applying $\mathcal D$ to Euler's face relation gives
\[
\mathcal D(\mathbf1_{\operatorname{relint}H})(\lambda)
\=
\sum_{G\leq H}(-1)^{h-\dim G}\mathbf1_{G^*}(\lambda).
\]
Choose a linear form $\ell$, positive on $H\setminus\{0\}$, and set $Q=H\cap\{\ell=1\}$. The nonzero faces of $H$ meet $Q$ in its nonempty faces, so the preceding sum is
    \[
    \mathcal D(\mathbf1_{\operatorname{relint}H})(\lambda)
    \=
    (-1)^h\Bigl(
    1-\sum_{{\varnothing\ne F\leq Q, \,\,
                      \lambda|_F\geq0}}
    (-1)^{\dim F}
    \Bigr).
    \]
    If $\lambda<0$ throughout $Q$, no face occurs in
    the sum. Otherwise, choose $\epsilon>0$ so small
    that every vertex with negative $\lambda$-value
    satisfies $\lambda<-\epsilon$. The polytope $Q\cap\{\lambda\geq-\epsilon\}$ is nonempty, so its Euler sum is $1$.
    
    For a face $F$ meeting both sides of $\lambda=-\epsilon$, the two faces $F\cap\{\lambda\ge-\epsilon\}$ and $F\cap\{\lambda=-\epsilon\}$ have dimensions $\dim F$ and $\dim F-1$.
    Their Euler terms cancel. The remaining faces
    are exactly those on which $\lambda\geq0$, so the displayed face sum equals $1$. This proves \eqref{eq:cone-relint-duality}. For $H=\{0\}$, the assertion follows from $\{0\}^*=V^*$.
\end{proof}
\par
Aiming for a simple expression of~$L(\bfw)$ we do not work with the cone~\eqref{eq:Farkasapplied} but rather with the twisted version 
\be \label{eq:defconeC}
C(\bfw,\bfz) \=
\{(\bfu,\bfzeta):
w_e(u_e+\zeta_e)\ge0,\;
(r-w_e)\zeta_e\ge0
\text{ for every }e\}.
\ee
in which the inequalities for the edges with weight exterior to the assigned capacity
\[
E_{\mathrm{ext}} \=\{e:w_e<0\text{ or }w_e>r\},\qquad
m\=|E_{\mathrm{ext}}|.
\]
one of the two inequalities has been reversed. Let $C'(\bfw,\bfz) \subseteq C(\bfw,\bfz)$ be the half-open cone that requires additionally the conditions
\[
u_e+\zeta_e<0\quad\text{if $w_e<0$}
\qquad \text{and} \qquad
\zeta_e<0\quad\text{if $w_e>r$}
\]
that arise from inclusion-exclusion in the following proof.
\par
\begin{lemma}\label{le:continuation-faces} Let $\bfw\in\Z^{E(\Gamma)}$ satisfy $\partial\bfw\equiv\bfdelta^+ \mod r$ and suppose that $w_e \not\in\{0,r\}$ for all~$e$. Then the cone $C = C(\bfw,\bfz)$ is pointed and the functional $\lambda^0$ in non-negative on~$C$. Consequently $C_0(\bfw,\bfz) =C\cap\ker\lambda^0$  is a face, and
    \begin{equation}\label{eq:L-cone}
L(\bfw)
\=    \sum_{\substack{\{0\}\ne H\le C_0(\bfw,\bfz)\\
                     \operatorname{relint}H\subseteq C'}}
    (-1)^{m+\dim H+1}
\end{equation}
where $H$ is a face of $C_0(\bfw,\bfz)$ and $\bfz=r\mathbf1-\bfw$ throughout. 
\par
For each such~$H$ consider the connected components  $B_1,\ldots,B_b$ of the
subgraph on~$V(\Gamma)$ given by the edges on which both defining inequalities of~$C$ are equalities on~$H$. These satisfy
    \be \label{eq:Hdim}
    \dim H\=b-1 \qquad \text{and}
    \qquad
    \bfdelta^0(B_i) \=0
    \quad\text{for every }i.
\ee
\end{lemma}
\par
\begin{proof} We first rewrite~$L(\bfw)$ and $\chi^-_{\bfnu}(\bfw) $ using Farkas' criterion and then turn to the precise description of the face~$H$ and the ambient~$C_0$. In the definition of $\chi^-_{\bfnu}(\bfw)$, the sum runs over nonempty faces $F$ of $P^-_{\bfnu}$. Using a new coordinate~$\bfy$ for these cones since~$\bfw$ is taken as the point of evaluation, such a face contributes precisely when it is contained in none of the hyperplanes $y_e=0$ with $w_e<0$ or $y_e=r$ with $w_e>r$: otherwise its associated region $C_F^+$ imposes a bound violated by $\bfw$. We rewrite this 'none of'-condition by inclusion-exclusion. For $A\subseteq E_{\mathrm{ext}}$, let 
    \bes
    P^-_{\bfnu,A}(\bfw)
    \=
    \left\{
    \bfy\in P^-_{\bfnu}:
    \begin{array}{ll}
    y_e=0 & \text{if }e\in A\text{ and $w_e<0$}\\
    y_e=r & \text{if }e\in A\text{ and $x_e>r$}
    \end{array}
\right\}.
\ees
For each $A\subseteq E_{\mathrm{ext}}$, their intersection $P^-_{\bfnu,A}$ is either empty or a polytope. Euler's face relation says that the alternating sum over its nonempty faces is $1$ when it is nonempty, and $0$ otherwise. Hence
    \begin{equation}\label{eq:cut-face-feasibility}
    \begin{aligned}
    \chi^-_{\bfnu}(\bfw)
    \=
    \sum_{A\subseteq E_{\mathrm{ext}}}(-1)^{|A|}
    \sum_{\varnothing\ne F\le P^-_{\bfnu,A}(\bfw)}
    (-1)^{\dim F}
    \=
    \sum_{A\subseteq E_{\mathrm{ext}}}(-1)^{|A|}
    \mathbf1_{\{P^-_{\bfnu,A}(\bfw)\ne\varnothing\}}.
    \end{aligned}
    \end{equation}
Now consider the application of Farkas' lemma~\eqref{eq:Farkasapplied} that characterizes non-emptiness of $P^-_{\bfnu}$. To characterize non-emptiness of $P^-_{\bfnu,A}(\bfw)$, fixing $y_e=0$ removes $u_e + \zeta_e \geq 0$,  fixing $y_e=r$, removes $\zeta_e \geq 0$. The remaining inequalities define the cone 
\[
C_A\= C_A(\bfw) \= 
\left\{(\bfu,\bfzeta):
\begin{aligned}
u_e+\zeta_e\ge0,\quad \zeta_e\ge0
&\qquad\text{if }e\notin A,\\
\zeta_e\ge0
&\qquad\text{if }e\in A\text{ and $w_e<0$}\\
u_e+\zeta_e\ge0
&\qquad\text{if }e\in A\text{ and $w_e>r$}
\end{aligned}
\right\}.
\]
Farkas' lemma now gives 
\be \label{eq:FarkasPminus}
\mathbf1_{\{P^-_{\bfnu,A}\ne\varnothing\}} \=
\mathbf1_{C_A^*}(\lambda^-)\=
\mathcal D(\mathbf1_{C_A})(\lambda^-)\,.
\ee
\par
The second step is to replace the alternating sum by characteristic functions over half-open cones, i.e. we claim that
\be
\sum_{A\subseteq E_{\mathrm{ext}}}
(-1)^{|A|}\mathbf1_{C_A}
\=
(-1)^m\mathbf1_{C'}.
\ee
For this suppose $(\bfu,\bfzeta)\in C'$. If $A\ne E_{\mathrm{ext}}$, choose
$e\in E_{\mathrm{ext}}\setminus A$. The cone $C_A$ still requires $u_e+\zeta_e\ge0$ when $w_e<0$, or $\zeta_e\ge0$ when $w_e>r$. This contradicts the corresponding strict inequality defining~$C'$, so $\mathbf1_{C_A}(\bfu,\bfzeta)=0$. For $A=E_{\mathrm{ext}}$, all these inequalities have been removed, and the remaining inequalities hold on $C'$. 
\par
Conversely suppose $(\bfu,\bfzeta)\notin C'$. If $ (\bfu,\bfzeta)\notin C_{E_{\mathrm{ext}}}$,  then every indicator vanishes, since $C_A\subseteq C_{E_{\mathrm{ext}}}$. If $(\bfu,\bfzeta)\in C_{E_{\mathrm{ext}}}$, some $e\in E_{\mathrm{ext}}$ satisfies
 \[
u_e+\zeta_e\ge0\quad\text{when }w_e<0,
\qquad\text{or}\qquad
\zeta_e\ge0\quad\text{when }w_e>r.
\]
For every $A$ not containing $e$, passing from $C_A$ to $C_{A\cup\{e\}}$ removes precisely this
satisfied inequality. Then $\mathbf1_{C_A}(\bfu,\bfzeta)= \mathbf1_{C_{A\cup\{e\}}}(\bfu,\bfzeta)$. As these indicators have different signs, all the summands cancel at $(\bfu,\bfzeta)$, proving the claim.
\par
Applying the linearity of $\mathcal D$ to   \eqref{eq:cut-face-feasibility} now and using~\eqref{eq:FarkasPminus} gives
    \begin{equation}\label{eq:cut-duality}
    \chi^-_{\bfnu}(\bfw) \=
(-1)^m\mathcal D(\mathbf1_{C'})(\lambda^-) \= (-1)^m
   \sum_{\substack{H\le C\\
                    \operatorname{relint}H\subseteq C'}}
    \mathcal D(\mathbf1_{\operatorname{relint}H})(\lambda^-),  
\end{equation}
since each strict inequality defining $C'$ either holds throughout the relative interior of a face of~$C$  or fails throughout it. By Lemma~\ref{le:cone-duality}, a nonzero face~$H$ contributes the right hand side of~\eqref{eq:cut-duality} only if $\lambda^-$ is strictly negative on that face away from the origin.
\par    
We determine these faces by following $\lambda^s$ along the segment $s \in [-1,1]$ and prove the other claims about~$C$ along the way. The functional $\lambda^+$ from~\eqref{eq:deflambda} for $s=1$ is positive on  $C\setminus\{0\}$ by~\eqref{eq:lambdarewrite}, since its vanishing and $w_e\ne 0,r$ forces $\zeta_e=u_e=0$ for all~$e$. Thus~$\bfu$ vanishes identically and~$C$ is pointed.
\par
It suffices to follow $\lambda^s$ on the extreme rays, since they generate every face of~$C$. On such a ray, call an inequality \emph{active} when it holds with equality. Edges with both inequalities active satisfy $u_e=\zeta_e=0$. Let~$b$ be the number of connected components of the active subgraph and
let~$f$ count the edges with neither inequality active. An edge with exactly one active inequality has $\zeta_e=0$ or $\zeta_e=-u_e$; each of the other~$f$ edges leaves~$\zeta_e$ free. The active equations therefore leave $b-1+f$ parameters. Since the ray is one-dimensional,
 \[
 b-1+f\=1\,.
 \]
\par
This leaves two possibilities: If $b=1$, then $f=1$ and $\lambda^s=r\zeta_e=\lambda^+>0$, independently of~$s$. Otherwise $b=2$ and $f=0$. Normalize~$\bfu$ to be $\pm1$ on one connected component~$B_1$ and zero on the other. Then every $\zeta_e$ is integral, so
    \[
    \lambda^s \=\pm\bfdelta^s(B_1)+r\ell,
    \qquad \ell\in\mathbb Z.
    \]
At a zero of this expression, the bound $|\bfdelta^s(B_1)|<r$ forces $\ell=0$. The condition~\eqref{eq:general-crossing} then forces $s=0$. Thus an extreme ray can change sign only at the wall.
\par
Since $\lambda^+$ is positive on every extreme ray,
$\lambda^0$ is nonnegative on $C$. Consequently,
\[
C_0=C\cap\ker\lambda^0
\]
is a face. Every extreme ray outside $C_0$ remains
positive at $\lambda^-$. On $C_0$, the affine
dependence on $s$ gives
\[
\lambda^-+\lambda^+=2\lambda^0=0,
\]
hence $\lambda^-<0$ on $C_0\setminus\{0\}$.
Therefore a nonzero face satisfies the negativity
condition of Lemma~\ref{le:cone-duality} precisely
when it is contained in $C_0$: any other face
contains an extreme ray where $\lambda^->0$.
\par    
The zero face belongs to $C'$ exactly when $m=0$. Applying Lemma~\ref{le:cone-duality} to the sum in~\eqref{eq:cut-duality} gives
    \[
    \mathcal D(\mathbf1_{C'})(\lambda^-)
    \=
    \mathbf1_{\{m=0\}}
    +
    \sum_{\substack{\{0\}\ne H\le C_0\\
                    \operatorname{relint}H\subseteq C'}}
    (-1)^{\dim H}.
\]
Since $\mathbf1_{[0,r]^{E(\Gamma)}}(\bfw)=\mathbf1_{\{m=0\}}$, substituting the last formula into~\eqref{eq:cut-duality} yields the claimed form of~$L(\bfw)$.
\par
Finally we address the descriptions of the components $B_i$ associated with a
face $H\le C_0$. Every edge has at least one active inequality on~$H$. Otherwise, at a point of $\mathrm{relint} H$ both inequalities of such an edge~$e$ are strict, and decreasing $\zeta_e$ slightly gives a point of~$C$, since~$\zeta_e$ occurs in no other inequality, at which $\lambda^0<0$. This contradicts $\lambda^0\geq 0$ on~$C$.
Every other edge therefore has exactly one active inequality, which determines $\zeta_e$ as either $0$ or $-u_e$. Thus the active equations leave precisely the $b$ values for~$u_e$ on the connected components, denoted by~$u_{B_i}$, modulo a common constant. The remaining inequalities are strict on $\operatorname{relint}H$ and impose no further    linear equations. Therefore $\dim H=b-1$.
\par    
Substituting these expressions for $\zeta_e$ into $\lambda^0$, which vanishes on $\operatorname{span}H$,  gives
\[
0\=\lambda^0 \=\sum_{i=1}^b
u_{B_i}\bigl(\bfdelta^0(B_i)+r\ell_i\bigr),
\qquad \ell_i\in\mathbb Z.
\]
Independence of the $u_{B_i}$ implies
\[
\bfdelta^0(B_i)+r\ell_i \=0
\qquad\text{for every }i.
\]
Now $|\bfdelta^0(B_i)|<r$ forces $\ell_i=0$, so $\bfdelta^0(B_i)=0$.
\end{proof}
\par
For the next lemma, choose a cut $V(\Gamma)=V_1\sqcup V_2$, orient its
edges from~$V_1$ to~$V_2$, and strengthen the crossing condition  to the condition that the wall is defined by only one cut:
\begin{equation}\label{eq:isolated-crossing}
\bfdelta^s(U)\=0\quad\Longleftrightarrow\quad
s\=0\text{ and $U\in\{V_1,V_2\}$}\
\end{equation}
for every nonempty proper vertex subset $U$. This scope suffices for Proposition~\ref{prop:wall-crossing}, i.e.\ for walls with $k \neq 0$. Label the shores so that $0<\sigma=\bfdelta^+(V_1)$. Then $\sigma<r$ by~\eqref{eq:general-crossing}.
\par
\begin{lemma}\label{le:cut-atom}
    Assume moreover that $\bfdelta^+$ is integral, and let
    $\bfw\in\mathbb Z^{E(\Gamma)}$ satisfy
    \[
    \partial\bfw\equiv\bfdelta^+\pmod r,
    \qquad w_e\notin\{0,r\}\quad\text{for every }e.
    \]
    Then $L(\bfw)=0$ unless every internal weight satisfies $0<w_e<r$ and the weight on cut edges can be written as
    \be \label{eq:weconstraints}
    w_e\in\{t_e,t_e+r\},
    \qquad t_e\in\mathbb Z_{>0},
    \qquad \sum_{e\text{ cut}}t_e=\sigma.
    \ee
If these conditions hold,
    \be \label{eq:Lforsimplecut}
    L(\bfw)\=(-1)^{\#\{e\text{ cut}\,:\,w_e>r\}}.
    \ee
\end{lemma}
\par
\begin{proof} We continue with the notation of Lemma~\ref{le:continuation-faces}. Every extreme ray~$H$ of $C_0$ determines by~\eqref{eq:Hdim} two components $B_1,B_2$, which are the $V_1,V_2$ determined by the cut. We determine these rays. Let $(\bfu,\bfzeta)$ be a generator of~$H$. As in the previous proof~$\bfu$ must be constant on each~$V_i$. We may normalize it to be~$\pm 1$ on~$V_1$ and zero on~$V_2$. From $\lambda^s(\bfu,\bfzeta)=c\,\bfdelta^s(V_1)+r\ell$ and the special value $\lambda^0(\bfu,\bfzeta)=0$ and $\bfdelta^0(V_1)=0$, we get $\ell=0$. So $\lambda^+(\bfu,\bfzeta)= \pm \sigma$, in fact with plus sign due to the positivity. Every edge has an inequality that is active on~$H$, as we saw in the previous proof On an internal edge $u_e=0$, so the active inequality forces $\zeta_e=0$. On a cut edge, the active equations and inequalities give
    \[
    w_e>0,\qquad
    \zeta_e=0\quad \text{if }(0<w_e<r),\qquad
    \zeta_e\in\{0,-1\}\quad \text{if }(w_e>r).
\]
Hence the condition $\lambda^+(\bfu,\bfzeta)=\sigma$ reads
    \[
    0<\sigma
    =\sum_{e\text{ cut}}(w_e+r\zeta_e)<r.
\]
Every summand is positive. If $w_e>r$ and $\zeta_e=0$, that summand would exceed~$r$, contradicting $\sigma<r$. Thus $\zeta_e=-1$ whenever $w_e>r$. This determines the generator uniquely and gives
    \[
    t_e \=w_e-r\mathbf1_{\{w_e>r\}}>0,
    \qquad
    \sum_{e\text{ cut}}t_e=\sigma.
    \]
\par
The ray~$H$ actually belongs to~$C'$  if and only if $0<w_e<r$ for every internal edge. Indeed, on each internal edge we have $u_e=\zeta_e=0$. If $w_e<0$, the definition of $C'$ would require $u_e+\zeta_e<0$; if $w_e>r$, it would require $\zeta_e<0$. Both are impossible.
\par
Conversely, assume the conditions of the lemma. Then the vector $(\bfu,\bfzeta)$ with $\bfu=1$ on $V_1$, $\bfu=0$ on $V_2$, and
\[
\zeta_e\=-\mathbf1_{\{x_e>r\}}
\quad\text{on the cut},\qquad \zeta_e\=0
\quad\text{internally}
\]
lies in~$C'$. The active equations leave only the difference between the
values of~$\bfu$ on~$V_1$ and~$V_2$ as free parameter, so this vector generates an extreme ray. Summing $\partial\bfw=\bfdelta^++r\bfnu$ over~$V_1$ gives $\sum_{e\text{ cut}}w_e =\sigma+r\,\bfnu(V_1)$.
Since $\bfdelta^s(V_1)=s\sigma$, the defining~\eqref{eq:deflambda} gives $\lambda^s(\bfu,\bfzeta)=s\sigma$. So $\lambda^0$ vanishes on this ray, and the ray lies in $C_0$.
\par
There is therefore at most one extreme ray in $C_0$. Its relative interior belongs to $C'$ exactly under the conditions stated in the lemma. Formula~\eqref{eq:L-cone}
    then gives
    \[
    L(\bfw)\=(-1)^m \=(-1)^{\#\{e\text{ cut}:w_e>r\}};
    \]
    if these conditions fail, the face sum is empty and $L(\bfw)=0$.
\end{proof}
\par 
Recall that we aim for a wall-crossing formula which is a sum over the possible tuples~$\bft$ associated with the cut edges. Once such~$\bft$ is fixed the congruence $\partial\bfw \equiv\bfdelta^+\mod r$ becomes a separate congruence for the internal weights of each shore of the cut. Let $\Gamma_i$ be the connected subgraph on $V_i$, let $\bfp_i$ be the restriction of $\bfp$ to its edges, and let $q$ be the number of cut edges. Given~$\bft$, define
\[
(\partial_{\mathrm{cut}}\bft)_v
\=\sum_{\substack{e\text{ cut}\\\mathrm{tail}(e)=v}}t_e
-\sum_{\substack{e\text{ cut}\\\mathrm{head}(e)=v}}t_e.
\]
Since $w_e\equiv t_e\mod r$ on the cut edges, the global congruence $\partial\bfw\equiv\bfdelta^+ \mod r$ holds if and only if the internal weights $\bfw_i = \bfw|_{E(\Gamma_i)}$ satisfy $\partial_{\Gamma_i}\bfw_i \equiv\bfdelta_i(t)\mod r$, where
\begin{equation}\label{eq:shore-degrees}
\bfdelta_i(\bft)
\=\bfdelta^+|_{V_i}-(\partial_{\mathrm{cut}}\bft)|_{V_i},
\qquad i=1,2.
\end{equation}
When $\sum_{e\text{ cut}}t_e=\sigma$, we have $\sum_{v\in V_i}\delta_i(t)_v=0$. So $\bfdelta_i(t)$ is a multidegree vector for~$\Gamma_i$, and the expression $E_{\Gamma_i,\mathbf p_i}(\bfdelta_i(t),r)$ is indeed defined.
\par
\begin{lemma}\label{le:cut-recursion}
For a wall-crossing as in~\eqref{eq:isolated-crossing} and with $\bfdelta^+$ integral, we have
    \begin{equation}\label{eq:cut-recursion}
    \begin{aligned}
\Delta E_{\Gamma,\bfp}(\bfdelta^+,r) \={}&r^{-(q-1)}
        \sum_{\substack{\bft\in\mathbb Z_{>0}^{q}\\
                         \sum_{e\text{ cut}}t_e=\sigma}}
        \prod_{e\text{ cut}}
        \bigl[\cE_{p_e,q_e}(t_e,r)-\cE_{p_e,q_e}(t_e+r,r)\bigr]\\
        &\hspace{35mm}\cdot
        \prod_{i=1}^2 E_{\Gamma_i,\bfp_i}
        \bigl(\bfdelta_i(\bft),r\bigr).
    \end{aligned}
    \end{equation}
\end{lemma}
\par
\begin{proof} Using the binomial expasnsion trick as in the proof of Proposition~\ref{prop:chamber-polynomiality} we can reduce to the case that all edge factors vanish at~$0$ and~$r$. By Lemmas~\ref{le:E-wallcrossing} and~\ref{le:cut-atom} the wall-crossing contribution is non-trivial for points~$\bfw$ with internal weights in $(0,r)$ and cut weights
    \[
    w_e\=t_e+r\eta_e,\qquad \eta_e\in\{0,1\},\qquad
    t_e>0,\qquad \sum_{e\text{ cut}}t_e\=\sigma.
\]
Thus, once $\bft$ is fixed, the equations on either shore do not depend on $\eta_e$. For such a point $\bfw$ Lemma~\ref{le:cut-atom} gives
    \[
    L(\bfw) \= (-1)^{\sum_{e\text{ cut}}\eta_e}.
\]
Summing the two choices on each cut edge gives
\[
\sum_{\substack{\eta_e\in\{0,1\}\\e\text{ cut}}}
(-1)^{\sum_{e\text{ cut}}\eta_e}
\prod_{e\text{ cut}}
\cE_{p_e,q_e}(t_e+r\eta_e,r)
\=
\prod_{e\text{ cut}}
\bigl[
\cE_{p_e,q_e}(t_e,r)
-\cE_{p_e,q_e}(t_e+r,r)
\bigr].
\]
The definition of~$E$ gives on each shore of the cut
    \[
    \sum_{\substack{\bfw_i\in\mathbb Z^{E(\Gamma_i)},\,
            0<w_e<r\\
            \partial_{\Gamma_i}\bfw_i
            \equiv\bfdelta_i(\bft)\pmod r}}
    \prod_{e\in E(\Gamma_i)}
    \cE_{p_e,q_e}(w_e,r)
    \=
    r^{h^1(\Gamma_i)}
    E_{\Gamma_i,\bfp_i}(\bfdelta_i(\bft),r),
    \qquad i=1,2,
\]
since the edge factors vanish at $w_e = 0$. Since each $E_{\Gamma_i,\bfp_i}$ comes with a factor $r^{-h^1(\Gamma_i)}$ and $h^1(\Gamma)-h^1(\Gamma_1)-h^1(\Gamma_2)=q-1$,  the remaining normalization factor is $r^{-(q-1)}$.
\end{proof}
\par
The cut-edge differences in Lemma~\ref{le:cut-recursion} can be expressed as products of marking factors. At $z=t_e/r$ the following lemma gives the marking factors with entries $t_e$ and $-t_e$ (and an extra term $t_e/r$.) The reader may then jump forward to Section~\ref{sec:proofsWC} for the conclusion of Proposition~\ref{prop:wall-crossing} while the rest of this subsection prepares for the extra technicalities at the wall $k=0$.
\par
\begin{lemma}\label{le:E-difference}
The formal series $\cE$ and $\cA$ satisfy
\begin{equation}\label{eq:E-difference}
\cE(z;\psi,\psi')-\cE(1+z;\psi,\psi')
\=
z\,e^{\cA(z;\psi)}e^{\cA(-z;\psi')}.
\end{equation}
In particular,
\[ \cE(0;\psi,\psi')\=\cE(1;\psi,\psi'). \]
\end{lemma}
\par
\begin{proof}
The Bernoulli identity
\[
B_{m+1}(z+1)-B_{m+1}(z)\=(m+1)z^m
\]
gives
\[
\cA(1+z;\psi)-\cA(z;\psi)
\=
\sum_{m\geq1}\frac{(-1)^{m-1}}{m}(z\psi)^m
\=
\log(1+z\psi).
\]
Applying this identity at $z$ and $-z$ in the
definition of $\cE$, we obtain
\[
\begin{aligned}
\cE(z;\psi,\psi')-\cE(1+z;\psi,\psi')
&\=
e^{\cA(z;\psi)+\cA(-z;\psi')}
\frac{(1+z\psi)-(1-z\psi')}{\psi+\psi'}\\
&\=
z\,e^{\cA(z;\psi)+\cA(-z;\psi')}.
\end{aligned}
\]
The endpoint equality follows by setting $z=0$.
\end{proof}
\par
A wall may be defined by several cuts
of the same graph. Indeed, writing
\[
N(U)=\sum_{v\in U}(2g_v-2+n_v),
\qquad
\bfdelta(U)=kN(U)-a_{I(U)},
\]
where $I(U)$ is the set of markings on $U$, cuts with the same $I(U)$ and $N(U)$ give the same wall equation. We must therefore check that their contributions add.
\par
\begin{lemma}\label{le:wall-additivity}
    Fix $k\ne0$, a connected stable graph $\Gamma$, and a decoration $\bfd$. Cross $\sigma=kc-a_I=0$ at a point $\bfdelta^0$ lying on no other distinct wall, with $|\bfdelta^0(U)|<r$ for every
    nonempty proper vertex subset $U$. The wall crossing of $E_{\Gamma,\bfd}$ near $\bfdelta^0$ is the sum of the right-hand sides of
    \eqref{eq:cut-recursion} over cuts $V(\Gamma)=V_1\sqcup V_2$ satisfying
        \[
        I(V_1)=I,\qquad N(V_1)=c.
        \]
\end{lemma}
\par
\begin{proof}
First suppose that the edge factors $\cE$ vanish at $0,r$. Choose the crossing segment $\delta^s$ sufficiently short to satisfy \eqref{eq:general-crossing}, this is  $|\delta^s(U)|<r$, and $\delta^s(U)\not=0$ if $0<|s|\leq 1$ for every $\emptyset\not=U\subsetneq V(\Gamma)$.
    For each integer $\bfx$ in the continuation sum, use Lemma~\ref{le:continuation-faces}. Its face $C_0$ has $b$ connected blocks and dimension $b-1$. Every proper block satisfies $\bfdelta^0(B)=0$ and must contain a marking: otherwise $\bfdelta^0(B)=kN(B)\ne0$.
\par
    Suppose $b\ge3$. Contract the blocks and choose a spanning tree of the resulting graph. Each leaf block has connected complement, so it defines a cut whose wall contains $\bfdelta^0$. Since no other distinct signature wall passes through this point, its marking set must be $I$ or $I^c$. Two leaves have disjoint nonempty marking sets; they therefore carry $I$ and $I^c$, leaving every other block unmarked. This is a contradiction. Thus $b\le2$, and $C_0$ is either $\{0\}$ or a ray. In the latter case its
    two blocks determine a unique cut. The coordinate calculation in Lemma~\ref{le:cut-atom} and \eqref{eq:L-cone} give precisely
    that cut's summand in \eqref{eq:cut-recursion}. Thus each $\bfx$ gives a nonzero term for at most one cut; summing proves the formula.
\par    
For equal endpoint values of $\cE$ without vanishing, apply the constant-edge
expansion and contraction from   Proposition~\ref{prop:chamber-polynomiality}.
\end{proof}
\par
For crossings defined by more than one cut (for instance at $k=0$, where vertex sets without markings also satisfy $\bfdelta^0(U)=0$), the face $C_0$ in Lemma~\ref{le:continuation-faces} may have dimension greater than one. We now describe all its faces, for an arbitrary crossing satisfying~\eqref{eq:general-crossing}.
\par
Consider partitions $\cP$ of $V(\Gamma)$ into $b\ge2$ components~$B$ such that each $\Gamma|_B$ is connected and $\bfdelta^0(B)=0$. Denote by~$\Ecut$ the set of edges between different components and by~$q$ its cardinality. Orient these edges without directed cycles between components, and denote the orientation by~$O$. The flows in the following formula are the positive integers $\bft=(t_e)_{e\in\Ecut}$ satisfying
\be \label{eq:orientedcut}
(\partial^O_{\rm cut}\bft)(B) \= \bfdelta^+(B)\qquad\text{for every component $B\in\cP$,}
\ee
where $\partial^O_{\rm cut}$ records outgoing minus incoming flow with the orientation $O$. For each cut edge, put
\[
\Delta_e^O\cE_{p_e,q_e}(t,r)\=
\begin{cases}
\cE_{p_e,q_e}(t,r)-\cE_{p_e,q_e}(r+t,r),
 &O\text{ agrees with the fixed orient.},\\
\cE_{p_e,q_e}(r-t,r)-\cE_{p_e,q_e}(-t,r),
 &O\text{ is opposite to the fixed orient.}.
\end{cases}
\]
\par
\begin{prop}\label{prop:rooted-wall-crossing}
For a crossing satisfying~\eqref{eq:general-crossing} and  $\bfdelta^+$ integral, we have 
\begin{equation}\label{eq:kzero-recursion}
    \begin{aligned}
    \Delta E_{\Gamma,\bfp} (\bfdelta^+,r)
    \={}&\sum_{(\mathcal P,O)}
    (-1)^b r^{-(q-b+1)}
    \sum_{\bft}
    \left(\prod_{e\in E_{\mathrm{cut}}}
    \Delta_e^O\cE_{p_e,q_e}(t_e,r)\right)\\
    &\quad\cdot\prod_{B\in\mathcal P}
    E_{\Gamma|_B,\bfp|_B}
    \left(\bfdelta^+|_B-
    (\partial_{\mathrm{cut}}^O\bft)|_B,r \right).
    \end{aligned}
    \end{equation}
Here the inner sum runs over the flows~$\bft$ as in \eqref{eq:orientedcut}.
\end{prop}
\par
\begin{proof}
    Assume first that the edge coefficients $\cE$ vanish at $0,r$. Lemma~\ref{le:E-wallcrossing} expresses the wall crossing as a lattice sum weighted by the function $L(\bfw)$, and
    Lemma~\ref{le:continuation-faces} expresses $L(\bfw)$ as a signed sum over faces $H$ of the cone $C_0=C\cap\ker \lambda^0$. We therefore fix a pair $(\bfw,H)$ occurring in this sum and construct the partition $\mathcal P$, orientation $O$ and positive flows $\bft$ appearing on the right-hand side of \eqref{eq:kzero-recursion}. We then reconstruct the pairs $(\bfw,H)$ from the expanded right-hand side and compare the edge factors, its signs, and the powers of~$r$.
\par
Retain the notation $C,C',\lambda^s,C_0$ of Lemma~\ref{le:continuation-faces}. By this same lemma, the face $H\le C_0$, with $\operatorname{relint}H\subseteq C'$, determines connected components~$\mathcal P$ satisfying
    \[
    \dim H=b-1,\qquad
    \bfdelta^0(B)=0\quad(B\in\mathcal P).
    \]
\par    
Choose $(\bfu,\bfzeta)\in\operatorname{relint}H$.  Write $u_B$ for the common value on the components~$B$ and orient edges between connected components 
from higher to lower~$u_B$, obtaining an acyclic orientation $O$. On each such edge, exactly one equality holds: $\zeta_e=0$ or $\zeta_e=-u_e$. Set
\[
t_e\=
\begin{cases}
|w_e|,&\zeta_e\=0,\\
|w_e-r|,&\zeta_e\=-u_e.
\end{cases}
\]
The remaining inequality is strict and gives $w_eu_e>0$ or $(w_e-r)u_e>0$, respectively. Hence
\[
t_e>0,\qquad w_eu_e+r\zeta_e \=t_e|u_e|.
\]
The active equalities and the signs of~$u_e$ are constant on $\operatorname{relint}H$, so~$O$ and~$\bft$ do not depend on the chosen~$\bfu$s. On internal edges, $u_e=\zeta_e=0$. The strict inequalities defining $C'$ therefore require $0<w_e<r$.
\par
We verify the flow equations. Since $\lambda^0=0$ on $H$,
\bes
\sum_{B\in\mathcal P}
    u_B\bigl(\bfdelta^+(B)-\bfdelta^0(B)\bigr)
    \=\lambda^+-\lambda^0 \=\sum_{e\in E_{\mathrm{cut}}}t_e|u_e|
    \=\sum_{B\in\mathcal P}  u_B(\partial_{\mathrm{cut}}^O\bft)(B).
\ees
Comparing  coefficients checks~\eqref{eq:orientedcut}, namely
\begin{equation}\label{eq:block-flow}
(\partial_{\mathrm{cut}}^O\bft)(B) \=\bfdelta^+(B)-\bfdelta^0(B) \=\bfdelta^+(B)\,.
\end{equation}
\par
Number the components so that all edges point towards higher indices. For an edge~$e$ from~$B_i$ to~$B_j$, summing the flow equations over $B_1,\ldots,B_i$ gives
\begin{equation}\label{eq:kzero-flow-bound}
0<t_e \le \bfdelta^+(U_i)<r, \qquad U_i := B_1\cup\cdots\cup B_{i}\,,
\end{equation}
since all edges point outwards of~$U_i$. The bound $\bfdelta^+(U_i)$ is independently of~$r$. Hence there are finitely many positive integer flows.
\par    
    Conversely, fix $(\mathcal P,O,\bft)$ on the
    right-hand side of \eqref{eq:kzero-recursion}.
    Ordering the blocks as above and summing the flow equations over the first $i$ blocks again gives \eqref{eq:kzero-flow-bound}, in particular $0<t_e<r$. Expand the product
    $\prod_{e\in E_{\mathrm{cut}}}
    \Delta_e^O\cE_{p_e,q_e}(t_e,r)$ and fix one term of this expansion. For each cut edge, the selected summand of $\Delta_e^O\cE_{p_e,q_e}(t_e,r)$ determines its coordinate by
\[
w_e\=
\begin{cases}
t_e,
&\text{first summand, $O$ agrees with the fixed orientation},\\
r+t_e,
&\text{second summand, $O$ agrees with the fixed orientation},\\
r-t_e,
&\text{first summand, $O$ has the opposite orientation},\\
-t_e,
&\text{second summand, $O$ has the opposite orientation}.
\end{cases}
\]
For each component~$B$, choose integer weights $\bfw_B=(w_e)_{e\in E(\Gamma|_B)}$ with $0<w_e<r$ satisfying
    \[
    \partial_{\Gamma|_B}\bfw_B
    \equiv
    \bfdelta^+|_B-
    (\partial_{\mathrm{cut}}^O\bft)|_B
    \pmod r.
    \]
These choices specify $\bfw$ and ensure $\partial\bfw\equiv\bfdelta^+\mod r$. The vector $\bfw$ determines $\bfnu$, and hence the cones~$C$ and~$C'$. Choose~$\bfu$ constant on each component and strictly decreasing along $O$, and put
    \[
    \zeta_e \=
    \frac{t_e|u_e|-x_eu_e}{r}
    \quad\text{on cut edges},\qquad
    \zeta_e \=0
    \quad\text{on internal edges}.
    \]
For $w_e=t_e,r+t_e,r-t_e,-t_e$, this gives $\zeta_e=0,-u_e,-u_e,0$, respectively. Equation~\eqref{eq:block-flow} holds by assumption~\eqref{eq:orientedcut}. Consequently,
\[
\lambda^0
\=
\sum_{B\in\mathcal P}u_B
\bigl[
(\partial_{\mathrm{cut}}^O\bft)(B)
-\bfdelta^+(B)+\bfdelta^0(B)
\bigr]
\=0.
\]
Since $0<t_e<r$, exactly one defining inequality of~$C$ is an equality on each cut edge, and both are equalities on every internal edge. All remaining inequalities are strict, including those required by~$C'$.
\par
These equalities define a face $H\le C_0$, independent of the specific~$\bfu$. Its free parameters are the $b$ values~$u_B$ on connected components modulo constants, so $\dim H=b-1$ and $\operatorname{relint}H\subseteq C'$. The two constructions are obviously inverse to each other.
\par    
    It remains to compare the terms in the formula. Since $0<t_e<r$, the second summand of each cut-edge difference is exactly the choice with $w_e\notin[0,r]$. If~$m$ counts these choices, the sign in
    \eqref{eq:L-cone} is
    \[
    (-1)^{m+\dim H+1}\=(-1)^b(-1)^m.
    \]
    Summing the choices therefore gives
    $
    (-1)^b
    \prod_{e\in E_{\mathrm{cut}}}
    \Delta_e^O\cE_{p_e,q_e}(t_e,r).
    $
    The sum over the internal weights
    of $B$ is
    \[
    r^{h^1(\Gamma|_B)}
    E_{\Gamma|_B,\bfd|_B}
    \left(
    r,\bfdelta^+|_B-
    (\partial_{\mathrm{cut}}^O\bft)|_B
    \right).
    \]
    Finally,
    \[
    h^1(\Gamma)
    \=\sum_{B\in\mathcal P}h^1(\Gamma|_B)+q-b+1,
    \]
which gives the factor $r^{-(q-b+1)}$.  This proves \eqref{eq:kzero-recursion} when the endpoint values vanish.
\par
For equal endpoint values without vanishing, apply the argument on the proof of  Proposition~\ref{prop:chamber-polynomiality}.
\end{proof}
\par
To prove Theorem~\ref{thm:intromain}, we will compare the coefficients of powers of $r$ on adjacent chambers. The following proposition gives this comparison for crossings with $k\ne0$ and across $k=0$, using Propositions~\ref{prop:wall-crossing} and~\ref{prop:rooted-wall-crossing}, respectively.

\begin{prop}\label{prop:wall-coefficients}\label{prop:kzero}
    Let $n\ge1$ and recall $N=2g-2+n$. Assume eventual monomiality for every pair $(h,m)$ with $2h-2+m<N$. For any adjacent chambers $F^-$ and $F^+$,
    \[
    \mathsf C^{F^+,j}_{g,n}(k,A)\=
    \mathsf C^{F^-,j}_{g,n}(k,A)\qquad(j\ne N-1).
    \]
\end{prop}
\begin{proof}
Apply Proposition~\ref{prop:wall-crossing} for $k\ne0$. For $k=0$, insert Proposition~\ref{prop:rooted-wall-crossing}
into Proposition~\ref{prop:DRgraph} and use
Lemma~\ref{le:E-difference} to obtain the wall crossing formula 

\begin{equation}\label{eq:kzero-Chiodo}
\begin{aligned}
\Delta\mathsf C_{g,n}(r,k,A)
\={}&
\sum_{[(G,O)]}
\frac{(-1)^b r^{b-1}}{|\Aut(G,O)|}
\sum_{\bft}
\left(\prod_{e\in E(G)}t_e\right)
\prod_{v\in V(G)}
\mathsf C_{h_v,n_v}\bigl(r,k,A_v(\bft)\bigr)
\end{aligned}
\end{equation}
where $b=|V(G)|$, the graph $G=\Gamma/\cP$
is obtained by contracting each block of a partition $\cP$ to one vertex and retaining the edges between blocks. The orientation $O$ is inherited from
Proposition~\ref{prop:rooted-wall-crossing}, and $\Aut(G,O)$ is the group of graph automorphisms
preserving the vertex genera, each original marking
label, and the edge orientations. We now prove that the wall crossing formulas are eventually monomial on $r$.

Write $N_i=2h_i-2+n_i$ for each block.
Stability and the genus relation give
$0<N_i<N$ and $\sum_iN_i=N$. The assumed monomiality on $(h_i,n_i)$ makes each term proportional to
$
r^{b-1}\prod_i r^{N_i-1}\=r^{N-1}.
$
The same conclusion is obtained for the wall crossing formula when $k\not= 0$ and where $b=2$. Since the ranges of the flows $\bft$ are finite and independent of $r$, these substitutions holds for
all sufficiently large $r$. Thus, 
\[
[r^j]\Delta\mathsf C_{g,n}
\=
\mathsf C^{F^+,j}_{g,n}
-\mathsf C^{F^-,j}_{g,n}
=0
\qquad(j\ne N-1)
\]
for every integral type $(k,A)$ sufficiently near the positive side of the wall.
\end{proof}

\subsection{Proofs of the wall-crossing formula and consequences}
\label{sec:proofsWC}

The graph formulas of the preceding subsection give the wall crossing of the top Chiodo integral. Together with Proposition~\ref{prop:wall-coefficients}, they extend the monomiality
proved in Section~\ref{sec:negativek} to positive $k$.

\begin{proof}[Proof of Proposition~\ref{prop:wall-crossing}]
Apply Lemmas~\ref{le:wall-additivity} and
\ref{le:cut-recursion} to the graph formula in
Proposition~\ref{prop:DRgraph}, coefficientwise in the psi classes. By Lemma~\ref{le:E-difference}, each cut edge satisfies
\[
\cE(t_e/r;\psi_h,\psi_{h'})
-\cE(1+t_e/r;\psi_h,\psi_{h'})
\=\frac{t_e}{r}
e^{\cA(t_e/r;\psi_h)}e^{\cA(-t_e/r;\psi_{h'})}.
\]
Its two half-edges therefore become markings of orders $t_e$ and $-t_e$. Summing the internal graphs on each shore gives
$\mathsf C_{h_i,|I_i|+q}(r,k,(A_{I_i},(-1)^{i-1}\bft))$.
For $d=3g-3+n$ and $d_i=3h_i-3+|I_i|+q$, the genus
relation gives $d_1+d_2=d-q$. After removing the two
shore normalizations, the scalar factor is
\[
r^{2d-(q-1)-q-2d_1-2d_2}\prod_{e=1}^q t_e
\=r\prod_{e=1}^q t_e.
\]
Label the cut edges to identify the two new sets of
markings. Forgetting these labels, with the automorphism weights of the graph formula, divides by $q!$, also when some weights coincide. The positive shore is distinguished, so there is no further factor of $2$. Summing over the cut parameters $(h_1,I_1,q)$ proves the formula.
\end{proof}

\begin{proof}[Proof of Theorem~\ref{thm:intromain}]
We prove eventual monomiality by induction on $N=2g-2+n$, the case $N=1$ being trivial.  By Proposition~\ref{prop:chamber-polynomiality}, on any chamber $F$ the total Chiodo class is a polynomial
\[
\mathsf C_{g,n}(r,k,A)
\=\sum_{j=0}^{2d}\mathsf C^{F,j}_{g,n}(k,A)r^j\,.
\]
Under the induction hypothesis, Proposition~\ref{prop:wall-coefficients} says that every coefficient with $j\ne N-1$ is unchanged across adjacent chambers. Join~$F$ to any chamber with $k<0$ by a path crossing walls away from their mutual intersections. The unwanted coefficients vanish on the negative chamber by Proposition~\ref{prop:monoforkneg}, hence on every chamber. The boundary assertion of Proposition~\ref{prop:chamber-polynomiality} gives the same result on walls. This proves eventual monomiality.
\par
To prove the bound for the polynomiality range, fix an integral type $(k,A)$. Proposition~\ref{prop:chamber-polynomiality} gives a single polynomial in~$r$ throughout
\[
r>N|k|+\sum_i|a_i| \=M(k,A).
\]
It agrees with $r^{N-1}\mathsf C_{g,n}(k,\mu)$ for infinitely many integers $r$, so the two polynomials are identical. 
\end{proof}

Theorem~\ref{thm:intromain} separates the dependence on $r$ into the factor $r^{2g-3+n}$. Dividing it out of Proposition~\ref{prop:wall-crossing} gives a formula for $\mathsf C_{g,n}(k,A)$ alone.

\begin{cor}\label{cor:coefficient-wall-crossing}
    Let $k\ne0$, and cross the wall $\sigma=0$ at a point lying on no other distinct wall. Then
    \[
    \begin{aligned}
        \Delta\mathsf C_{g,n}(k,A)
        \={}&\sum_{(h_1,I_1,q)}\frac1{q!}
        \sum_{\substack{\bft\in\mathbb Z_{>0}^q\\
         t_1+\cdots+t_q=\sigma}}
        \left(\prod_{e=1}^q t_e\right)\\
        &\quad\cdot
        \mathsf C_{h_1,|I_1|+q}\bigl(k,(A_{I_1},\bft)\bigr)
        \mathsf C_{h_2,|I_2|+q}\bigl(k,(A_{I_2},-\bft)\bigr).
    \end{aligned}
    \]
    The outer sum runs over the cut parameters $(h_1,I_1,q)$ such that $\sigma(h_1,I_1,q)=\sigma$, with $I_2=I_1^c$ and $h_2=g-h_1-q+1$.
\end{cor}

\begin{proof}
Substitute Theorem~\ref{thm:intromain} into
Proposition~\ref{prop:wall-crossing} for sufficiently large $r$. Since
\[
1+(2h_1-3+|I_1|+q)+(2h_2-3+|I_2|+q)
\=2g-3+n,
\]
every term has the same factor $r^{2g-3+n}$.
Dividing by it proves the formula.
\end{proof}



\section{$r$-spin Hurwitz numbers and the all-but-one-negative chamber}
\label{sec:rspinmin}

The goal of this section is to give an explicit formula for the top Chiodo coefficient in the initial 'all-but-one-negative chamber', where all but one of the entries $a_i$ are negative. To state the formula, abbreviate
\be \label{eq:Ssinh}
 S(z) \=\frac{\sinh(z/2)}{z/2} \,.
 \ee
 \begin{theorem} \label{thm:allbutoneneg}
   Suppose that $k \geq 0$ and $a_i \leq 0$ for every $i >1$. Then the top Choido coefficient can be computed by the coefficient extration formula 
\begin{equation}\label{eq:negative}
\mathsf C_{g,n}(k;A) \= C_{g,n}^{\mathrm{ini}} (k;A) \,:=\, \prod_{j=1}^{N-1}(a_1-jk) \cdot [z^{2g}]  \frac{S(kz)^{a_1/k-N}\prod_{i=2}^nS(a_i z)}{S(z)}\,,
\end{equation}
the boundary values being given by polynomial continual of this formula.
 \end{theorem}
\par
Assuming familiary with spin Hurwitz numbers, we can summarize the proof as follows.
\begin{itemize}
\item The ELSV-formula for $k$-orbifold $\ell$-spin Hurwitz numbers \cite{DKPS} computes these in terms of an integral of the total Chiodo class over a product of $(1-(a_i/\ell)\psi_i)$-terms.
\item For a tuple of positive entries one can evaluate the $k$-orbifold $\ell$-spin Hurwitz numbers explicitly as coefficient of in a product of $S(a_iz)$'s \cite{SSZ}.
\item Thanks the monomiality Theorem~\ref{thm:intromain} it suffices to evalute for a single~$r$ that we can take large enough.
\item Applying the ELSV-formula not to $A$ but to $(r-a_1,-a_2,\ldots,-a_n)$ not only makes this a positive tuple but also makes all but one of the $(1-(a_i/r)\psi)$ in the denominator disappear so that the desired top Chiodo coefficient can be isolated analytic continuation in~$r$ and setting $r=a_1$.
\end{itemize}

 \subsection{$\ell$-spin Hurwitz numbers}

We give a brief overview over $\ell$-spin Hurwitz numbers with completed cycles and for a $k$-orbifold point, deviating intentionally from standard letters, since our~$r$ will be equal to~$k \ell$.
\par
Let $\nu=(\nu_1,\ldots,\nu_n)$ be an integer tuple, $k, \ell \in \bZ_{\geq 1}$ such that
$|\nu|:= \sum \nu_i$ is divisible by~$k$ and $m := (2g-2+n +|\nu|/k)/\ell$ is and integer. Then a $k$-orbifold $\ell$-factorization of type~$\nu$ is an expression
\be
\sigma_1 \cdots \sigma_m \gamma \=  \sigma \qquad \in S_{|\nu|}
\ee
such that
\begin{itemize}
\item the cycle lengths of~$\gamma$ are all equal to~$k$,
\item the cycle lengths of the $\sigma$ are $\nu_1,\ldots,\nu_n$, and
\item each permutation $\sigma_i$ appears in the completed $(\ell+1)$-cycle with non-zero coefficient. 
\end{itemize}
The product of these coefficients is called the \emph{weight of the factorization}. The factorization is called \emph{transitive}, if the group generated by the $\sigma_i$ and permuting within each $\sigma_i$ the distinguished cycles (considering as part of a completed $(\ell+1)$-cycle) acts transitively on the $\nu$ letters. The \emph{connected $\ell$-spin Hurwitz number with completed cycles and for a $k$-orbifold point} $h^{\circ,k,\ell}_{g;\nu}$ is the weighted sum over all these transitive factorizations and we write $h^{\bullet,k,\ell}_{g;\nu}$ for the (disconnected)  weighted sum over all (not necessarily transitive) factorizations.
\par
We can now state Zvonkine's conjecture, proven in \cite[Theorem~1.18]{DKPS}.
Let $r = k\ell$ and let $\cT_\nu$ be the universal $r$-th root of
$\omega_{\log}^{\otimes k}(-\sum_i (r- \langle \nu_i \rangle)z_i)$ where  $\langle \nu_i \rangle)$ denotes the mod~$r$ remainder. We recall that the forgetful map from its root stack is denoted $\epsilon_r$.
\par
\begin{theorem} \label{thm:minchamber}
For any tuple $\nu = (\nu_1,\ldots,\nu_n)$ the connected $k$-orbifold $\ell$-spin Hurwitz numbers with completed cycles have the following ELSV-type formula with Chiodo clases
\bes
 h^{\circ,k,\ell}_{g;\nu}
 =\ell^N (k\ell)^{\frac{(kN+|\nu|)}{k\ell}}
 \prod_{i=1}^n\frac{(\nu_i/k\ell)^{[\nu_i]}}{[\nu_i]!}
 \int_{\barmoduli[{g,n}]} \!\! 
 \frac{\epsilon_{r*}c(-R\pi_*\cT_\nu)}
 {\prod_{i=1}^n(1-(\nu_i/k\ell)\psi_i)}.
\ees
where $\nu_i = k\ell [\nu_i] + \langle \nu_i \rangle$ is the integral division of $\nu_i$ by $k\ell$.
\end{theorem}
We let $r = k\ell$ be larger than any $a_i$ and larger than the monomialy threshold and apply this theorem to the positive tuple $\nu = (r-a_1, -a_2,\ldots,-a_n)$. Then $ \langle \nu_1 \rangle = r-a_1$ and $[\nu_i]=0$  and
$ \langle \nu_i \rangle = -a_i$ for $i \geq 2$, and $[\nu_i]=0$ for all~$i$.
The Chiodo class now is 
\bes
\mathsf C_{g,n}(r,k; a_1, r + a_2, \ldots, r + a_n \rangle) \= \epsilon_{r*}c(-R\pi_*\cT_\nu)
\ees
where we see by comparison with~$\cT$ that
\bes
\cT_\nu = \cT(-z_2 -\cdots - z_n)\,.
\ees
Iterating the short exact sequence
\bes
 0\longrightarrow \cT(-z_i)\longrightarrow \cT
 \longrightarrow (z_i)_*z_i^*\cT\longrightarrow0
\ees
over all $i \geq 2$ and using the definition of $\psi$-classes gives
\bes
 c\bigl(-R\pi_*\cT_\nu\bigr) \=c(-R\pi_*\cT)\prod_{i=2}^n
 \left(1 +\frac{a_i}{r}\psi_i\right).
\ees
This cancels the denominator and we conclude this discussion by:
\par
\begin{cor} \label{cor:ELSVspec}
The orbifold ELSV specializes to 
\be \label{elsvhJ}
 h^{\circ,k,r/k}_{g;(r-a_1,-a_2,\ldots,-a_n)}
\= (r/k)^N \cdot r\, \int_{\moduli[{g,n}]} \frac{ \epsilon_{r*}c(-R\pi_*\cT)}{1-(1-a_1/r)\psi_1}\,.
\ee
\end{cor}

 \subsection{Explicit evaluation of Hurwitz numbers}

The following statement is essentially a specialization of \cite[Theorem~4.6]{SSZ}, though  not straightforward one. The rough shape of the expression is given in \cite[Theorem~4.2]{KLPS19}, but not a closed formula. We give a direct proof.
\par
\begin{prop} \label{prop:hexplicit}
   If $\nu$ is a tuple of positive numbers, then 
\begin{equation}\label{elsvoneinsertion}
 h^{\circ,k,\ell}_{g;\nu} \=\frac{\ell!}{(|\nu|/k)!}\,[z^{2g}]
 \frac{S(kz)^{|\nu|/k}\prod_{i=1}^n S(\nu_i z)}{S(z)}
\end{equation}
if $k\, | \,|\nu|$ and where $\ell = 2g-2+n+|\nu|/k$. 
\end{prop}
\par
\begin{proof} We assume the reader to be familiar with or to recall (from e.g.\
\cite{OP06,SSZ}), the creation and annihilation operators $\alpha_{\pm m}$ and the standard operators $\cE_a(z)$ acting on the semi-infinite wedge. We need the commutation property 
\be \label{eq:commalphaE}
[\alpha_m,\cE_a(z)] \= mz\,S(mz)\,\cE_{a+m}(z) \quad \text{and}
\quad \langle\cE_a(z)\rangle \=\delta_{a,0}/(zS(z))\,.
\ee
The operator $\cE_0(z)$ acts with eigenvalues $\sum_{j\ge1}\bigl(e^{z(\lambda_j-j+1/2)}-e^{z(-j+1/2)}\bigr)+1/(zS(z))$  as diagonal in the standard basis, on the vector corresponding to the partition $\lambda$. Hence the operator extracting the $\ell+1$-st completed cycle is
\be \label{eq:Fell}
\frac{\cF_{\ell+1}}{\ell+1} \=\ell!\,[z^{\ell+1}]\,\cE_0(z)-c_\ell\cdot\mathrm{id},\qquad c_\ell:=\ell!\,[z^{\ell+1}]\frac1{zS(z)},
\ee
By the basic character formula for general Hurwitz numbers (see \cite[Remark~3.2]{KLPS19}
\be
h^{\bullet,k,\ell}_{g;\nu} \=
\frac1{\prod_i\nu_i}\sum_{\lambda\vdash|\nu|}\frac{\chi^\lambda(k^p)}{k^p\,p!}\,f_\ell(\lambda)\,\chi^\lambda(\nu).
\=
\frac1{\prod_i\nu_i}\Bigl\langle e^{\alpha_k/k}\,\frac{\mathcal F_{\ell+1}}{\ell+1}\,\prod_{i=1}^n\alpha_{-\nu_i}\Bigr\rangle \,,
\ee
where we wrote at no cost for later convenience the factor  $e^{\alpha_k/k}$ instead of the single $\alpha_k$-power that contributes. By definition via Möbius inversion the connected Hurwitz numbers are
\be \label{eq:hinclexcl}
h^{\circ,k,\ell}_{g;\nu} \= \sum_{J\subseteq\{j:\ \nu_j=k\}}(-k)^{-|J|}\,h^{\bullet,k,\ell}_{g+|J|;\,\nu_{J^c}} .
\ee
We claim that 
\be \label{eq:conncorr}
h^{\circ,k,\ell}_{g;\nu} \=
\frac1{\prod_i\nu_i}\Bigl\langle  e^{\alpha_k/k}\,\frac{\mathcal F_{\ell+1}}{\ell+1}   e^{-\alpha_k/k} \ \prod_{i=1}^n\alpha_{-\nu_i}\Bigr\rangle .
\ee
In fact inserting $e^{-\alpha_k/k} e^{+\alpha_k/k}$ in the middle and using $[\alpha_k,\alpha_{-m}]=k\,\delta_{m,k}$ and $e^{\alpha_k/k}|0\rangle=|0\rangle$ gives 
\bas
\Bigl(\prod_i\nu_i\Bigr) h^{\bullet,k,\ell}_{g;\nu} &\= \Bigl\langle  e^{\alpha_k/k}\,\frac{\mathcal F_{\ell+1}}{\ell+1}   e^{-\alpha_k/k} \ \prod_{i=1}^n\bigl(\alpha_{-\nu_i} + \delta_{\nu_i,k} \bigr)\Bigr\rangle \\
&\= \sum_{J\subseteq\{j:\ \nu_j=k\}} \Bigl\langle  e^{\alpha_k/k}\,\frac{\mathcal F_{\ell+1}}{\ell+1}   e^{-\alpha_k/k} \ \prod_{i \in J^c} \bigl(\alpha_{-\nu_i} \bigr)\Bigr\rangle
\eas
This formula as well as the inclusion-exclusion~\eqref{eq:hinclexcl} does not only hold for $\nu$ but for any of its subsets. Argueing inductively on the poset lattice (and taking into account the factors~$\nu_j \in J$ that contribute an extra factor of~$k$ on the left) proves the claim.
\par
Now we evaluate~\eqref{eq:conncorr} using~$\cE_0(z)$. Using~\eqref{eq:commalphaE} we get that 
\be \label{eq:E0conj}
e^{\alpha_k/k} \cE_0(z)  e^{-\alpha_k/k} \= \sum_{j\ge0}\frac{(zS(kz))^j}{j!}\,\cE_{j\cdot k}(z)\,.
\ee
Next, we commute each $\alpha_{-\nu_i}$ to the left past this term. Each of them produces again by~\eqref{eq:commalphaE} a factor~$\nu_i z\,S(\nu_i z)$ and decreases the $\cE$-index by~$\nu_i$ since an $\alpha_{-\nu_i}$ hitting the vacuum on the left gives zero. Repeating this, in the end from~\eqref{eq:E0conj} only the term with $j\cdot k = \sum_{\nu_i}$ gives a non-zero contribution by~\eqref{eq:commalphaE}, which is the denominator in
\be
\Bigl\langle  e^{\alpha_k/k}\,\cE_0(z) e^{-\alpha_k/k} \ \prod_{i=1}^n\alpha_{-\nu_i}\Bigr\rangle \= \frac{\prod_i\nu_i}{(|\nu|/k)!}\,z^{|\nu|/k +n-1}\,\frac{S(kz)^{|\nu|/k}\prod_iS(\nu_iz)}{S(z)} .
\ee
\par
Finally we pass from $\cE_0(z)$ to $\cF_{\ell+1}/(\ell+1)$. This gives just the coefficient extraction and the extra~$\ell!$ from~\eqref{eq:Fell}, since for the constant term the $\exp(\alpha_k/k)$ hits its inverse and so the $\alpha_{-\nu_i}$ hit the vacuum on the left, giving zero.
\end{proof}
\par
\begin{proof}[Proof of Theorem~\ref{thm:allbutoneneg}]
We expand the right hand side of~\eqref{elsvhJ} in cohomological degree and powers of~$r$, i.e. we define $U_r(t) = \int_{\moduli[{g,n}]} \psi_1^t \epsilon_{r*}c_{3g-3+n-t}(-R\pi_* \cT)$ so that 
\bes
\sum_{t=0}^N (1-a_1/r)^t U_r(t) \= \int_{\moduli[{g,n}]} \frac{ \epsilon_{r*}c(-R\pi_* \cT)}{1-(1-a_1/r)\psi_1}\,.
\ees
We are interested according to Theorem~\ref{thm:intromain} in
\bes
C_{g,n}(k;A) \= r^{N} U_r(0) 
\ees
For every~$t$ the integral $U_r(t)$ agrees with a polynomial~$\wt{U}_r(t)$ in~$r$ for large~$r$ by \cite[Proposition~5]{JPPZ}. Consequently the combination of Proposition~\ref{prop:hexplicit} and Corollary~\ref{cor:ELSVspec} with $|\nu| = r - \sum a_i = r - kN$ and $d=3g-3+n$ as usual gives
\bes
r^{N} \sum_{t=0}^d (1-a_1/r)^t \wt{U}_r(t) \= \frac{\tfrac{r}{k}!\, k^N}{(\tfrac{r}{k}-N)!\,r}
 \cdot [z^{2g}]
 \frac{S(kz)^{r/k-N} S((r-a_i)z)\prod_{i=2}^nS(a_i z)}{S(z)}
\ees
for infinitely many values, hence as polynomials in~$r$. We may thus specialize to $a_1=r$, which isolates $\wt{U}_r(0) =  U_r(0)$ and where the right hand side specializes to the polynomial in~\eqref{eq:negative}
\end{proof}



\section{From wall-crossings to matrix determinants}
\label{sec:WCblock}

This section arranges the wall-crossing behavior of top Chiodo coefficients (or completed volumes) into a generating series and computes this generating series as a matrix determinant. We form the \emph{quadratic ($k=2$) top Chiodo generating function}
\be \label{eq:Cgenfct}
\mathsf C(\bfs) \= \sum_{n \geq 2} \frac{1}{n!} \sum_{A} \Bigl(\prod_{i=1}^n a_i \Bigr) \mathsf C_{g,n}(2;A) s_{a_1} s_{a_2} \cdots s_{a_n} \qquad \in \bQ[[s_1,s_2,\ldots]]\,,
\ee
where the sum is again over~$A$ with odd positive entries and even~$n$.
Consider the single entry generating functions of the polynomial on the right hand side of~\eqref{eq:negative}, i.e.\ let 
\be \label{eq:cSanu}
\cS_{a,\nu}(u) \= \prod_{i=1}^{\nu-1}(a-2i) [z^\nu]S(2z)^{a/2-\nu} e^{zu} \,.
\ee
Moreover, we define two infinite matrices. Let $P$ with $P_{ij} = \mathds{1}_{i \geq 0}\cdot  \delta_{i,j}$ be the projector on non-negative entries and define~$L$ to be the \emph{monic (lower) Hessenberg matrix} whose only non-zero entries
\be \label{eq:defL}
L_{r,r+1}\=1, \qquad L_{r,r+1-2\nu} \= \cS_{1,\nu}(\nu-r-1) \quad (\nu \geq 1)\,.
\ee
Our goal is to show the following theorem, restating Theorem~\ref{thm:intromatrixproduct} in detail:
\par
\begin{theorem} \label{eq:CviaMatrixPower}
The quadratic ($k=2$) top Chiodo generating function is the regularized logarithm of the infinite matrix determinant
  \be
\mathsf C(s) \= \log \det\Bigl( P \exp\bigl(\sum_{a \geq 1} s_a L^a\bigr) P \Bigr)
\ee
in the sense that for all $A=(a_1,\ldots,a_n)$
\be \label{eq:detseriesexplicit}
\Bigl(\prod_{i=1}^n a_i \Bigr) \mathsf C_{g,n}(2;A) \= \sum_{r \geq 0} \sum_{(B_1,\ldots,B_v)}
\sum_{(r_1,\ldots,r_{v-1}) \in \bZ_{\geq 0}^{v-1}} (-1)^{v-1} \prod_{i=1}^v L^{a_{B_i}}(r_{i-1},r_i)
\ee
where the sum is over all ordered partitions of $\{B_1,\ldots,B_v\}$ with $1 \in B_1$, where $a_B = \sum_{i \in B} a_i$, and where we set $r=r_0=r_v$.
\end{theorem}
\par
The sum over~$r$ is finite, vanishing for $r > \sum_{i=1}^n a_i$. This statement does not require the $a_i$ to be odd. In fact, if one of the $a_i$'s is even, then both sides of~\eqref{eq:detseriesexplicit} are zero, the left hand side by definition, for the right hand side it can checked with~\eqref{eq:CBlockGraphForm}, using the even entry as anchor and the vanishing of the double factorial prefactor in~$\mathsf C^B_N(u,k,A)$.

\subsection{Ordered block sums}

The first way to write the  Chiodo coefficient for any~$A$ is to start from the all-but-one-negative chamber and organize the wall crossings in an appropriate structure. This is done by the following notion. 
\par
\begin{definition} \label{def:blockdatum}
A \emph{block graph datum of genus~$g$} is a tuple $\Omega=(B_1,\dots,B_v;E;\varepsilon;h)$ consisting of the following data:
\begin{enumerate}
\item[(a)] A set partition of $\{1,\ldots,n\}$ into non-empty blocks $B_1,\dots,B_v$, indexed so that $b_1<b_2<\dots<b_v$, where $b_i:=\min B_i$ is the \emph{anchor} of~$B_i$.
\item[(b)] An integer $E\ge0$ and a map $\varepsilon\colon[E]\to\{(i,j):1\le i<j\le v\}$. This defines the \emph{multigraph $G_\Omega$} on the vertex set $[v]$ with edge set $[E]$: the edge $e$ joining $s(e)$ and $t(e)$ where $\varepsilon(e)=(s(e),t(e))$. The graph is required to be connected.
\item[(c)] A vertex genus assignment $h\colon[v]\to\Z_{\ge0}$ with $\sum_ih_i+E-v+1=g$, 
\end{enumerate}
such that the \emph{vertex dimensions}  $N_i:=2h_i-2+|B_i|+\deg(i)\ge1$ for every $i$, where $\deg(i)$ is the number of edges at $i$.
\end{definition}
\par
A \emph{positive flow} for the multigraph~$G_\Omega$ is a vector $\bft\in\Z_{>0}^{[E]}$ satisfying the \emph{flow equations}
\bes
\sum_{s(e)=i}t_e-\sum_{t(e)=i}t_e \= kN_i-a_{B_i} \=\colon \delta_i
\qquad\text{for every vertex~$i$}.
\ees
Given a positive flow we define the \emph{vertex types} for $G_\Omega$ to be
for $i=1,\ldots,v$
\be
A_i(\bft) \= (a_{b_i}, a_j, \,(j \in B_{i} \setminus \{b_i\}), t_e \,(\text{if}\,i = s(e)), -t_e \,(\text{if}\,i = t(e))
\ee
of length~$n_i = |B_i| + \deg(i)$, with the anchor listed first.
\par
Our first formula for Chiodo coefficients valid in any chamber is the following. Let $\mathsf C^{\mathrm{ini}}_{h,m}(k;A)$ denote the polynomial from~\eqref{eq:negative}, evaluated at~$A$ also outside the all-but-one-negative chamber, with its first entry used as anchor.
\par
\begin{prop} \label{prop:BlockGraphForm}
The Chiodo coefficients for any A and for $k>0$ can be written as a sum over
all block graph data in terms of the coefficient function for the initial chamber as
\be \label{eq:CBlockGraphForm}
\mathsf C_{g,n}(k,A) \= \sum_\Omega \frac{1}{E!} \sum_{\bft} \bigl(\prod_{e \in E} t_e \bigr)
\prod_{i=1}^v \mathsf C_{h_i,n_i}^{\mathrm{ini}} (k, A_i(\bft))
\ee
where the sum is over all block graph data~$\Omega$ of genus~$g$ and over all positive flows~$\bft$.
\end{prop}
\par
We let $\mathsf S_{g,n}(k,A)$ denote the block sum on the right hand side of~\eqref{eq:CBlockGraphForm}, so that our goal is $\mathsf C_{g,n}(k,A) = \mathsf S_{g,n}(k,A)$. The main step is the following lemma that establishes the wall-crossing formula for~$\mathsf S_{g,n}$.
\par
\begin{lemma}\label{le:block-sum-wall-crossing}
    Let $k>0$, and cross the wall $\sigma=kc-a_I=0$ at a point lying on no other distinct wall. Let $\Delta\mathsf S_{g,n}$ be the positive-side chamber polynomial minus the negative-side chamber polynomial, evaluated at the same argument. Then at every integral point $(k,A)$ on the positive side with $\sigma<k$,
    \begin{equation}\label{eqn:S-wall-crossing}
        \begin{aligned}
    \Delta\mathsf S_{g,n}(k,A)
    \={}&
    \sum_{(h_1,I,q)}\frac1{q!}
    \sum_{\substack{t_1,\ldots,t_q\in\mathbb Z_{>0}\\
                    t_1+\cdots+t_q=\sigma}}
    \left(\prod_{e=1}^{q}t_e\right)\\
    &\qquad\cdot
    \mathsf S_{h_1,|I|+q}(k, A_I,\bft)\,
    \mathsf S_{h_2,|I^c|+q}(k, A_{I^c},-\bft).
    \end{aligned}
    \end{equation}
    The outer sum runs over the possible cut parameters $(h_1,I,q)$ of $\sigma$.
\end{lemma}
\par
Since the positive-side chamber is an open cone adjacent to the wall, the points with $\sigma<k$ are Zariski dense in it, so~\eqref{eqn:S-wall-crossing} determines the polynomial $\Delta\mathsf S_{g,n}$.
\par
\begin{proof}  
    For a block graph datum $\Omega$, put $\delta_i=kN_i-a_{B_i}$ and
    \begin{equation}\label{eqn:omega-weight}
    \cW_\Omega(k,A;\bft)
    \=
    \left(\prod_e t_e\right)
    \prod_i
    \mathsf C^{\mathrm{ini}}_{h_i,n_i}
    \bigl(k,A_i(\bft)\bigr).
    \end{equation}
    Write $\mathsf S_\Omega$ for the summand of $\mathsf S_{g,n}$ corresponding to $\Omega$. Thus
    \[
    \mathsf S_\Omega(k,A)
    \=
    \frac1{E!}
    \sum_{\substack{\bft\in\mathbb Z_{\ge0}^{E}\\
                    \partial\bft=\bfdelta}}
    \cW_\Omega(k,A;\bft),
    \]
    where $E$ is the number of edges. The one-vertex contribution is the initial polynomial and has no wall crossing; hence assume that
    $\Omega$ has at least two vertices.
\par    
    Let $\phi_e$ be the column of the incidence matrix corresponding to edge $e$ of the graph $G_{\Omega}$, i.e., $\phi_e=e_{s(e)}-e_{t(e)}$. Connectedness implies that these columns span the space of degrees
    \[
    \mathcal D
    \=
    \Bigl\{\bfdelta\in\mathbb R^{V(\Omega)}:
    \sum_i\delta_i=0\Bigr\}.
    \]
    Since $s(e)<t(e)$, the functional $\bfdelta\mapsto-\sum_i i\delta_i$ is strictly positive on every~$\phi_e$. The cone $\{\sum_ew_e\phi_e:w\in\R^E_{\ge0}\}$ generated by the vectors $\phi_e$ is therefore pointed, matching a hypothesis of Berline-Vergne. Moreover,
    \[
    \sum_e\bigl(t(e)-s(e)\bigr)t_e
    \=-\sum_i i\delta_i
    \]
    bounds each nonnegative flow coordinate.
    The reduced incidence matrix is totally unimodular, as recalled in Proposition~\ref{prop:chamber-polynomiality}.
    Consequently, \cite[Theorem~5.1(ii)--(iii)]{BV} gives polynomial formulas for $\mathsf S_\Omega$ on each chamber. Summing over the finitely many block graph data shows that $\mathsf S_{g,n}$ is piecewise polynomial.
\par
By Proposition~\ref{prop:chamber-polynomiality} a block graph datum can contribute to the chosen wall only through a cut with connected shores $U,U^c$ satisfying
    \[
    \bigcup_{i\in U}B_i \=I,
    \qquad
    \sum_{i\in U}N_i \=c.
    \]
    The nonempty, disjoint blocks determine $U$ uniquely. In the degree space $\mathcal D$, this wall is
    \[
    H_U \=\{\bfdelta:\delta(U)=0\},
    \qquad
    \delta(U) \=kc-a_I \=\sigma.
    \]
\par    
    To compute the wall-crossing polynomial of $S_{\Omega}(k,A)$ on $\sigma=0$, we use the formula in \cite[Theorem~5.1(iv), Equation~(5.7)]{BV}. Let $V$ be a finite dimensional vector space, and  $H=\ker \ell$ be a wall given by a linear functional~$\ell$. Let $F^-,F^+$ be two  chambers adjacent along~$H$ such that $\ell<0$ on $F^-$. Take a collection of vectors $\Phi=(\phi_e)_{e\in E}$ spanning $V$, define the set
    $
    J\=\{e:\ell(\phi_e)<0\}
    $
    and the cones
    \[
    \begin{aligned}
    C(\Phi,\bfdelta)
    &\=
    \{\bfw\in\mathbb R_{\ge0}^{E}:
      \textstyle\sum_e w_e\phi_e=\bfdelta\},\\
    C_{\mathrm{flip}}(\Phi,\bfdelta,J)
    &\=
    \{\bfw\in\mathbb R^{E}:
      \textstyle\sum_e w_e\phi_e=\bfdelta,\;
      w_e<0\ (e\in J),\;
      w_e\ge0\ (e\notin J)\}.
    \end{aligned}
    \]
    For a polynomial weight functio $h(\bfw)$ and a chamber $F$, let 
    \[
    S(\Phi,F)(\bfdelta)
    \=
    \sum_{\bfw \in C(\Phi,\bfdelta) \cap \bZ^E}
    h(\bfw),
    \qquad
    \bfdelta\in F\cap\mathbb Z^{V(\Omega)}.
    \]
    To evaluate $S(\Phi,F^-)$ at a point $\bfdelta^+\in F^+$, by \cite[Theorem~5.1(iv), Equation~(5.7)]{BV}
    \[
    S(\Phi,F^-)(\bfdelta^+)
    \=
    \sum_{\bfw\in C(\Phi,\bfdelta^+)\cap\mathbb Z^E}h(\bfw)
    -
    (-1)^{|J|}
    \sum_{\bfw\in C_{\mathrm{flip}}(\Phi,\bfdelta^+,J)
                         \cap\mathbb Z^E}h(\bfw).
    \]
    So the wall crossing of $S(\Phi,F)$ at $H$ evaluated at $\delta^+$ is
    \[
    \Delta S\= S(\Phi,F^+)(\bfdelta^+)-S(\Phi,F^-)(\bfdelta^+) \= (-1)^{|J|}
    \sum_{\bfw\in C_{\mathrm{flip}}(\Phi,\bfdelta^+,J)
                         \cap\mathbb Z^E}h(\bfw).
    \]
    In our context $h(\bfw)=\cW(k,A;\bfw)$. The vector collection $\Phi$ is given by the columns of the incidence matrix, and the function $S_{\Omega}=S/E!$. The shore vertex set $U$ satisfying $\bfdelta(U)=\sigma$ defines the wall and the linear functional
    \[
    H=H_U,\qquad
    \ell(\bfdelta)=\delta(U)=\sum_{i\in U}\delta_i.
    \]
    As
    \[
    \sum_{i\in U}(\phi_e)_i
    \=
    \begin{cases}
    -1,&e\text{ enters }U,\\
     1,&e\text{ leaves }U,\\
     0,&e\text{ is internal to either shore},
    \end{cases}
    \]
    the set $J$ consists precisely of the cut edges entering $U$. Let $m=|J|$. The wall crossing from $F^-$ to $F^+$ is given by the formula
    \[
    \Delta\mathsf S_\Omega(k,A)
    \=
    \frac{(-1)^m}{E!}
    \sum_\bfw
    \cW_\Omega(k,A;\bfw)\,,
    \]
where the sum is over $\bfw\in\mathbb Z^E$ with $\partial\bfw=\bfdelta$ and $w_e <0$ for $e \in J$ and $w_e\geq 0$ otherwise.
\par    
    Reverse the cut edges entering $U$ and replace their weights by their positive magnitudes.
    Their product supplies another $(-1)^m$, cancelling the displayed sign. All cut edges now point from $U$ to $U^c$, and their weights satisfy
    \[
    t_e>0,\qquad \sum_{e\text{ cut}}t_e=\delta(U)=\sigma.
    \]
\par    
    We now prove that every block of each shore contains an original marking, this way, after gluing the cut, every block has its own anchor. Assume $0<\sigma<k$. On each shore, list the original markings first, preserving their order, and then the $q$ new cut markings. Label this list consecutively. If any block contained only new markings, the last block $B_j$ would also contain only new markings.
\par   
    All edges are oriented from earlier to later blocks, so no edge leaves $B_j$. Writing $w_e$ for the internal edge weights, its flow equation would give
    \[
    0\geq-\sum_{e\text{ entering }j}w_e=kN_j-a_{B_j}\geq k-\sigma>0,
    \]
    a contradiction. Thus every block in either shore sum contains an original marking. 
\par    
    If the shores have $E_1,E_2$ internal edges and the cut has $q$ edges, distributing the edge labels gives
    \[
    \frac1{E!}\binom{E}{E_1,E_2,q}
    \=\frac1{E_1!E_2!q!},
    \qquad E=E_1+E_2+q.
    \]
    Summing over the block data consequently gives the two shore block sums and the factor $1/q!$. To recover equation \ref{eqn:S-wall-crossing} regroup the factors of $\cW_\Omega(k,A;\bfw)$ into each shore.
\end{proof}
\par
    \begin{proof}[Proof of Proposition~\ref{prop:BlockGraphForm}]
    Let $\mathsf S_{g,n}$ denote the right-hand side of \eqref{eq:CBlockGraphForm}. By Lemma~\ref{le:block-sum-wall-crossing}, Corollary~\ref{cor:coefficient-wall-crossing}, and induction on $N=2g-2+n$, the two functions have the same wall crossings: after any cut every shore has smaller dimension, and for $N=1$ no splitting exists. It therefore suffices to prove their equality on the all-but-one-negative chamber $a_2,\ldots,a_n<0$.
    \par    
    There, if a block datum has more than one vertex, its first block contains marking~$1$ and has no incoming edges. Since $\sum_iN_i=N$ and every $N_i>0$, its flow equation would give
    \bes
    0 \,\le\,\sum_{s(e)=1}t_e
    \=kN_1-a_{B_1}
    \=a_{B_1^c}-k(N-N_1)<0,
    \ees
    a contradiction. Thus no positive flow exists, and only the single-vertex term remains and we conclude $\mathsf S_{g,n}    \=\mathsf C^{\mathrm{ini}}_{g,n} \=\mathsf C_{g,n}.$
\end{proof}

\subsection{The block-and-permutation sum} \label{sec:blockperm}

The next step of reorganization of the formula simplifies the block graph datum to just a block datum as defined below, at the expense of replacing the Chiodo polynomial $C_{g,n}^{\mathrm{ini}}$ of the initial chamber by the following \emph{block Chiodo polynomial}. For a block $B$, i.e., a subset of $\{1,\ldots,n\}$ with anchor~$b = \min B$ and for $N \in \bZ_{\geq 1}$ we define
\be
\mathsf C^B_N(u,k,A) \= \prod_{i=1}^{N-1}(a_b -ik) [z^{N+1-|B|}]S(kz)^{a_b/k - N} e^{uz} \prod_{i \in B \setminus\{b\}} S(a_iz) 
\ee
as a polynomial in $\bQ[u,k,a_1,\ldots,a_n]/\langle (2g-2+n)k - \sum a_i \rangle$.
\par
A \emph{block datum of genus~$g$} is a pair $\Xi=(B_1,\dots,B_v;N)$ consisting of
\begin{enumerate}
\item[i)] a set partition of $\{1,\ldots,n\}$ into $v\ge2$ non-empty blocks $B_1,\dots,B_v$, indexed so that $b_1<\dots<b_v$, where $b_i:=\min B_i$ is the anchor of $B_i$, and 
\item[ii)] a dimension assignment $[v] \ni i \mapsto N_i \in \Z_{\ge1}$ with $\sum_{i=1}^v N_i=N$.
\end{enumerate}
In the sequel we frequently use the summation over $\Fix(1) = \{\pi \in S_n: \pi(1)=1\}$. For such a permutation we let $\asc(\pi)$ be the number of \emph{ascents}, i.e., of~$j$ such that $\pi_j < \pi_{j+1}$. Call $j$ a \emph{descent}, if $\pi_j > \pi_{j+1}$ with the 'cyclic' convention $\pi_{n+1} = 1$.
\par
We combine the block Chiodo polynomials for given $(\Xi,\pi)$ to
\be \label{eq:combineBlockChiodo}
\mathsf C^\Xi_\pi(k,A) \= \sum_{L_\pi \leq t \leq U_\pi} \prod_{j=1}^v \mathsf C^{B_{\pi(j)}}_{N_{\pi{j}}} \Bigl(\frac{\Delta_{j-1}+\Delta_j-1}2 - t,k,A\Bigr)
\ee
where the arguments and bounds are defined by the deficits $\delta_i = kN_i - a_{B_i}$ and
\be
\Delta_0 = 0, \quad \Delta_j = \sum_{i=1}^j \delta_{\pi(i)}, \quad L_\pi = \max_{\text{$j$ descent}} \Delta_j, \quad
U_\pi = \min_{\text{$j$ ascent}} (\Delta_j - 1)\,.
\ee
If the bound leaves an empty interval, let $\mathsf C^\Xi_\pi(k,A) = 0$.
The following proposition singles out the initial term: a block datum requires~$v \geq 2$ since for $v =1$ there are no bounds for~$t \in \bZ$.
\par
\begin{prop} \label{prop:BlockPermForm}
The Chiodo coefficients for any A and for $k>0$ can be written as a sum over
all block data and permutations as 
\ba \label{eq:CBlockPermForm}
C_{g,n}(k,A) &\= \sum_{\Xi} \sum_{\pi \in \Fix(1)} (-1)^{v-1+\asc(\pi)} \mathsf C^\Xi_\pi(k,A)  \\ 
& \quad +  C_{g,n}^{\mathrm{ini}} (k, A)
\ea
where the sum is over all block data and all permutations fixing one.
\end{prop}
\par
\begin{proof} It suffices to show for each partition $B_1,\ldots,B_v$ with $v \geq 2$ the sum of contributions for all graphs and all vertex genus assignments to~\eqref{eq:CBlockGraphForm} and all flows~$\bft$ is the same as the sum over all $\pi \in \Fix(1)$ and all dimension assignments and all choices of~$t$ of the contribution to~\eqref{eq:CBlockPermForm}.
\par
\textbf{Step~1:} We convert the genus dependence into a dimension dependence and write this dependence as a coefficient extraction. For this, we split the $S(a_iz)$-factors that appear inside the $\mathsf C^{\mathrm{ini}}$-factors of~\eqref{eq:CBlockGraphForm} into those that belong to marked points (which gives again some $\mathsf C_{n}^{\mathrm{ini}}$-factors) and the package the remaining ones for the two ends of every edges. For this purpose we let  $\theta(t;z,z'):=zz'\,t\,S(tz)S(tz')$. We claim that the contribution to~\eqref{eq:CBlockGraphForm} for fixed blocks $\bfB = (B_1,\ldots,B_v)$ and fixed genus assignment~$h$ is
\bes
[\eqref{eq:CBlockGraphForm}]_{\bfB,h} \= \Bigl[\prod_iz_i^{N_i+2-|B_i|}\Bigr]\prod_i\mathsf C_{n}^{\mathrm{ini}} (k, A_{B_i}) \sum_{(E,\varepsilon)}\frac1{E!}\,\sum_{\bft>0 \atop \partial \bft = \bfdelta }\ \prod_e\theta\bigl(t_e;z_{i(e)},z_{j(e)}\bigr),
\ees
where we dropped the dependence on the genus in the index of $\mathsf C_{n}^{\mathrm{ini}}$ to emphasize that it does not depend on~$g$ as a parameter. In fact, this coefficient extraction vanishes unless the genus $h_i:=(N_i+2-|B_i|-d_i)/2$ is a non-negative integer for every $i$, because $\prod_e\theta$ is $\prod_iz_i^{d_i}$ times a series which is even in each~$z_i$. The factors match with those of~\eqref{eq:CBlockGraphForm} and the condition on the flow~$\bft$ is expressed in terms  of $\bfdelta = (\delta_i)_{i \in [v]}$ with $\delta_i = kN_i - a_{B_i}$.
\par
\textbf{Step~2:} We convert the graph sum into a generating series. Suppose we aim to sum quantities over graphs where each edge $e=(ij)$ contributes a factor $\Lambda_{ij}$, if present. (Here $1 \leq i < j \leq v$.) Then, to count all resp. only the connected graphs with vertex set in $V_0 \subset [v]$ we need to take
\be \label{eq:AllConn}
\All_{V_0} \= \exp\Bigl(\sum_{i < j \in V_0} \Lambda_{ij}\Bigr)
\qquad \text{and use} \qquad 
\All_{V_0} \= \sum_{\pi} \prod_{V_1 \in \pi} \Conn_{V_1}
\ee
where $\pi$ is a partition of~$V_0$ and~$V_1$ runs through the parts of~$\pi$. To also include the condition $\partial \bft = \bfdelta$ we introduce a collection of extra variables~$x_i$ for each vertex. That is, we work in the field of iterated Laurent series $\bL = \bK((x_v))((x_{v-1}))\cdots((x_1))$ over $\bK = \bQ((z_1))((z_2))\cdots((z_v))$ so that arbitrary powers of $x_i/x_j$ for $i<j$ are at our disposal. Having flow~$t_e$ along the edge~$e$ will then be recorded by a term $(x_{s(e)}/x_{t(e)})^{t_e}$ and the total flow through each vertex can be read
off in $x_i$-powers. We may thus put
\ba
\Lambda_{ij} &\= \sum_{t \geq 0} \theta(t;z_i,z_j) ({x_i}/{x_j})^t \= \log R(x_i/x_j,z_i,z_j), \\
R(X,z,z') &\= \frac{(1-Xe^{(z-z')/2})(1-Xe^{-(z-z')/2})}{(1-Xe^{(z+z')/2})(1-Xe^{-(z+z')/2})}
\ea
so that with the abbreviation $[\bfx^\bfdelta] = [x_1^{\delta_1}\cdots x_v^{\delta_v}]$ for coefficient extraction
\be \label{eq:withxtodelta}
[\eqref{eq:CBlockGraphForm}]_{\bfB,h} \= \Bigl[\prod_iz_i^{N_i+2-|B_i|}\Bigr]\prod_i\mathsf C_{n}^{\mathrm{ini}} (k, A_{B_i})  [\bfx^\bfdelta] \Conn_{[v]}\,.
\ee
\par
\textbf{Step~3:} The function~$R$ has the shape of a cross-ratio. This becomes even more transparent if we put $p_i:=x_ie^{z_i/2}$ and $q_i:=x_ie^{-z_i/2}$, since then
\bes
R\=\frac{(p_i-p_j)(q_j-q_i)}{(p_i-q_j)(p_j-q_i)} \quad \text{hence}  \quad
\All_{V_0} \= \det\bigl(1/(p_i-q_j)\bigr)_{i,j\in V_0} \cdot \prod_{i\in V_0}(p_i-q_i)\,,
\ees
as can be checked expanding the determinant using Cauchy's determinant formula, the subsequent factor killing the unwanted diagonal terms of the denominator. If we now Laplace-expand the determinant and group the permutations up to cyclic factors, we essentially arrive at the formula that expresses $\All_{[v]}$ in terms of $\Conn_{V_1}$'s. That is, with $\pi \in S_v$, with $V_1$ running over its cycles, and~$\sigma$ running over all cyclic permutations of~$V_1$ 
\be
\All_{V_0} \= \sum_{\pi} \prod_{V_1 \in \pi} (-1)^{|V_1|-1} \sum_{\sigma} \prod_{i \in V_1} \frac{p_i-q_i}{p_i-q_{\sigma(i)}}\,,
\ee
so that since $\Conn$ is uniquely determined by the recursion in~\eqref{eq:AllConn} for all~$V_0$
\be
\Conn_{[v]} \= (-1)^{v-1} \sum_{\sigma \in \Fix_{S_v}(1)} \prod_{i=1}^v \frac{p_{\sigma(i)}-q_{\sigma(i)}}{p_{\sigma(i)}-q_{\sigma(i+1)}}\,.
\ee
which we may plug into~\eqref{eq:withxtodelta}.
\par
\textbf{Step~4:} Last, we convert this expression into the one in~\eqref{eq:CBlockPermForm}. The numerator $p_i-q_i = x_iz_iS(z)$ cancels with the denominator of $\mathsf C_{n}^{\mathrm{ini}} (k, A_{B_i})$, bringing its shape closer to that of $\mathsf C_{N}^B(u,k,A)$, leaving an $x_i$ and shifting the $z_i$-coefficient extraction by one.
\par
Next we expand the denominators $1/(p_{\sigma(i)}-q_{\sigma(i+1)})$ as geometric series to evaluate the extraction~$[\bfx^\bfdelta]$. It is here that the distinction between ascents and descents kicks in, as we have to expand in $x_i/x_j$ for $i<j$. Shifting indexing in the descent case to have uniform exponents in both cases, we find
\bes
\frac{1}{p_{\sigma(i)}-q_{\sigma(i+1)}} \= \begin{cases} - \sum_{m_i \geq 0} x_{\sigma(i)}^{m_i} x_{\sigma(i+1)}^{-m_i-1} e^{m_i z_{\sigma(i)}/2}e^{(m_i+1) z_{\sigma(i+1)}/2}
\\
+ \sum_{m_i \leq -1} x_{\sigma(i)}^{m_i} x_{\sigma(i+1)}^{-m_i-1} e^{m_i z_{\sigma(i)}/2}e^{(m_i+1) z_{\sigma(i+1)}/2}
\end{cases}
\ees
in the case that~$i$ is an ascent and descent respectively. Taking into account the extra factor~$x_i$ the coefficient extraction $[\bfx^\bfdelta]$ forces $m_i$ to agree with~$\Delta_i$ up to sum global shift, the normalization $m_i = \Delta_i-t-1$ for some $t \in \bZ$ will be convenient. The condition that $m_i \geq 0$ resp.\ $m_i \leq -1$ for all ascents resp.\ all descents translates into $L_\pi \leq t \leq U_\pi$. Finally the exponent of $e^{z_i}$ is
\bes (m_i+m_{i+1}+1)/2 \= (\Delta_i+\Delta_{i+1} - 1)/2 -t\,,
\ees
which explains the exponential term in the definition of $\mathsf C_{N}^B(u,k,A)$ and its evaluation point used in~\eqref{eq:combineBlockChiodo}.
\end{proof}
\par
Another way to think of a pair $(\pi, t)$ (for given blocks $B_i$) is as a closed walk through the set of blocks in the cyclic order prescribed by~$\pi$, starting at height~$t$. Here $m_i = \Delta_i- t - 1$ is the height after the $i$-th block, and the window $[L_\pi , U_\pi]$ says that these heights have the prescribed signs at ascents and descents. The difference of the heights $m_{i+1} - m_i = \delta_{\pi(i+1)} = kN_{\pi(i)} - a_{B_\pi{i}}$. For fixed $B_i$ (hence $a_{B_i}$) summing over all vectors of heights is the same as summing over all possibilities of $N_i$. The total sum condition $\sum N_i = N$ is built into the definition, since we consider the $m_i$ as a cyclic vector. 
\par
This observation motivates writing the sum in Proposition~\ref{prop:BlockPermForm} as a $v$-fold matrix product and $m_j$ is the index taken at the $j$-th step. Actually, we take the trace of a matrix product, ensuring that $m_1 = m_{v+1}$.  Technically the fact that signs of the~$m_j$ depends on~$j$ being an ascent or descent is of~$\pi$ is inconvenient. Instead we replace $m_j$ by positive~$r_j \geq 0$ and implement the bounds on $m_j$ by interlacing the matrix product with projector matrices.

\subsection{Matrix rewriting}

We start implementing the preceding remark. From now on we work for $k=2$. Throughout this section matrices are infinite, indexed by $\bZ \times \bZ$. A matrix~$X$ is called \emph{bounded above} if there is some $c>0$ so that there are no entries above the $c$-th superdiagonal, i.e. if $X_{i,j} = 0$ for $j>i+c$. Define matrices by the entries
\be
T_{i,j} \= \delta_{i+1,j}, \qquad D_{i,j} = i\delta_{i,j} \qquad 
\ee
the \emph{translation matrix} on the first superdiagonal, the \emph{diagonal matrix} with~$\bZ$ on the diagonal, and define $P$ and $P_- = 1-P$ to be the projectors onto the positive resp.\ negative entries. Generalize the above definition of~$L$ to all $a \geq 1$
\be
L^{(a)}_{r,r+a}\=1, \qquad L^{(a)}_{r,r+a-2\nu} \= a\cS_{a,\nu}\bigl(\nu-r-\frac{a+1}2\bigr) \quad (\nu \geq 1)\,,
\ee
so that $L = L^{(1)}$.
\par
All these matrices are bounded above. Bounded above matrices form an algebra as each matrix product is a finite sum. For this reason we do not need to address any convergence of matrix products neither here nor in the sequel.
\par
The following lemma also serves later to show that a given solution to the KP hierarchy  actually reduces to a solution of the KdV-hierarchy.
\par
\begin{lemma} \label{le:lpower}
The matrices~$L^{(a)}$ satisfy
\be
L^a \= L^{(a)} \qquad \text{and} \qquad L^2  \= T^2-2D-1.
\ee
In particular the matrix of $L^2$ is upper triangular.
\end{lemma}
\par
\begin{proof} We start with the proof of the first claim for $a$ even together with the $L^2$-formula.  Observe that $(T^2)_{r,s} \= \delta_{r+2,s}$. Then $[D,T^2] = -2T^2$, so $[-2D-1,T^2] = 4T^2$. Abbreviate the right hand side as $R := T^2-2D-1$.
We can compute by differentiation that
\be
\exp\bigl(tR \bigl) \= \exp\Bigl(f(t) T^2 \Bigr) \exp\bigl(t(-2D-1)\bigr)\qquad f(t) \,:=\, \frac{e^{4t}-1}4\,.
\ee
Extracting the coefficient $[t^m]$ from both sides shows that only even shifts of the diagonal are non-zero and those entries are in falling factorial notation
$(m)_\nu := m!/(m-\nu)!$
\be \label{eq:Rmcoeff}
R^m(r,r+2m-2\nu) \= (m)_\nu \,[t^{m}]\bigl( (-f(-t))^{m-\nu} e^{-(2r+1)t} \bigr)\,.
\ee
Using that $S(4t)e^{-2t} = -f(-t)/t$ and that the prefactor in~\eqref{eq:cSanu} for even~$a$ is a falling factorial times a power of two, we check that $L^{2m} = R^m$ for any integer $m \geq 0$.
\par
To cover also odd powers, observe that the right hand side of~\eqref{eq:Rmcoeff} is, for fixed~$r$ and $s = r+2m-2\nu$ a polynomial in~$m$. The matrix multiplication claim $L^{(2m)} \cdot L^{(2n)} = L^{(2m+2n)}$ is an (infinite) collection of (quadratic) identities in these polynomials. Each identity holds for an infinite number of values, namely $m,n \in \bZ_{\geq 0}$, so the identity holds everywhere, in particular for $m,n  \in \tfrac12 \bZ$. Since $m=1/2$ gives indeed the matrix~$L=L^{(1)}$, this proves the claim.
\end{proof}
\par
The exponentiation properties of~$L$ suggest the existence of a base change for which $L^{(a)}$ acts as a shift. We use this in the following form in Section~\ref{sec:kdvproof}. Let $\gamma_a(z) = z^a (\sum_{k \geq 0} g_k(a) z^{-k})$ be the unique sequence of Laurent series in $z^{-1}$ with the normalization $g_0 \equiv 1$ and the cocycle condition $\gamma_a(z) \gamma_b(z+a) = \gamma_{a+b}(z)$. Explicitly, the coefficients are defined by the recursion
\bes
g_k(a) \= \frac1k \sum_{j=0}^{k-1} \binom{a-j}{k+1-j}g_j(a) , \qquad (k \geq 1)\,.
\ees
(They are coefficients of the asymptotic expansion of $\Gamma(z+a)/\Gamma(z)$.)
\par
\begin{prop} \label{prop:Leigenbasis}
The functions $\varphi_r = 2^r \gamma_{r/2}((z^2+1)/4)$ for $r \in \bZ$ are eigenfunctions for all matrices $L^{(a)}$, more precisely
\be
z^a \varphi_r \= \sum_{s \in \bZ} L^{(a)}(r,s) \varphi_{s}\,.
\ee
\end{prop}
\par
\begin{proof} The products are well-defined since $L^{(a)}$ is bounded above and the degrees of monomials in $\varphi_r$ are bounded above. To check the identity for given~$a,r,s$ write $s = r+a-2\nu$. Then the cocycle condition implies
\bes
\varphi_{s}(z) \= 2^{r+a-2\nu} \gamma_{r/2}\bigl(\tfrac{z^2+1}4 \bigr) \gamma_{\frac{a-2\nu}2}\bigl(\tfrac{z^2+2r+1}4 \bigr) \= \varphi_r(z) 2^{a-2\nu} \gamma_{\frac{a-2\nu}2}\bigl(\tfrac{z^2+2r+1}4 \bigr)\,.
\ees
We check the formal identity in the ring of Laurent series in $Z^{-1}$ that
\be
\sum_{\nu \geq 0}  2^{1-2\nu} \wt{a} \cS_{\wt{a},\nu}(\nu-\wt{a}-2z_1) \gamma_{\wt{a}-\nu} (Z) \=  Z^{\wt{a}} \Bigl(1 - \frac{z_1}{Z}\Bigr)^{\wt{a}}
\ee
for all $\wt{a},z_1 \in \bQ$ for the function~$\cS$ from~\eqref{eq:cSanu} determining the entries of~$L^{(a)}$. Then plugging in $\wt{a} = a/2$ and $z_1 = \tfrac{2r+1}4$ and $Z = \tfrac{z^2+2r+1}4 $ gives $(z^2/4)^{\wt{a}} = (z/2)^a$ on the right hand side and this is in view of the first equation exactly the condition to be checked.
\par
To check the identity, compare the coefficients of $Z^{\wt{a}-m}$ for fixed $m\geq 0$. Then both sides are polynomials in~$\wt{a}$ and~$\bz_1$ so it suffices to check them for $\wt{a} \in \bZ$. Argue by induction on~$\wt{a}$ and expand the right hand side as $(Z-z_1)^{\wt{a}}$. The case $\wt{a} = 0$ is obvious and for the induction step we need the relation
\ba
&\phantom{\=} \quad 2(\wt{a}+1)\,\cS_{2\wt{a}+2, \nu}(\nu-\wt{a}-1-2z_1) \\
&\;=\; 2\wt{a}\, \cS_{2\wt{a},\nu}(\nu-\wt{a}-2z_1)
-\; 4(\wt{a} -\nu+1+z_1)\,2\wt{a} \,\cS_{2\wt{a},\nu-1}(\nu-1-\wt{a}-2z_1).
\ea
Unwinding the definition we need
\ba
&\phantom{\=} (m+\nu+1)\,[z^\nu]\,S(2z)^{m+1}e^{(u-1)z}\;+\;(m+2-u)\,[z^{\nu-1}]\,S(2z)^{m+1}e^{(u-1)z}\\
&\= \;(m+1)\,[z^\nu]\,S(2z)^{m}e^{uz}.
\ea
Using $\nu [z^\nu] F = [z^{\nu-1}]F'$ we can write the whole expression as $[z^{\nu}]$-coefficient extraction, and the claim follows from standard properties of~$\sinh(z)$.
\end{proof}
\par
The previous Lemma~\ref{le:lpower} is also an immediate corollary of this proposition.
\par
In the proof of Theorem~\ref{eq:CviaMatrixPower} we will first rewrite the expression from Proposition~\ref{prop:BlockPermForm} in terms of the matrices $W_B$ defined by
\be
W_B(r,s) \= \mathsf C^B_{N}\Bigl(-\frac{r+s+1}2, 2, A \Bigr)\quad \text{ if } \quad N=\frac{r-s+a_B} 2\in\Z_{\ge1},\qquad
\ee
and $W_B(r,s) =0$ otherwise. The next lemma proves auxiliary statements whose role becomes clear in the proof of that theorem.
\par
\begin{lemma} \label{eq:LWidentities}
For a singleton $B=\{a\}$ the matrix $L^{(a)} = T^a + aW_{\{a\}}$ is the sum of its rightmost diagonal term and the remaining matrix~$aW_{\{a\}}$. Moreover we have the commutator identity
\be \label{eq:commWT}
[W_B,T^{a_i}] \= a_i W_{B \cup i} \qquad \text{for $i \in B^c$ with $i > \min B$}
\ee
and the trace identity 
\be \label{eq:evalTRW}
a_n \mathsf C^{\mathrm{ini}}_{g,n}(2,A) \= \Tr(W_{{n}^c} P_- T^{a_n} P)
\ee
\end{lemma}
\par
\begin{proof} The first statement is immediate from the definition.
\par
For~\eqref{eq:commWT} fix $(r,s)$ and observe that $W_{B \cup i}$ and the terms in
$[W_B,T^{a_i}](r,s)=W_B(r,s-a_i)-W_B(r+a_i,s)$ all terms involve $\mathsf C^B_N$ for the same value $N$. Now the claim follows from the definition and
$a_izS(a_iz)=e^{a_iz/2}-e^{-a_iz/2}$.
\par
For~\eqref{eq:evalTRW} we compute  $\Tr(W_{{n}^c} P_- T^{a_n} P) = \sum_{r=0}^{a_n-1}W_B(r,r-a_n)$. The claim follows from the definition and $\sum_{r=0}^{a_n-1}e^{((a_n-1)/2-r)z}=a_nS(a_nz)/S(z)$, which produces the denominator and the last factor needed for $\mathsf C^{\mathrm{ini}}_{g,n}(2,A)$.
\end{proof}
\par
\begin{proof}[Proof of Theorem~\ref{eq:CviaMatrixPower}] To justify regularization and the equality of the two expressions abbreviate  $X=\sum_as_aL^a$ and write formally
\bes
\log\det(Pe^XP)=\operatorname{Tr}\log\bigl(1+P(e^X-1)P\bigr)
\=\sum_{v\ge1}\frac{(-1)^{v-1}}{v}\operatorname{Tr}\Bigl((P(e^X-1)P)^v\Bigr)
\ees
The coefficient of a multilinear monomial $s_{a_1}\cdots s_{a_n}$ in the $v$-th term is thus a sum over ordered set partitions into $v$ blocks, each block $B$ contributing $PL^{a_B}P$. By cyclic invariance of the trace we may suppose $1 \in B_1$ and cancel the denominator~$v$. In the summation order of~\eqref{eq:detseriesexplicit} each term is a finite sum.
\par
On the other hand, we aim to write the right hand side in~\eqref{eq:CBlockPermForm} in Proposition~\ref{prop:BlockPermForm} as a sum of traces of matrix products. Fix an ordered partition $(B_1,\ldots,B_v)$ as in the previous paragraph, with $1 \in B_1$ and let $\pi \in \Fix_{S_v}(1)$ be the permutation so that $B_{\pi(1)},\ldots, B_{\pi(v)}$ together with some $N_i$'s is a block datum~$\Xi$. Following the remarks at the end of Section~\ref{sec:blockperm}  we let $\Pi_j = P$ if $\pi(j) > \pi({j+1})$ and $\Pi_j = -P_-$ otherwise. We claim that
\be
[\eqref{eq:CBlockPermForm}]_{\bfB} \= (-1)^{v-1} \Tr(W_{B_1} \Pi_1 W_{B_2} \cdots W_{B_v} \Pi_v)
\ee
For this suppose that a tuple $\bfr = (r_0,r_1,\ldots,r_v)$ with $r_0 = r_v$ contributes picking the entry $W_{B_i}(r_{i-1},r_i)$ in each factor. The projectors in between force $r_i \leq -1$ at ascents and $r_i \geq 0$ at descents, so $t=r_0$ and $m_i = -1-r_i$ satisfies the conditions of the remark above. Let $N_i = (m_{i} - m_{i-1} + a_{B_i})/2 = (r_{i-1}-r_{i} + a_{B_i})/2$. In this way we associated to $(\bfB,\pi,\bfr)$ the data $(\bfB,t,m_i,N_i)$, a bijection onto the subset with $m_{i+1}-m_i = \delta_j$. At each factor inside the trace we pick
\bas
W_{B_i}(r_{i-1},r_i) &\= 
C_{N_i}^{B_i}\bigl(N_i-r_{i-1}-\frac{a_{B_i}+1}2,2,A_{B_i}\bigr) \\
& \= 
C_{N_i}^{B_i}\Bigl(\frac{\Delta_{i-1} + \Delta_i -1}{2}-t,2,A\Bigr)
\eas
which proves the claim.
\par
So the content of the theorem is that the product of $L^{a_B}$'s interlaced by~$P$'s in the first paragraph is the same as the product of $W_B$'s interlaced by~$\Pi_i$'s in the second paragraph. In the first step we show that we can replace the goal in first paragraph by a product of the individual $L^{a_i}$'s but now 
interlaced by~$\Pi_i$'s depending on ascents and descents.  In the second step
we expand this using $L^{(a)} = T^a + aW_{\{a\}}$. 
\par
To organize this in detail we say that an \emph{anchored word} is a word~$w$ in (say~$\ell$) letters consisting of pairs $(\lambda, X)$  where $\lambda \in \bZ$ is the anchor and $X$ is a bounded above infinite matrix. We suppose that $\lambda_1$ is the smallest anchor and set $\lambda_{\ell+1} = \lambda_1$ for convenience. 
We let $\Pi_j = P$ if $\lambda_j > \lambda_{j+1}$ and $\Pi_j = -P_-$ otherwise. The \emph{trace} of an anchored word is
\be \label{eq:defanchword}
\bigl \langle w  \bigr\rangle \,:=\, (-1)^{\ell-1} \Tr(X_1\Pi_1\ldots X_\ell\Pi_\ell)\,.
\ee
For $r\in\mathbb Z$ let $\langle w\rangle_r:=(-1)^{\ell-1}(X_1\Pi_1\cdots X_\ell\Pi_\ell)(r,r)$ be the $r$-th diagonal entry, so that $\langle w\rangle=\sum_r\langle w\rangle_r$. This uses that for $\ell \ge2$ the entry $\langle w\rangle_r$ vanishes unless $0\le r<a_1+\dots+a_n$, so that $\langle w\rangle$ is indeed a finite sum.
\par
\textbf{Step 1:} For a permutation $\pi \in \Fix_{S_n}(1)$ define the anchored word $w^L_\pi = (\pi(1),L^{(a_{\pi(1)})}),\ldots,(\pi(n),L^{(a_{\pi(n)})})$. We claim that for every $r\ge0$,
\be \label{eq:Lblockgrouping}
\sum_{\bfB} (-1)^{v-1} (P L_{a_{B_1}} P L_{a_{B_2}} \cdots L_{a_{B_v}} P)(r,r)
\= \sum_{\pi  \in \Fix_{S_n}(1)} \bigl \langle w^L_\pi \bigr\rangle_r \,,
\ee
where the first sum is over ordered partitions $\bfB = (B_1,\ldots,B_v)$ with $1 \in B_1$ over all $v \geq 1$. To prove this, start with a fixed~$\pi$ and expand on the right hand side every occurrence of $P_- = 1 - P$ at every ascent. The result is a sum of terms, each of which is a product of $L_{\pi(i)}$'s interlaced with~$P$'s at a set of places~$D \subset \{1,\ldots,n\}$ that contains all descents of~$\pi$  with sign $(-1)^{n-1}(-1)^{n-|D|}=(-1)^{|D|-1}$. Declare the subscripts of the $L$'s between any two~$P$'s to be the sets $B_i$, ordered as they occur in the product. This gives the terms on the left hand side. To see that each ordered block occurs precisely once, order the terms in each block by increasing index and use this to define~$\pi$ (by concatenation) and $D$ containing descents (as the block boundaries).
\par
\textbf{Step 2:} For each $R \subset \{1,\ldots,n\}$ and $\pi \in \Fix_{S_n}(1)$ we define $w^W_{\pi,R}$ to be the word in~$n$ letters, where the $i$-th letter is $(\pi(i),W_{a_{\pi(i)}})$ if $i \in R$ and $(\pi(i),T^{a_{\pi(i)}})$ if $i \not\in R$. By multilinearity
\be \label{eq:wordreorder}
\sum_{\pi  \in \Fix_{S_n}(1)} \bigl \langle w^L_\pi \bigr\rangle
\=
\sum_{R \subset \{1,\ldots,n\}} \sum_{\pi  \in \Fix_{S_n}(1)} \bigl( \prod_{i \in R} a_i\bigr) \,  \bigl \langle w^W_{\pi,R} \bigr\rangle \,.
\ee
We evaluate the right hand side, depending on~$R$.
\par
\noindent
\textbf{Case $1 \not\in R$.} Then $\langle w^W_{\pi,R} \bigr\rangle  = \Tr(T^a Z) = \sum_{r \geq 0} Z(r+a,r)$ for some matrix~$Z$ whose first factor is~$P_-$ (so a non-zero contribution requires $r+a \leq 0$) and whose last factor is~$P$ (so a non-zero contribution requires $r \geq 0$). This implies that  $\langle w^W_{\pi,R} \bigr\rangle = 0 $.
\par
For the remaining cases we rewrite the right hand side for fixed~$R$ using the maximal~$i$ allowed in Lemma~\ref{le:ridofRc}. That is, we compress away all the letters $T^a$ by adding those letters to the index set of the $W$'s, using the commutation property~\eqref{eq:commWT}. With this formula:
\par
\noindent
\textbf{Case $R = \{1\}$.} We take $i = n-2$ in Lemma~\ref{le:ridofRc}. There is one map~$f$, sending every element to one. The letters are $(1,W_{1,\ldots,n-1})$ and $(n,T^{a_n})$ and there is only the identity in $\Fix(1)$. Since the anchors satisfy $1<n$, we have $\Pi_1=-P_-$ and $\Pi_2=P$ in~\eqref{eq:defanchword}, so the trace of this word is
\bes
(-1)^{2-1}\Tr\big(W_{1,\dots,n-1}(-P_-)\,T^{a_n}P\big)
\= \Tr\big(W_{n^c}P_-T^{a_n}P\big) \,.
\ees
It comes with the prefactor $a_1$ from~\eqref{eq:wordreorder} and the prefactor $a_2\cdots a_{n-1}$ from~\eqref{eq:winsertgoal}. Equation~\eqref{eq:evalTRW} shows that this case gives the second line in~\eqref{eq:CBlockPermForm}.
\par
\noindent
\textbf{Case $|R| \geq 2$ and $1 \in R$.} We take $i=|R^c|$ in Lemma~\ref{le:ridofRc}. Observe that a pair $(R,f)$ is the same as a partition $\bfB = (B_1,\ldots,B_n)$ of the set $\{1,\ldots,n\}$, taking $B_i = r_i \cup f^{-1}(r_i$ in one direction and $R$ to be the set of anchors in the other direction. Then the letters in $w(\cL_{|R^c|,f})$ are just the $W_{B_i}$'s and the corresponding term on the right hand side of~\eqref{eq:wordreorder} is just the term in the first line of~\eqref{eq:CBlockPermForm}.
\end{proof}
\par
\begin{lemma} \label{le:ridofRc}
Fix ${R \subset \{1,\ldots,n\}}$ and for any $0\leq i \leq |R^c|$ let $R^c_i$ be the first $i$ elements of $R^c$. Let $\cF = \cF_i$ be the set of maps $f: R^c_i \to R$ with $f(t)<t$. For $f \in \cF$ let $\cL_{i,f}$ be the set of letters
\bes
\cL_{i,f} \= \Bigl\{(b, W_{b \cup f^{-1}(b)}), \, b \in R \Bigr\}
\cup \Bigl\{(t_j, T^{a_{t_j}}),\, j>i \Bigr\}
\ees
for each permutation $\rho \in \Fix_{\mathfrak{S}}(1) \subset {\mathfrak{S}}:={S(\cL_{i,f})}$ let $w_\rho(\cL_{i,f})$ be the word formed by permuting the symbols in $\cL_{i,f}$. Then if $n-i \geq 2$
\be \label{eq:winsertgoal}
\sum_{\pi  \in \Fix_{S_n}\!(1)} \bigl \langle w^W_{\pi,R} \bigr\rangle \= \sum_{f \in \cF} \sum_{\rho \in \Fix_{\mathfrak{S}}(1)}
\prod_{j \leq i} a_{t_j} \,\bigl \langle w(\cL_{i,f}) \bigr\rangle
\ee
\end{lemma}
\begin{proof} For $i=0$ the statement is a tautology. Assume that the statement~$\eqref{eq:winsertgoal}_i$ holds for some $i \leq n-3$. In order to show $\eqref{eq:winsertgoal}_{i+1}$ observe that given $f \in \cF_i$ we can build a map in $f' \in \cF_{i+1}$ by the specification of the image~$b$ of the $i+1$-st letter~$t$ of~$R^c$. The new letters of $\cL_{i+1,f'}$ are obtained from those of $\cL_{i,f}$ by deleting the shift letter $(t,T^{a_t})$ and by modifying the letter $(b,W_{B_b})$ to $(b,W_{B \cup \{t\}})$. The lemma now follows from the claim and the commutator identity~\eqref{eq:commWT}.
\par
\textbf{Claim:} Let $w$ be an anchored word on the letters $(\lambda_i,X_i)$ and consider the sum of traces of insertion of a shift letter after the $j$-th letter. This can be evaluated as
\be
\sum_{j=1}^{L(w)} \bigl\langle w +\!\!_j (\lambda,T^a) \bigr\rangle \= \sum_{i: \lambda_i < \lambda}  \bigl\langle w_{[i]} \bigr\rangle 
\ee
where $w_{[i]}$ is the word with the i-th letter~$X_i$ replaced by $[X_i,T^a]$.
\par
For the proof fix an index $j$ and write $\Pi_{a}^b$ for the projection~$-P_-$ or~$P$ depending on whether $a<b$ or not. In the trace on the left hand side the projection $\Pi_{\lambda_j}^{\lambda_{j+1}}$ is now replaced by
\be
\Pi_{\lambda_j}^{\lambda} \,T^a\, \Pi_{\lambda}^{\lambda_{j+1}}
\= - \mathds{1}_{\lambda_j<\lambda} \,T^a \,\Pi_{\lambda_j}^{\lambda_{j+1}} + \mathds{1}_{\lambda_{j+1}} <\lambda \, \Pi_{\lambda_j}^{\lambda_{j+1}}T^a \,,
\ee
which can be checked by case distinction. Now take the sum over all~$j$ and insert this formula in the definition of~$\langle w \rangle$. If $\lambda_i < \lambda$ then both $X_i T^a$ and $T^a X_i$ occur, and the order in the commutator matches with the sign in the definition of~$\langle w \rangle$ since the word length has increased by one due to the insertion. If $\lambda_i > \lambda$ the letter $X_i$ will not get a $T^a$-factor in any of the terms. This concludes the claim and thus the lemma.
\end{proof}



\section{Chiodo coefficients and KdV hierarchies}
\label{sec:KdV}

Assuming the background on KdV hierarchies that we recall in Section~\ref{sec:KdVbasics} we now want to highlight the similarity of the the following two statements. Let $\bft = (t_0,t_1,\ldots)$ and identify the variables $x=t_0$ and state the precise form of Theorem~\ref{thm:introKdV}.
\par
\begin{theorem}[Witten \cite{Witten2dgrav}, Kontsevich \cite{KontAiry}] \label{thm:WK}
Let $u\in \bQ[x][[t_1,t_2,\dots]]$ be the unique formal solution of the KdV hierarchy \eqref{eq:kdv2} with initial datum
\[
U(x,0,0,\dots)\=x,
\]
and let $\tau(\bft)$ be a the unique $\tau$-function of $u$, with $t_0=x$ and the normalization $\tau(0)=1$ and the one-point function
$\partial_{t_p}\log\tau|_{\bft = 0} = 1/24^g g!$ if $p=3g-2$ and zero otherwise.
Then for all $n\ge2$ and all $d_i\ge0$,
\begin{equation}\label{eq:WK}
\frac{\partial^n\log\tau}{\partial t_{d_1}\cdots\partial t_{d_n}}\bigg|_{\bft=0}=\int_{\barmoduli[{g,n}]}\psi_1^{d_1}\cdots\psi_n^{d_n},\qquad\text{where }\ \sum_{i=1}^nd_i=3g-3+n \,.
\end{equation}
\end{theorem}
\par
Our goal in this section is the parallel statement for top Chiodo coefficients or equivalently for completeled Masur-Veech volumes for quadratic differentials with odd entries only. 
\par
\begin{theorem} \label{thm:kdv}
Let $U \in\bQ[x][[t_1,t_2,\dots]]$ be the unique formal solution of the KdV hierarchy \eqref{eq:kdv2} with initial datum
\[
u(x,0,0,\dots) \=\frac{x^2}{2},
\]
and let $\tau_{\mathsf C}$ be a tau function of $u$, with $t_0=x$. Then for every odd tuple $A=(a_1,\dots,a_n) \in \bZ^n_{>0}$ wit $n$ even, writing $a_i=2p_i+1$,
\begin{equation}\label{eq:kdvcoef}
\frac{\partial^n\log\tau_{\mathsf C}}{\partial t_{p_1}\cdots\partial t_{p_n}}\bigg|_{\bft=0} \=\frac{(-1)^{N/2}}{\prod_{i=1}^n(a_i-2)!!} \ \mathsf C_{g,n}(2,A)\,.
\end{equation}
\end{theorem}
The non-uniqueness of the $\tau$-function in this statement is by $\exp$ of a linear function in the~$t_i$ for which we have, contrary to Witten--Kontsevich, no natural normalization since odd~$A$ always have $n \geq 2$. We may thus equivalently restate the theorem in terms of the generating function as in~\eqref{eq:Cgenfct} and the substitution $t_p=\zeta_8^{-(2p+1)}(2p+1)!!\,s_{2p+1}$ as
\[
\mathsf C(\bfs) \=\log\tau\bigl(\bft(\bfs)\bigr)
\]
modulo terms of degree $\le 1$ and the Taylor coefficients at values where~$n$ is odd or some $a_i$ is even.
\par
For more context we mention other instances, where the change of the initial datum gives other generating series of interest. For example $U(x) = 1/(8(x-1)^2)$ give the Brezin--Gross--Witten/Norbury theta class, see \cite{DYZ,GNYZ}. Our KdV exposition follows \cite{DYZ} closely.
\par
The proof of Theorem~\eqref{thm:kdv} will rely on the fact that a determinant
of a semi-infinite exponential of powers of a monic Hessenberg matrix is a tau function of a discrete KP hierarchy, in fact one that is $2$-reduced. An introduction to this terminology is provided in Section~\eqref{sec:KdVbasics}, too.
Proofs of claims where we don't explicity provide a citation can be found e.g.\ in \cite{HarBal}

\subsection{KdV hierarchy and its $\tau$-function}
\label{sec:KdVbasics}

The Korteweg--de-Vries (KdV) equation, describing the behaviour of water waves in shallow water, is the equation
\be \label{eq:kdv1}
u_t \= u u_x + \frac{1}{12} u_{xxx} \qquad \text{for $u = u(x,t)$.}
\ee
It generalizes to a series of differential equations for the function $u = u(\bft)$ in the multi-variable $\bft = (t_0=x,t_1,t_2,\ldots)$ with distinguised variable $t_0=x$ given by the \emph{KdV hierarchy}
\be \label{eq:kdv2}
\frac{\partial u}{\partial t_k} \= \frac{u^k}{k!} u_x + Q_k
\ee
with differential operators $Q_k$ uniquely specified by the property following property. Let $\cA = \bQ[u_0,u_1,u_2\ldots]$ with grading by $\deg(u_i)=i$ and derivation $\partial(u_i) = u_{i+1}$. Then for arbitrary~$Q_k \in \cA^{\geq 2}$ we consider derivations~$D_k$ with $Q_0 = 0$ and $Q_1 = u_3/12$
\be \label{eq:abstractkdv}
D_0 \= \partial, \quad [D_k,D_0] \= 0, \quad D_k(u_0) \= \frac{u_0^k}{k!} u_1 + Q_k
\ee
the remaining~$Q_k$ are uniquely determined by the condition $[D_k,D_1]=0$. The
system~\eqref{eq:abstractkdv} is called an \emph{abstract KdV hierarchy} and it specialized to~\eqref{eq:kdv2} under $u_i \mapsto \partial_x^i u$ and $D \mapsto \partial/\partial_{t_k}$. Solving the  KdV hierarchy gives a one-to-one correspondence
\bes
\{\text{initial datum $f \in \bQ((x))$}\} \leftrightarrow \{\text{solution $u = u(\bft)$ of~\eqref{eq:kdv2} with $u(x,0,\ldots) = f$}\}\,.
\ees
\par
A \emph{$\tau$-structure} for the abstract KdV-hierarchy is defined to be a collection of elements $\Omega_{p,q}$ for $p,q \geq 0$ with the properties
\be \label{eq:Omegafromu}
\Omega_{0,0} \= u_0, \quad \Omega_{p,q} \= \Omega_{q,p} \quad D_r(\Omega_{p,q}) = D_q(\Omega_{p,r})\,.
\ee
Such a $\tau$-structure exists and is there is a unique \emph{canonical} one with the additional condition that all $\Omega_{p,q}$ vanish if setting all $u_i=0$. Write $\Omega_{p,q}(\bft)$ for the image of~$\Omega_{p,q}$ under $u_i \mapsto \partial_x^i u$ for a solution~$u=u(\bft)$ of~\eqref{eq:kdv2}. Then there exists a unqiue (up to $\exp$ of a linear expression in the~$t_i$) \emph{$\tau$-function of the solution~$u$} with
\be \label{eq:Omegafromtau}
\Omega_{p,q}(\bft) \= \frac{\partial^2}{\partial_{t_p} \partial_{t_q}} \log \tau(\bft)\,.
\ee
\par
\medskip
\paragraph{\textbf{KP hierarchy and its $\tau$-function}} 
In a multi-variable $\bfT = (X=T_1,T_2\ldots)$ consider a collection of functions $\bfu = (u_1(\bfT), u_2(\bfT), \ldots)$ and package them into the \emph{Lax operator}, the pseudo-differential operator
\be
\cL = \partial + \sum_{j \geq 1} u_j \partial^{-j} \qquad  \partial:= \partial/\partial X
\ee
The \emph{KP hierarchy} is the system of equations
\be \label{eq:KP}
\frac{\partial}{\partial T_k} \cL \= [(\cL^k)_+,\cL], \qquad (k \geq 1)
\ee
where $P_+ := \sum_{j \geq 0}^m a_j  \partial^{j}$ denotes the differential operator part of a   pseudo-differential operator $P := \sum_{j \leq m} a_j  \partial^{j}$. As for KdV, a solution is uniquely determined uniquely by the initial data $\bfu^\circ := \bfu|_{T_2=T_3=\cdots=0}$.
\par
An arbitrary solution to the KP hierarchy can be compactly represented by a \emph{ $\tau$-function for the KP hierarchy} $\tau(\bfT)$ with the property that we can retrieve
\be \label{eq:uifromtau}
u_1(\bfT) \= \frac{ \partial^2 \log \tau(\bfT)}{\partial T_1^2}, \qquad u_2(\bfT) \= 
\frac12 \frac{ \partial^2 \log \tau(\bfT)}{\partial T_1\partial T_2} - \frac12 \frac{ \partial^3 \log \tau(\bfT)}{\partial T_1^3} , \quad \ldots, 
\ee
using a collection of differential operators determined below
\par
Abstractly a \emph{$\tau$-function for KP} is a formal power series $\tau\in \bC[[\bfT]]$ with invertible constant term and such that
\bes
\operatorname{Res}_z\,e^{\xi(\bfT-\bfT',z)}\,\tau\bigl(\bfT-[z^{-1}]\bigr)\,\tau\bigl(\bfT'+[z^{-1}]\bigr)=0,\quad \bfT = (T_1,T_2,\ldots), \bfT' = (T'_1,T'_2,\ldots), 
\ees
where $[z^{-1}] = (z^{-1},\tfrac12z^{-2},\tfrac13z^{-3},\dots)$ and
\bes
\xi(T,z) \,:=\, \sum_{k\ge1}T_kz^k\,.
\ees
Given a $\tau$-function, the functions
\be \label{eq:assWAVE}
\psi(\bfT,z) \,:=\, e^{\xi(\bfT,z)}\frac{\tau(T-[z^{-1}])}{\tau(T)},
\qquad\psi^*(\bfT,z)\,:=\,e^{-\xi(\bfT,z)}\frac{\tau(\bfT+[z^{-1}])}{\tau(\bfT)}
\ee
are called a \emph{wave function} (or \emph{Baker function})  and a dual wave function respectively. They satisfy the \emph{KP evolution differential equations} $\cL \psi = z \psi$ and $\partial_{T_k} \psi = (\cL^k)_+ \psi$ and the dual evolution equations $\mathcal L^*\psi^*= z\psi^*$ and $\partial_{T_k}\psi^*=-\bigl((\mathcal L^k)_+\bigr)^*\psi^*$, where $(\cdot)^*$ is the adjoint pseudo-differential operator. Conversely, given two functions $\psi\in e^\xi(1+z^{-1}  \bC[[\bfT]][[z^{-1}]])$ and $\psi^*\in e^{-\xi}(1+z^{-1} \bC[[\bfT]][[z^{-1}]])$, they are a wave function and its dual if and only if the bilinear identity
\be \label{eq:ResPsiPsi}
\operatorname{Res}_z\,\psi(\bfT,z)\,\psi^*(\bfT',z) \=0 \qquad \in \bC[\bfT, \bfT'].
\ee
holds.
\par
Given a wave function $\psi$ define the \emph{dressing operator} $\Phi$ by
\bes
\Phi \= \Bigl(1 + \sum_{j \geq 1} w_j(\bfT)  \partial^{-j}\Bigr)
\quad \text{where} \quad \frac{\tau(T-[z^{-1}])}{\tau(T)}
\=  1 + \sum_{j \geq 1} w_j(\bfT) z^j
\ees
and where $\partial = \partial_{T_1}$. Then we retrieve the wave function as $\psi = \Phi e^{\xi(\bfT,z)}$ and the KP Lax operator by  $\cL = \Phi \partial \Phi$.
This also specifies the differential operators above.
\par
\medskip
\paragraph{\textbf{Complete symmetric polynomials}} In passing we fix notation and properties that can be found e.g.\ in \cite{Macdonald}. The polynomials~$h(\bfT)$ defined by the expansion
\be \label{eq:defhT}
e^{\xi(\bfT,z)} \= \sum_{m \geq 0} h_m(\bfT) z^m, \qquad \text{and $h_m = 0$ for $m<0$}
\ee
are the \emph{complete symmetric polynomials} after subsitution for $T_k = p_k/k$ the power sums. For any partition~$\lambda$ the \emph{Schur polynomials} can
be defined via the \emph{Jacobi-Trudi formula}
\be \label{eq:defSlambda}
s_\lambda(\bfT) \= \det(h_{\lambda_i-i+j}(\bfT)). \qquad \text{In particular
$s_\lambda(-\bfT) \=(-1)^{|\lambda|}s_{\lambda'}(\bfT)$.}
\ee
For partitions we often use Frobenius coordinates~$\lambda = (\bfalpha,\bfbeta) = (\alpha_1, \ldots, \alpha_d|\beta_1,\ldots,\beta_d)$ with $\alpha_i$'s and $\beta_i$'s descending, non-negative and~$d$ the diagonal length. A partition with $d=1$ is called a \emph{hook}. In particular we have
\be \label{eq:GiambHook}
s_{(\bfalpha|\bfbeta)} \=\det(s_{(\alpha_i|\beta_j)})_{i,j=1}^d \qquad \text{and} \qquad
s_{(\alpha|\beta)} \= (-1)^{\beta}\sum_{i=0}^\beta h_{\alpha+1+i}h_{\beta - i}(-\bfT)\,,
\ee
referred to as \emph{Giambelli formula} and \emph{hook formula}.
\par
\medskip
\paragraph{\textbf{The Sato Grassmanian}} Let $\cH:= \{ \sum_{j \le m} h_j z^j, \, h_j \in \bC \}$ be the space of formal Laurent series with the $z^{-1}$-adic topology and decompose it as $\mathcal H =\mathcal H_+\oplus\mathcal H_-$ with $\mathcal H_+:= \bC[z]$ and $\mathcal H_-:=z^{-1} \bC[[z^{-1}]]$ with projections $\Pi_\pm$ onto these summands.
\par
(We emphasize the distinction of this formal approach (as in e.g.\ Sato \cite{Sato} or see the overview \cite[Section~5]{MulaseKP}) with the analytic approach using Hilbert space (typically $L^2(S^1)$ as in Segal-Wilson \cite{SegalWilson}) and determinants for Fredholm operators. We are forced to work in this formal context, since the point $W_L \subset \cH$ we are most interested in (see Lemma~\ref{le:LgivesW} below) has affine coordinates with factorial growth (see Proposition~\ref{prop:Chiodo2para} and Section~\ref{sec:asymptotics}) and thus does not define a point in Segal-Wilson Grassmanian. The price we pay is that determinants are not automatically defined. We can afford this, since all $\log \det \tau_w$-expressions we care about have an operator of finite rank, of the form $\Pi_+z^a(1-p_\bfT)\Pi_+$ as defined below, in their product expansion. This is completely parallel to the situation of Witten-Kontsevich, e.g.\ \cite{BaloghYang} where the coefficients of the $\tau$-function or $R$-matrix also have factorial growth rates.)
\par
An \emph{admissible frame} is a sequence $(w_n)_{n\ge0}$ in $\mathcal H$ with $w_n\in z^{d_n}(1+z^{-1}\bC[[z^{-1}]])$ for integers $d_0<d_1<d_2<\cdots$ are integers with $d_n=n$ for all large $n$. 
\par
The \emph{Sato Grassmannian} $\mathrm{Gr}(\cH)$ is the set of subspaces $W\subset\mathcal H$ spanned by admissible frames. Such a subspace~$W$ determines a \emph{Maya diagram}~$\lambda$ (and hence a partition denoted by the same letter) by letting $\lambda_{n+1} = n-d_n$. The \emph{Schubert cells~$C_\lambda$} consists of all subspaces~$W$ with $\lambda(W) =\lambda$, the \emph{big cell} is $C_\emptyset$.
\par
Let $W$ be in the big cell. We can express this subspace using the \emph{normalized basis}
\[
v_n(z) \= z^n + \sum_{m\ge0} W_{n,m}\,z^{-m-1}\qquad(n\ge0),
\]
The coefficients~$W_{n,m} \in \bC$ are called the \emph{affine coordinates} of~$W$. Using the functions~$h_m(\bfT)$ from~\eqref{eq:defhT} we define matrices $G$,~$E$ and its inverse by
\be \label{eq:defEGEinv}
G_{m,k}(\bfT):=h_{m+k+1}(-\bfT),\qquad E_{n,m}(\bfT):=h_{m-n}(-\bfT),\qquad(E^{-1})_{n,m}=h_{m-n}(\bfT).
\ee
so that in the basis $(v_n)$ of~$W$ and $z^m$ of~$\cH_+$ the represent the maps
\[
\bigl[\Pi_+e^{-\xi(\bfT,z)}\big|_W\bigr]_{n,m} \=(E+WG)_{n,m},\qquad\bigl[\Pi_+e^{-\xi(T,z)}\big|_{\mathcal H_+}\bigr]_{n,m}=E_{n,m},
\]
\par
From \cite[Theorem~4.1, Appendix]{Sato} or \cite[Section~4.6.2]{HarBal} we know: 
\par
\begin{prop} \label{prop:bigcell}
If $W$ is a point in the big cell, then the regularized determinant
\be \label{eq:regdet}
\tau_W(\bfT) :=  \frac{\det(\Pi_+e^{-\xi(\bfT,z)}|_W)}{\det(\Pi_+e^{-\xi(\bfT,z)}|_{\mathcal H_+}))}
:= \det(1 + W \,G(\bfT)\,E^{-1}(\bfT))
\ee
is a $\tau$-function for KP.
\par
Conversely, given a $\tau$-function, the span of the derivatives $\partial_{T_1}^j \psi(\bfT,z)|_{\bfT=0}$ of the associated wave function~\eqref{eq:assWAVE} and for all $j \geq 0$ is a point in the big cell of the Sato Grassmanian, and the two maps are inverses to each other.
\end{prop}
\par
The Sato Grassmanian comes with two group actions by infinite rank abelian groups, i.e. with \emph{two flows}. The abelian group $\Gamma_+=\{e^{\xi(\bfT,z)}\}$ acts on $\mathrm{Gr}$ by multiplication and we denote the image after 'time~$\bfT$ by $W(\bfT) = e^{-\xi(\bfT,z)} W$. The corresponding~$\tau$-functions are related by
\be \label{eq:tauTTprime}
\tau_{e^{-\xi(\bfT')}W}(\bfT) \=\tau_W(\bfT+\bfT')/\tau_W(\bfT')
\ee
which can justified in the form  $\tau_W(\bfT+\bfT')=\tau_W(\bfT')\,\tau_{W(\bfT')}(\bfT)$ by observing that both sides have the same wave function. (We mention in passing the second group actions of $\Gamma_-=\{g=\exp(\sum_{k\ge1}c_kz^{-k})\}$ by gauge transformations  $\psi_{gW}=g\,\psi_W$ on the wave functions or by multiplication $\tau_{gW}(\bfT) = \exp(-\sum_kk\,c_kT_k)\tau_W(\bfT)$ on $\tau$-functions, but we will not need it in the sequel.)
\par
\medskip
\paragraph{\textbf{KdV as special case of KP}} A solution $\bfu(\bfT)$ of the KP hierarchy is \emph{2-reduced} if $\cL^2$ is a differential operator, in which case necessarily $\cL^2 = \partial^2 + 2u_1$. This property has the following useful characterization and consequences, see e.g. \cite[Theorem~4.15.1]{HarBal}.
\par
\begin{prop} \label{prop:2redchar} The solution $\bfu(\bfT)$ is $2$-reduced if
and only if
\begin{itemize}
\item[i)] the corresponding point $W$ satisfies $z^2W \subset W$, if and only if
\item[ii)] the even index derivatives $\partial_{T_{2j}} \log \tau_W$ are constant for all~$j \geq 1$, i.e.\  up to a factor $e^{\sum c_j T_{2j}}$ for appropriate~$c_j$ the function $\tau_W$ does not depend on the even index variables.
\end{itemize}
\end{prop}
\par
We next recall that the notions of $\tau$-functions and solutions correspond to each other in the $2$-reduced situation between KdV and KP after appropriate variable substitution.
\par
\begin{prop} \label{prop:tauviaSatoGr}
  Suppose that $\tau(\bfT)$ is a $\tau$-function of the KP hierarchy~\eqref{eq:KP} and the corresponding solution~$\bfu(\bfT)$ is $2$-reduced. Let $\tau^\natural = e^{\sum c_j T_{2j}} \tau$ be the shift that does not depend on the even index variables. Then
\bes
\tau^{\mathrm{KdV}}(\bft) := \tau^\natural(\bfT) |_{T_{2p}=0,\, T_{2p+1} = t_{p}/(2p+1)!!, \,\, p \geq 0}
\ees
is a $\tau$-function for the KdV hierarchy, i.e.\ it satisfies~\eqref{eq:Omegafromtau} and 
\bes
u(\bft) \,:=\, \partial_x^2 \log \tau^{\mathrm{KdV}}(\bft)
\ees
is the corresponding solution~\eqref{eq:kdv2}.
\end{prop}
\par
\begin{proof} See \cite[Proposition~4.12]{SegalWilson} for the statement about solutions and e.g.\cite[End of Section~4.1]{BDY} for the verification of the $\tau$-function property for KdV.
\end{proof}
\par

\subsection{The proof of Theorem~\ref{thm:kdv}}  \label{sec:kdvproof}

The general observation Proposition~\ref{prop:WgivesCyclicSum} about the structure of $\tau$-functions is the main motivation for this section. We then define the point $W=W_L$ in the Sato Grassmanian specific to the matrix~$L$  from~\eqref{eq:defL}. The shape of the cyclic matrix trace in the structure result matches the matrix trace in Theorem~\ref{eq:CviaMatrixPower}, so $\tau_{W_L}$ is a solution to KP whose coefficients encode the Chiodo coefficients $\mathsf C_{g,n}(2,A)$. Then it remains to reduce from KP to KdV and finally to determine the initial value that produces the given $\tau$-function $\tau_{W_L}$. 
\par
We elaborate on this outline. Our first goal is to give an expression for teh $n$-point function, or its coefficients, given as $n$-fold derivatives. The special value of the formula after setting $\bfT = 0$, which is what we care about exclusively in the sequel is in the literature in many disguises, e.g. \cite[Theorem~2.1]{YangZhou}. But we could not locate a formulation using projection operators, which is convenient to compare with Theorem~\ref{eq:CviaMatrixPower}, so we give a self-contained proof. It is for its inductive shape that we need the $\bfT$-depending version of the statement.
\par
Let $p_\bfT$ be the projection of $\cH[[\bfT]]$ onto $W(\bfT) = e^{-\xi(\bfT,z)} W$ along $\cH_-[[\bfT]]$ and write $p = p_\bfT|_{\bfT=0}$. Define the projections $\Pi_a^b = p_\bfT$ if $a>b$ and $\Pi_a^b = 1-p_\bfT$ otherwise.
\par
\begin{prop} \label{prop:WgivesCyclicSum}
Let $W$ be an arbitrary point of the big cell in the Sato Grassmanian. Then its $\tau$-function can be expressed for all $n \geq 2$ and all $a_i \geq 1$ as
\ba \label{eq:cyclicsum}
&\phantom{\=}\,\, \partial_{T_{a_1}}\cdots\partial_{T_{a_n}}\log\tau_W(\bfT) \\
&\= \sum_{\pi \in \Fix_{S_n}(1)} (-1)^{\asc -1} \Tr\bigl(\Pi_+ z^{a_{\pi(1)}} \Pi_{\pi(1)}^{\pi(2)} z^{a_{\pi(2)}} \cdots z^{a_{\pi(n)}} \Pi_{\pi(n)}^{\pi(1)} \Pi_+\bigr)
\ea
\end{prop}
\par
We start the proof with a single derivative and the derivative of the projection operator.
\par
\begin{lemma} \label{lem:derivs}
For any $a\ge1$  the operator $\Pi_+z^a(1-p_\bfT)\Pi_+$ restricted to $\cH_+[[\bfT]]$ has image in $\langle 1,\dots,z^{a-1} \rangle$, and
\be \label{eq:1ptfct}
\partial_{T_a}\log\tau_W(\bfT) \= \Tr \bigl(\Pi_+z^a(1-p_\bfT)\Pi_+\bigr).
\ee
Moreover, $\partial_{T_a} p_\bfT \=-(1-p_\bfT)\,z^a\,p_\bfT$ and
$\partial_{T_a}(1-p_\bfT) = (1-p_\bfT)z^{a} p_\bfT$.
\end{lemma}
\par
\begin{proof} The first statement is obvious from $\mathrm{Im}(1-p_\bfT)\Pi_+ \subseteq \cH_-$.  We prove~\eqref{eq:1ptfct} first at $\bfT=0$ starting with the determinant expression in Proposition~\eqref{prop:bigcell}. Differentiating and using $\partial_{T_a}h_j(-\bfT)|_0=-\delta_{ja}$ for both $G(\bfT)$ and $E^{-1}(\bfT)$ we find that the left hand side equals $-\sum_{n<a} W_{n,a-1-n}$.
Since $(1-p)z^n = z^n-v_n =-\sum_mW_{n,m}z^{-m-1}$, so the $z^n$-coefficient
in $\Pi_+z^a(1-p)z^n$ is $-W_{n,a-1-n}$ and the right hand side has the same trace.
\par
To prove this statement for general~$\bfT$ take the log of~\eqref{eq:tauTTprime} and differentiate with respect to~$\bfT_a'$, apply the chain rule and set $\bfT'=0$. We get $\partial_{T_a}\log\tau_W(\bfT)=\partial_{T'_a}\log\tau_{W(\bfT)}(\bfT')|_{\bfT'=0}$ and now the proven statement for $\bfT'=0$ (and the arbitrary point $W(\bfT)$) gives the claim.
\par
For the moreover-statement we differentiate the defining condition $p_\bfT e^{-\xi(\bfT)}w=e^{-\xi(\bfT)}w$ for any~$w \in W$ with respect to~$T_a$. This gives $(\partial_{T_a} p_\bfT) =-(1-p_\bfT)z^a $  on the image of $p_\bfT$. Now precompose with $p_\bfT$ and use that this is a projector.
\end{proof}
\par
\begin{proof}[Proof of Proposition~\ref{prop:WgivesCyclicSum}]
For $n=2$ differentiate the formula in the lemma with respect to $T_{a_2}$. and apply the second statement. We now argue by induction and assume that the formula holds for $n-1$ derivatives. On the right hand side of this formula the $\bfT$-dependence is only in the projectors. Comparing the two formulas at the end of the previous lemma we see that takeing $\partial_{T_{a_n}}$ produces a $(1-p_\bfT)z^{a_n} p_\bfT$-term inserted after each projection $\Pi_{\pi(i)}^{\pi(i+1)}$ , with sign depending on whether $\pi(i) < \pi(i+1)$ or not. It is clear that the summands for each $\pi \in \Fix_{S_n}(1)$ (now in $S_n$) arises this way. By case distinction one checks that the sign in every new term is again $(-1)^{\asc -1}$
\end{proof}
\par
Since  the leading term of $\varphi_r$ is~$z^r$ by construction we record:
\par
\begin{lemma} \label{le:LgivesW}
The span of the eigenfunctions~$\varphi_r$  of~$L$ for $r \geq 0$ as given in Proposition~\ref{prop:Leigenbasis} is a point~$W = W_L$ in the big cell of the Sato Grassmanian.
\end{lemma}
\par
\par
We recognize the $n$-point function of the $\tau$-function associated with~$W_L$ after performing a base change:
\par
\begin{prop} \label{prop:tauLis }
For $n \geq 2$ and any $a_i \geq 1$ the $\tau$-function associated with the point~$W_L$ has derivatives
\be \label{eq:dertaugivesC}
\partial_{T_{a_1}}\cdots\partial_{T_{a_n}}\log\tau_{W_L}\big|_{\bfT=0} \=(-1)^n
\Bigl(\prod_{i=1}^n a_i \Bigr) \mathsf C_{g,n}(2;A)
\ee
\end{prop}
\par
\begin{proof} Write $Y:= z^{a_1} \Pi_{\pi(1)}^{\pi(2)} z^{a2} \cdots \Pi_{\pi(n-1)}^{\pi(n)} z^{a_n} |_{\bfT = 0}$ for the operator on~$\cH$ given by the restriction of the middle terms on the right hand side of~\eqref{eq:cyclicsum}. Observe that $\Pi_{\pi(n)}^{\pi(1)} = p$ at $\bfT=0$ and its restrction to~$\cH_+$ is the inverse to the map $\Pi_+: W_L \to \cH$. Conjugation invariance of traces implies 
\be
\Tr\bigl(\Pi_+ Y \Pi_{\pi(n)}^{\pi(1)} \Pi_+\bigr) \= \Tr_{W_L}(pY|_{W_L})\,.
\ee
Now we change basis. Multiplication by $z$ in the standard basis corresponds to multiplication by~$L$ in the basis of~$\varphi_r$ by Proposition~\ref{prop:Leigenbasis}. Comparing this to the conclusion of Theorem~\ref{eq:CviaMatrixPower} or more precisely to the right hand side of~\eqref{eq:Lblockgrouping} concludes the proof after verification that the projectors in between the $L$-powers are defined by the same formula here and in the definition of anchored words.
\end{proof}
\par
\begin{prop} The distinguished subspace~$W_L$ satisfies $z^2W_L\subset W_L$. In particular the solution~$\bfu_W(\bfT)$ is $2$-reduced. The shifted function
$\tau^\natural(\bfT) = e^{\sum c_j T_{2j}} \tau_{W_L}(\bfT)$ with coefficients $c_j$ as Proposition~\ref{prop:tauviaSatoGr} so that the even derivatives vanish is again a $\tau$-function and for all $a_i$ odd the derivatives still pick out the Chiodo coefficients as stated precisely in~\eqref{eq:dertaugivesC}.
\end{prop} 
\par
Proposition~\ref{prop:tauviaSatoGr} now gives a $\tau$-function $\wt{\tau}_{\mathsf C}(\bft)$ for KdV with all the properties stated in Theorem~\ref{thm:kdv} except for the initial value. We make a cosmetic change to get rid of a sign in the final formula and set
\be
\tau_{\mathsf C}(\{t_i\}_{i \in \bN_0}) =  \wt{\tau}_{\mathsf C}(\{\zeta_8^{2i+1}t_i\}_{i \in \bN_0} )\,.
\ee
\par
\begin{proof} Using Lemma~\ref{le:lpower} we compute that 
$z^2\varphi_r=\varphi_{r+2}-(2r+1)\varphi_r$, which lies in $W_L$ for $r\ge0$.
by 
\end{proof}
\par
\begin{prop} The initial value of the solution~$U$ associated with $\tau_{\mathsf C}(\bft)$ is $U(x) = x^2/2$.
\end{prop}
\par
\begin{proof} 
By~\eqref{eq:Omegafromu} and~\eqref{eq:Omegafromtau} the solution is the second $t_0$-derivative of~$\log \tau_{\mathsf C}$. To compute the restriction of the solution to a function in $x=t_0$ only involves only coefficients with all entries $a_i=1$ (i.e.\ geometrically simple poles), this gives a non-zero value for $n=4$ simple poles in genus zero only. Since $\mathsf C_{0,4}(2,(1)^4) = -1$, after taking two $t_0$-derivatives a non-zero coefficient for $x^2$ only.
\end{proof}
\par
This concludes the \emph{proof of Theorem~\ref{thm:kdv}.}



\section{The affine coordinates of the function $\tau_{\mathsf C}$}
\label{sec:affinecoordinate}

In this section we start from the expression of Chiodo coefficients as~$\tau$-function and use standard properties of these $\tau$-functions to derive yet another form. Despite still being an alternating sum it is distiguished over all preceding formulas that the higher terms are negligable in size compared to the first and so this formula is actually useful for asymptotics.
\par
The point~$W$ in the Sato Grassmanian associated with a solution to KP is characterized by its affine coordinates. In terms of these we can compute the $n$-point function associated with the $\tau$-function by evaluating a determinant, which will make an evaluation of Schur functions associated with hook partitions $\bigl\langle s_{\alpha_{i+1}|\beta_i} \bigr\rangle_A$ appear, see~\eqref{eq:SchHookEvl}. Second, we need to compute the affine coordinates $W_{n,m}$ explicitly, which we will do in terms of Chiodo coefficients for strata with a single zero and a single simple pole. Ready to use for the next sections the result will be:
\par
\begin{theorem} \label{thm:ChiodoHook}
The Chiodo coefficients for $k=2$ and odd~$A$ with $n$ even can be computed as
\be
(-1)^{N/2} \Bigl(\prod_{i=1}^n a_i \Bigr)\mathsf C_{g,n}(2,A) \= \partial_{t_{a_1}} \cdots \partial_{t_{a_n}} \log \det(1+\cW \H(\bft))|_{\bft = 0}
\ee
where $H(\bft)_{i,j} = s_{(j|i)}$ is the matrix with entries the hook Schur functions and where $\wt\cW \= \wt{W}_{\alpha_i,\beta_i}$ is the matrix with the affine coordinates~$W_{\alpha,\beta}$ of the point~$W_L$ ratated by $\wt{W}_{\alpha,\beta} = -\zeta_8^{\alpha + \beta +1} W_{\alpha,\beta}$. Alternatively of the point corresponding to~$\tau^\natural$. Equivalently, 
\be \label{eq:CfromWHalt}
(-1)^{N/2} \Bigl(\prod_{i=1}^n a_i \Bigr)\mathsf C_{g,n}(2,A) \=
\sum_{\ell \geq 1} \frac{(-1)^{\ell-1}}{\ell} \sum_{(\alpha_i,\beta_i)_{i=1}^\ell} \Bigl(\prod_{i=1}^\ell \wt{W}_{\alpha_i,\beta_i}\Bigr) \Bigl\langle \prod_{i=1}^\ell s_{\alpha_{i+1}|\beta_i} \Bigr\rangle_A
\ee
\end{theorem}
\par
We return in Section~\ref{sec:aff2point} to the ambiguity of choosing the affine coordinates. In any case, it will be important and useful that they depend on just a $1$-parameter series, see Proposition~\ref{prop:Chiodo2para}, which is essentially the completed volume of a strata with a simple pole and one zero of order~$4g-3$.

\subsection{Reduction to Schur functions of hooks} \label{sec:SchurHook}

The starting point here is the expression~\eqref{eq:regdet} as regularized determinant, working with KP-variables~$\bfT$ still. Abbreviate $X(\bfT) = W \,G(\bfT)\,E^{-1}(\bfT)$ so that we are given with a point~$W$ in the big cell, its affine coordinates $W=(W_{n,m})$ with the same symbol, and the function $\tau_W(\bfT) = \det(1 + X(\bfT))$. The reason for the prominent appearance of hooks is technically the following lemma.
\par
\begin{lemma} \label{le:schur}
  The coefficients of $X(T)$ are linear combinations of Schur functions
\be
X_{i,j}(\bfT) \= \sum_{m \geq 0} (-1)^{m+1} W_{i,m} s_{(j|m})(\bfT)
\ee
involving only Schur functions of hooks~$s_{(j|m})$. Moreover, $X_{i,j}$ has weighted degree $\geq j+1$ if $\deg(T_\ell) \= \ell$.
\end{lemma}
\par
\begin{proof} By definition~\eqref{eq:defEGEinv} we have
  \bes
  G(\bfT)\,E^{-1}(\bfT)_{k,\ell} \= \sum_{j=0}^\ell
  h_{k+1+j}(-\bfT)h_{\ell-j}(\bfT) = (-1)^{k+1}s_{(\ell,k)}(\bfT)\,.
  \ees
Now combine with~\eqref{eq:GiambHook}. For the second claim use that $\deg(s_{(j,m)})=j+m+1$.
\end{proof}
\par
We let
\be \label{eq:SchHookEvl}
\Bigl\langle \prod_{i=1}^\ell s_{h_i} \Bigr\rangle_A \=  \partial_{t_{a_1}}\cdots \partial_{t_{a_n}} \prod_{i=1}^\ell s_{h_i}(\bft)\big|_{\bft = 0}\,.
\ee
Postponing the computation of affine coordinates we can complete:
\par
\begin{proof}[Proof of Theorem~\ref{thm:ChiodoHook}] Substitute Lemma~\ref{le:schur} into the expression~\eqref{eq:regdet} for the $\tau$-function and then substitute $T_{2p+1} = t_{p}/(2p+1)!!$ and the expression follows formally from Theorem~\ref{thm:kdv}. To show that this expression is actually a finite sum, recall that $\log \det(1 + X))$ is a sum of traces of powers of~$X$. Since each~$X_{i,j}$ has weighted degree $\geq j+1$ only a finite number of powers and for each of them only finitely many terms contribute contribute to any fixed polynomial in the $t_i$'s, which $\partial_{t_{a_1}} \cdots \partial_{t_{a_n}}$ picks out. This also justifies the alternative form~\eqref{eq:CfromWHalt} using that Schur functions of hooks only change a sign when the hook is replaced by its conjugate.
\end{proof}

\subsection{Affine coordinates and two-point functions}
\label{sec:aff2point}

There are two approaches to compute affine coordinates $W_{n,m}$ that enter in Theorem~\ref{thm:ChiodoHook}. First we can take the point $W_L$ generated by the eigenvectors $\varphi_r$ of the matrix~$L$. Since $\varphi_0 = 1$ and $\varphi_{r+2} = (z^2+2r+1) \varphi_r$ we already see here that all the coefficients are determined by a single function~$\varphi_1$, whose coefficients we will compute explicitly. The corresponding $\tau$-function $\tau_{W_L}$ is not quite the one advertized in Theorem~\ref{thm:kdv}, but we can use it just as well to the affine coordinates $W_{i,j}^L$ (or rather their $\zeta_8$-rotations that we can use in~\eqref{eq:CfromWHalt}) as long as we pick out only derivatives in the odd~$T_i$'s.
\par
Second, we take the tau-function $\tau_{\mathsf C}$ from Theorem~\ref{thm:kdv}, normalized moreover to have no terms linear in the $t_i$'s. We can the reconstruct the corresponding point $W_{\mathsf C}$ in the Sato Grassmanian using wave functions by the converse statement in Proposition~\ref{prop:bigcell}. We will sketch that all these coefficients are again determined by the same one power series for $\mu = (4g-3,-1)$. The resulting affine coordinates $W_{i,j}^{\mathsf C}$ are different from the above $W_{i,j}^L$, yet~\eqref{eq:CfromWHalt} does hold for them (as it does for any other shift of~$\tau_{\mathsf C}$ by exp of a linear function).
\par
We start with the first approach: Let $[\,\cdot\,]_+$ denote the polynomial part of a Laurent series in $z^{-1}$ and let $[\,f\,]_- = f- [\,f\,]_+$. Define
\[
b(\lambda):=\sum_{g\ge0}(4g-1)!!\,[s^{2g}]\Bigl(\frac s{\operatorname{sh}s}\Bigr)^{1/2}\lambda^{-2g}=1-\frac14\lambda^{-2}+\frac{21}{32}\lambda^{-4}-\frac{671}{128}\lambda^{-6}+\dots, .
\]
and let~$b_g$ its coefficients twisted by a sign $b(\lambda) \= \sum (-1)^g b_g \lambda^{-2g}$ for later convenience.
\par
\begin{prop} \label{prop:WLnormbasis}
The point~$W_L$ is spanned as $W_L=\bQ[z^2]\oplus\bQ[z^2]\,\varphi_1$ with $\varphi_1=z/b(z^2)$. Its normalized basis is
\[
v_{2j}\=z^{2j},\qquad
v_{2j+1}\= z\,\frac{[z^{2j} b(z^2)]_+}{b(z^2)} \qquad(\text{ for $j\geq 0$}).
\]
The generating function of the affine coordinates is 
\be \label{eq:gfaffinecoord}
\cW^L(w,z) \,:\, =\sum_{m,n\ge0} W^L_{m,n}\,w^{-m-1}z^{-n-1}
\=
\frac{z\,\bigl(b(w^2)-b(z^2)\bigr)}{b(z^2)\,(w^2-z^2)}\,.
\ee
These coefficients vanish unless $m$ is odd, $n$ is even and $m+n+1 \equiv 0 \mod 4$.
\end{prop}
\par
\begin{proof}
Using that~$\gamma_r$ (as defined before Proposition~\ref{prop:Leigenbasis}) is the asymptotic expansion of $\Gamma(z+a)/\Gamma(z)$ the first claim on~$\varphi_1$ is best checked by computing that the asymptotic expansion of $\Gamma((z^2+1)/4)/\Gamma((z^2+3)/4)$ is $2b(z^2)/z$.
\par
It is clear from $\varphi_{r+2} = (z^2+2r+1) \varphi_r$ that $v_{2j}$ is part of the normalized basis. Since the numerator in $v_{2j+1}$ is an even polynomial, $v_{2j+1} \in W_L$. Since
\bes
v_{2j+1} \= z^{2j+1} - \frac{[z^{2j+1} b(z^2)]_-}{b(z^2)}
\quad \in  z^{2j+1} + \cH_-
\ees
these functions belong to the normalized basis, too.
\par
For the generating series, observe the affine coordinates of $v_{2j}$ are zero. For the rest we sum up
\bes
\sum_{j\ge 0} [z^{2j} b(z^2)]_+ w^{-2j-2}
\= \sum_k(-1)^k b_k w^{-4k} \sum_{i\ge0} z^{2i} w^{-2i-2}
\=\frac{b(w^2)}{w^2-z^2} \quad \text{on $|z| < |w|$}.
\ees
Hence, since $\sum_j z^{2j+1} w^{-2j-2} = z /(w^2-z^2)$ in this region, we get
\[
\sum_{j\ge0}\bigl(v_{2j+1}-z^{2j+1}\bigr) w^{-2j-2}
\=\frac{z\,(b(w^2)-b(z^2))}{b(z^2)(w^2-z^2)} .
\]
as claimed.
\end{proof}
\par
We already have implicitly encountered the coefficients of the key Laurent series. 
\par
\begin{prop} \label{prop:Chiodo2para}
For the special case of one simple pole and one zero of high order
the top Chiodo coefficient is
\be \label{eq:Chiodo2entries}
\mathsf C_{g,2}(2, (4g-1, 1)) \= (-1)^g (4g-3)!! [z^{2g}]\sqrt{\frac{z}{\sin z}}
\,=\, \frac{(-1)^g}{4g-1} b_g
\ee
\end{prop}
\par
\begin{proof} We only have to observe that the all-but-one-zero chamber formula, initially for $a_2 <0$ remains valid throughout $a_2<k$. Then the proposition follows from specializing~\eqref{eq:negative} (and substituing $z \mapsto \mathrm{i}z$ into~$\cS(z)$.
\par
Suppose there was a wall separating these regions, given by some cut. Positivity of $k$ also rules out cuts where a shore has no markings. Consider the shore of the cut containing the marking~$2$ but not~$1$. If $(h,\{2\},q)$ denote its cut parameters, then its wall equation is
\bes
a_2\=k(2h-1+q).
\ees
Stability requires $2h-1+q>0$, which implies $a_2\geq k$ as $k=2$ is positive here.
\end{proof}
\par
We provide a sketch of proof for the second approach, using $\tau_{\mathsf C}$ to illustrate how to derive the affine coordinates using the differential equations in the KP-hierarchy, the bilinear identity for wave functions, and a one parameter series as input Theorem~\ref{thm:kdv}, essentially the same as in Proposition~\ref{prop:Chiodo2para}.
\par
\begin{prop}
Let $\tau_{\mathsf C}$ be the normalized $\tau$-function from Theorem~\ref{eq:CviaMatrixPower} and $\tau_{\mathsf C}^{\KP}(\bfT) = \tau_{\mathsf C}(\bft)_{t_p = (2p+1)!!T_p}$ be its expansion in KP times. Let $\psi,\psi^*$ be the corresponding wave function, its dual. Then:
\begin{enumerate}
\item The first two normalized basis vectors are $v_0(z)=\psi(0,z)=\tau^{\mathrm{KP}}(-[z^{-1}])$ and $v_1(z)=\partial_{T_1}\psi(0,z)$.
\item The first basis vector can be extracted from the~$\tau$-function by
\bas
v_0(z)^2 &\=1+\sum_{\ell \ge1}\frac{\partial^2\log\tau^{\mathrm{KP}}}{\partial T_1\,\partial T_\ell}\bigg|_{\bfT=0}z^{-\ell-1} \\
&\=1+\sum_{g \ge1} \mathsf (4g-1)(-1)^g C_{g,2}(2,(1,4g-1))\,z^{-4j} \= b(iz^2).
\eas
\item The point in the Sato Grassmanian corresponding to $\tau_{\mathsf C}$ is
\be \label{eq:W_C_from_b}
W_{\mathsf C} \= \bigl\langle z^{2i} b(z),\ z^{2i+1}/b(iz),\,\,  i\ge0
\bigr\rangle, \qquad \wh{b}(z) := b(iz^2)^{1/2}.
\ee
\end{enumerate}
In particular the affine coordinates of $W_{\mathsf C}$ are encoded in the series
\ba \label{eq:affinekernel}
\cW^{\mathsf C}(w,z) &\,:=\, \frac{z\,\wh{b}(w)/\wh{b}(z)-w\,\wh{b}(z)/\wh{b}(w)}{z^2-w^2} - \frac1{z+w}\\
&\=\sum_{m,n \geq 0} W_{m,n}^{\mathsf C}\,w^{-m-1}z^{-n-1}.
\ea
\end{prop}
\par
\begin{proof} The first statement follows since $\psi(0,z) \in W$ and since we normalized $\tau_{\mathsf C}$ to not have linear terms, and the claim about $v_1$ follows since this derivative is in~$W_{\mathsf C}$ by the converse in Proposition~\ref{prop:bigcell}.
\par
For the first equality in the second statement differentiate~\eqref{eq:ResPsiPsi} in~$T_\ell$ and set $\bfT' = \bfT$. Coefficient comparison with $\psi(\bfT,z) = e^{\xi(\bfT,z)} (1 - \partial_{T_1} \!\log \tau_{\mathsf C}\, \, z^{-1} + \cdots)$ implies
\bes 
\psi(\bfT,z)\,\psi^*(\bfT,z) \= 1+\sum_{\ell\ge1}\frac{\partial^2\log\tau_{\mathsf C}(\bfT)}{\partial T_1\,\partial T_\ell}\,z^{-\ell-1} .
\ees
Now use that $\Psi^*(\bfT,z) = \Psi(\bfT,-z)$ since  $\tau_{\mathsf C}$ only depends on the odd variables, set $\bfT=0$ and insert~$(1)$. For the second equality there, apply~\eqref{eq:kdvcoef} in Theorem~\ref{thm:kdv}.\footnote{fix prefactors! Also for $\wh{b}$, some~$i$ or $-1$ certainly missing somewhere.}
\par
For the third claim we first need to show that $v_0 v_1 = \wh{b}$. From the first claim we know that $\psi_x \psi^* = z + O(z^{-1})$ that this function restricts to $v_0v_1$ at~$\bfT = 0$. Abbreviate the brackets in the definition of wave functions as $\psi = e^\xi w$ and $\psi^* = e^{-\xi} w^*$. Now differentiate~\eqref{eq:ResPsiPsi} now in~$T_\ell$ and $T_1$ and set then $\bfT' = \bfT$. This gives
\bes
[z^{-1}]\Bigl( z^\ell\,\psi_x\psi^*+\bigl(z\,\partial_{T_\ell}w+\partial_{T_\ell}w_x\bigr)w^* \Bigr) \= 0 \qquad (\ell \geq 1).
\ees
The second term in brackets involves $T_\ell$-derivatives, so it vanishes for our $\tau$-function for even~$\ell$. The funtion $\psi_x\psi^*$ is odd in~$\bfT$, so its $[z^{-1-\ell}]$-coefficient vanishes at $\bfT$ for~$\ell$ odd. Together this implies $(\psi_x \psi^*)_{\bfT = 0} = z$ as claimed.
\par
Now since $W_{\mathsf C}$ is $2$-reduced, $z^2W_{\mathsf C} \subset W_{\mathsf C}$, so the right hand side of~\eqref{eq:W_C_from_b} is contained in the left. But since the right hand side spans a point in the big cell, they must be equal.
\par
To compute the affine coordinates we need to change the given generators of $W^{\mathsf C}$ to a normalized basis and compute the generating series by expanding geometries in appropriate sectors, similar to the proof of Proposition~\ref{prop:WLnormbasis}.
\end{proof}
\par
We skip the remaining details since we will not use this result in the sequel.



\section{Back to Masur-Veech volumes}
\label{sec:MVvol}

Our goal is to state and prove here large genus limit conjectures for Masur-Veech volumes and in particular the REL-zero version of the main conjecture in \cite{ADGZZconj} conditional on large genus asymptotics of completed volumes that will be provided in the subsequent Section~\ref{sec:asymptotics}. That is, our main concern here is to estimate the contributions of the 'sunflower' and 'special star-shaped' graphs from \cite{MPcomplete, DGY} and their prefactors. Recall that~$N$ denotes the dimension of the stratum. Let~$A$ throughout be a tuple with odd entries and~$n$ even. In the normalization of volumes and completed volumes from~\eqref{eq:volADGZZnorm} below we aim for the following result:
\par
\begin{theorem} \label{thm:backtoMV}
Suppose first that there exists $c_p$ such that for $p \leq c_p \sqrt[3]{N}$ poles the renormalized complete volumes $\ol{\mathfrak{vol}}(A)$ tend to one uniformly in~$A$ with error rate~$O(N^{-2/3})$. Suppose second that there is a constant~$c_2$ such that for any stratum with $p \leq c_2 \sqrt{N}$ poles the renormalized complete volumes are uniformly bounded by~$c_2$. Suppose third that
\be
\ol{\mathfrak{vol}}(A) \leq c_3 \Lambda(p,N), \qquad \Lambda(p,N) := \max(1,p/c_p\sqrt{N})^p\,.
\ee
\par
Then there exists a constant~$C_{\MV}$ such that renormalized Masur-Veech volumes tend to one with error rate
\be
|{\mathfrak{vol}}(A) -1 | \leq C_{\MV} \cdot N^{-2/3}
\ee
uniformly over all REL zero strata of dimension~$N$ with at most $p \leq c_p \sqrt[3]{N}$ simple poles.
\end{theorem}
\par
\cite{ADGZZconj} propose a weaker form with at most $\log(g)$ poles and just with a right hand side tending to zero. We do not claim that Theorem~\ref{thm:backtoMV} is optimal. For example,  the methods here and in Section~\ref{sec:asymptotics} also give that for any fixed even number~$n$
\be
{\mathfrak{vol}}(A) \= 1 - \frac{\pi^2}{48g} + O(g^{-2})
\ee
as $g \to \infty$ uniformly over all strata with~$n$ zeros. More generally, the error term $N^{-2/3}$ can probably be pushed to $N^{-1}$ for many more sequences of strata with growing~$N$. We leave details to the reader.

\subsection{Volume normalization and graph recursion}

We summarize here the usual normalization for volumes and their conversions using interchangeably the type $\mu=(m_1,\ldots,m_n)$ and the log type $A=(a_1,\ldots,a_n)$ with $a_i = m_i + k$. Unless stated otherwise we work here with quadratic differentials $k=2$ and a REL zero type, i.e. all $m_i$ and all $a_i$ are odd. Small letters $\vol(\mu)$ indicate the intersection theoretic volume, capital letters indicate the Masur-Veech volume normalized as in e.g.\ \cite{Goujardexplicit, RZmanysimple}. Fraktur letters indicate the normalization for large genus volumes as in \cite{ADGZZconj}. The (\cite{DGY} or equivalently \cite{MPcomplete}-) completed volumes are indicated with an overline. For abelian differentials we only need the minimal strata and write $v({2g-1})$ for those. These quantities are related as follows. Masur-Veech and intersection volumes are related by
\bas
 \Vol(A) & \= & \frac{2^{-n+3} (2\pi i)^{2g-2+n}}{(2g-3+n)!} \vol(A) \quad \text{for $k=2$ and all $a_i$ odd}\,.
\eas
The normalization in \cite{ADGZZconj} is
\be \label{eq:volADGZZnorm}
\mathfrak{vol}(A) := \frac{\pi}{4} \prod_{i=1}\frac{a_i}{2^{a_i}} \Vol(A) 
\ee
and we define the completed version $\ol{\mathfrak{vol}}(A)$ by the same formula from $\ol{\Vol}(A)$.
\par
The abelian Masur-Veech volumes (e.g.\ in \cite{SauvagetLarge}) have a large genus asymptotic expansion in inverse integral powers of $g$
\bes
\mathfrak{v}(2g-1) \,:=\, (2g-1)\Vol(\bP\omoduli[g,1](2g-2)) \,\sim\, 4\Bigl( 1 - \frac{\pi^2}{3g} + \cdots \Bigr), \quad \mathfrak{v}(1) = \pi^2/3\,. 
\ees
In particular there is a constant $B_\ab$ such that $0 \leq \mathfrak{v}(2g-1) \leq B_\ab$.
\par
\medskip
\paragraph{\textbf{Sunflower contribution}} Suppose $n \geq 4$. Then the difference between Masur-Veech and completed volumes is just given by 'sunflower graphs', with one 'sun' that is a stratum of quadratic differentials with the same number~$n$ of markings and several 'petals'. Each petal in turn carries minimal abelian strata of various genera $\bfg^{(i)} = (g_1^{(i)}\ldots,g_{r_i}^{(i)})$. We write $\bfg = (\bfg^{(1)},\ldots,\bfg^{(n)})$ for the doubly indexed set of all petal genera.  We denote the sum of genera by capital letters, i.e.
\bes
G^{(i)} \,:=\, |\bfg^{(i)}| \;:=\, \sum_{j=1}^{r_i} g_j^{(i)}, \qquad (i=1,\ldots,n), \qquad G \,:=\, |\bfg| \,\=\, \sum_{i=1}^n G^{(i)}\,.
\ees
For the recursion we introduce the \emph{petal weight}
\bes
\mathfrak{p}(A,\bfg) \= \frac{(N-1-2G)!}{4^G\, (N-1)!} \prod_{i=1}^n \Bigl(\frac{D(a_i,r_i)}{4^{r_i} |\Aut(\bfg^{(i)})|} \prod_{j=1}^{r_i} (2g_j^{(i)}-1)! \mathfrak{v}(2g_j^{(i)}-1)
\Bigr)
\ees
where $D(a,r) = \prod_{j=0}^{r-1} (a-2j)$ is a ratio of double factorials.
\par
\medskip
\paragraph{\textbf{Star-shaped contribution}} In the case $n=2$ the difference of the two volumes has besides the sunflowers also a contribution of special star-shaped graphs. For these use any partition $\bfg = (g_1,\ldots,g_r) \vdash g$ of the genus in, say,~$r$ genera (of top level abelian vertices) and define the bottom level volume to be 
\be
 v^\bot_{a_1,a_2}(\bfg) \= \frac{1}{a_1a_2} \sum_{\substack{I\subseteq\{1,\ldots,r\}\\c_I :=a_1-4\sum_{j\in I}g_j>0}}
 c_I D(a_1,|I|)D(a_2,r-|I|).
 \ee
Adapted to the Fraktur volumes we define the \emph{special star shaped contribution} to be
\be
\mathfrak{s}(A) \= \frac{\pi a_1a_2}{2^{2g+1}(2g-1)!}
 \sum_{\bfg \vdash g}
 \frac{v^\bot_{a_1,a_2}(\bfg)}{4^r\Aut(\bfg)}
 \prod_{j=1}^r(2g_j-1)!\mathfrak{v}(2g_j-1).
\ee

\par
With these additional contributions the difference is given by the recursion (\cite{DGY,MPcomplete})
\be \label{eq:Qvol3}
\ol{\mathfrak{vol}}(A) -  {\mathfrak{vol}}(A) \= \sum \mathfrak{p}(A,\bfg)\, {\mathfrak{vol}}(A') + \delta_{n,2} \mathfrak{s}(A), \qquad A' = A-4(G_1,\ldots,G_n) 
\ee
where the sum is over all non-empty petal data~$\bfg$ such that $a_i - 4G_i \geq 1$ and $g-G \geq 0$. We will repeatedly use that each term of the right hand side is non-negative, in particular $\ol{\mathfrak{vol}}(A) \geq  {\mathfrak{vol}}(A)$.
\par

\subsection{Bounding special stars}

Bounding the special star shaped contribution is non-recursive and thus straightforward:
\par
\begin{lemma} \label{le:sstarestimate}
  There is a constant $c_\star>1$ such that the special star-shaped contribution is $\mathfrak{s}(a_1,a_2) \in O(\exp(-c_\star g))$ uniformly for all $a_1+a_2 = 4g$.
\end{lemma}
\par
\begin{proof} We estimate the double factorials coarsely by $a^r$ and get  $a_1a_2 v^\bot_{a_1,a_2}(\bfg) \leq 2^{3r+2} g^{r+1}$ if $\bfg$ is an $r$-tuple. Using instead of partitions now compositions of~$g$ in $r$ parts (at the expense of a factor $1/r!$) and estimating all of them with the abelian volume bound $B_{\ab}$ we get
\bes
 |\mathfrak{s}(a_1,a_2)|\leq \pi g\,2^{-2g+1}  \sum_{r=1}^g\frac{(2gB_\ab)^r}{r!}
\binom{g-1}{r-1}\frac{(2g-r)!}{(2g-1)!}
\leq \pi g\,2^{-2g+1} 
 \sum_{r\geq1}\frac{(2gB_\ab)^r}{r!(r-1)!}.
\ees
The exponential term in front dominates the subexponential growth of the sum.
\end{proof}

\subsection{Bounding petal weights}

The idea is to use different estimates for the petal weights depending on the structure of the genus partition~$\bfg$. Let
\bes
\np(A,\bfg) = \#\{i: G_i \geq 1, a_i-4G_i = 1\}
\ees
be the number of new simple poles at the sun vertex of the sunflower. We repeatedly use that for our asymptotic estimates we can assume the dimension~$N \gg 0 $ to be bigger than some constants like $B_\ab$ and those in the hypothesis of the theorem without restating this hypothesis.
\par
\begin{prop} \label{prop:petalest} For any~$A$ of given dimension~$N$ 
the total contribution of petal weights of small total genus is 
\bes
p_{\mathrm{small}} \,:=\, \sum_{\bfg\,:\, G \leq N/4 } p(A,\bfg) \,\in\, O(N^{-1})
\ees
\par
For any~$A$ of given dimension~$N$  the total contribution of petal weights of small dimension and at least $s$ new simple poles is
\bes
p_{\mathrm{many}} \,:=\, \sum_{\bfg\,:\, G \leq N/4, \, \np(A,\bfg) \geq s} p(A,\bfg) \,\leq\, \Bigl(\frac{6B_\ab}{sN}\Bigr)^s
\ees
\end{prop}
\par
\begin{proof} For $G \leq N/4$ the dimension prefactors can be estimated as
\bes
\frac{(N-1-2G)!}{(N-1)!4^{G}} \,\leq\, N^{-2G} \= \prod_{i,j} N^{-2g_j^{(i)}}.
\ees
With the abelian volume upper bound and estimating double factorials as a power we get
\be \label{eq:psamllest}
p(A,\bfg) \,\leq\, \prod_i\frac{(a_iB_\ab/4)^{r_i}}{\mathrm{Aut}(\bfg_i)}\prod_{i,j}q(g_j^{(i)}), \qquad  \text{where $q(x) \= \frac{(2x-1)!}{N^{2x}}$.}
\ee
Now we take the sum over all~$\bfg$ with $G \leq N/4$. For an upper bound we may enlarge the range of summation and only require that each petal genus $g_j^{(i)}$ is at most $N/4$. View this as the sum over all compositions of~$G$ of length~$r=\sum_i r_i$, which takes care of the automorphism factors, but we need to compensate by $1/r!$ to compare with the original unordered definition. Using the above estimate that factors over~$i$, this sum factors, too, and we get 
\bes 
p_{\mathrm{small}} \, \leq \, \prod_{i=1}^n \sum_{r \geq 0} \frac{(Q a_i B_\ab /4)^r}{r!}, \quad \text{where $Q = Q(N) = \sum_{x=1}^{N/4} q(x)$.}
\ees
We use the bound on~$x$ in~$Q$ to estimate $q(x+1)/q(x) < 1/4$ and get the geometric series bound $Q \leq 4/(3N^2)$. Each factor on the right hand side is an exponential $\exp(Q a_i B_\ab /4)$.  Multiplying these and using $\sum a_i = 2N$
we get $p_{\mathrm{small}} \leq \exp(2B_\ab/(3N)) -1$. Using $e^x -1 \leq ex$ for $0 \leq x \leq 1$ we get $p_{\mathrm{small}} \leq ea_i B_\ab/(3N)$ for $N$ large enough. and this implies the first claim.
\par
For the second claim we redo the above estimate with each petal weight replaced by $y^{\np(A,\bfg)}$ for some~$y>1$ to be fixed. Then we have to insert in~\eqref{eq:psamllest} a factor $y^{\chi(\bfg_i)}$ where $\chi(\bfg_i) = 1$ precisely if $G_i = (a_i -1)/4$, i.e.\ if this petal creates a simple pole. We simply estimate the characteristic function by one, so the factor~$y$ appears in every term, hence in the exponent of the final estimate. But now the some runs only over $\np(A,\bfg) \geq s$, so we may take out a factor $y^{-s}$ in the whole sum and get
\be
p_{\mathrm{many}} \,\leq \, y^{-s} \exp(y 2eB_\ab/3N) \,.
\ee
We now tune to $y = 3sN/(2eB_\ab)$, which is greater than one for $N\gg 0$ and get the desired estimate.
\end{proof}
\par
\begin{prop} \label{prop:petallarge} 
Suppose that $\cG > N/4$ is 'large'. For any~$A$ of given dimension~$N$  the total contribution of petal weights with total genus~$\cG$ and total number $r(\bfg) = \sum r_i$ of petals equal to $\cR$ is
\bes
\sum_{\bfg\,:\, G(\bfg)= \cG, r(\bfg) =\cR} p(A,\bfg) \,\leq\,
\frac{4^{-\cG}}{\cG} \frac{(NB_\ab/2)^{\cR}}{\cR! (\cR-1)!} 
\ees
\end{prop}
\begin{proof} Use $\prod_{i,j}(2g_{j}^{(i)}-1)! \le(2G-r)!$ to bound the dimension factorials and these terms in the petal weight coarsely by
\bes
\frac{(N-1-2\cG)!\,(2\cG-r)!}{(N-1)!} \=\frac{(2\cG-r)!}{(2G)!}\binom{N-1}{2\cG}^{-1}\le\frac{(2\cG-r)!}{(2\cG)!} \,\le\, \cG^{-r}.
\ees
Together with the abelian volume bound and estimating double factorials by powers we get
\bes
p(A,\bfg) \,\leq \, 4^{-\cG}\cG^{-r}B_\ab^r\prod_{i:\,r_i>0}\frac{(a_i/4)^{r_i}}{\Aut(\bfg_i)}.
\ees
In the total summation over all contributions, sum over all ordered tuples of $g_j^{(i)}$, replacing the automorphism factor by $1/r_i!$. Then, for any fixed tuple of~$r_i$ with total sum~$\cR$ list the tuple of genera in order. At the expense of a factor $1/\cR!$ we thus need to count compositions (instead of partitions) of~$\cG$ into $\cR$ parts, and there are  $\binom{\cG-1}{\cR-1}\le \cG^{\cR-1}/(\cR-1)!$ of them. Combining the multinomial and using $\sum a_i = 2N$ we find
\bes
\sum_{(r_i):\,\sum_ir_i= \cR}\ \prod_i\frac{(a_iB_\ab/4)^{r_i}}{r_i!}=\frac1{\cR!}\Bigl(\sum_i\frac{a_iB_\ab}4\Bigr)^\cR \=\frac{(NB_\ab/2)^\cR}{\cR!}.
\ees
Collecting the prefactors gives the claim.
\end{proof}

\subsection{Proof of Theorem~\ref{thm:backtoMV}}

Contribution of special stars is exponentially small by Lemma~\ref{le:sstarestimate}. Now consider the contribution of sunflowers for  $\bfg = (\bfg^{(1)},\ldots,\bfg^{(n)})$.
\par
\medskip
\paragraph{\textbf{Case small petal genus $G \leq N/4$ and few new poles $\np(A,\bfg) < c_p\sqrt{N}/4$}} By the first estimate in Proposition~\ref{prop:petalest} and the second hypothesis this total contribution is bounded by $O(1/N)$. Here we used that dimension of the sun stratum is $N' = N - 2G \geq N/2$, so the number of poles is at most of order $\sqrt{N'}$ as needed to apply this hypothesis.
\par
\medskip
\paragraph{\textbf{Case small petal genus $G \leq N/4$ and many new poles $\np(A,\bfg) \geq c_p\sqrt{N}/4$}} Since our goal is to control $p \leq c_p \sqrt[3]{N}$ poles, we can assume that the total number of simple poles on the sun vertex  is $\leq 2 \np(A,\bfg)$ and obviously $\np(A,\bfg) \leq 2N$. Now combine the second claim in Proposition~\ref{prop:petalest} with the third hypothesis to get that this contribution is bounded by
\bes
\sum_{s \geq c_p\sqrt{N}/4} \Lambda(s,N) \Bigl(\frac{6B_\ab}{sN}\Bigr)^s
\leq 2C_3 \sum_{s \geq 2}  \Bigl(\frac{2s}{c_p\sqrt{N}}\Bigr)^{2s} \Bigl(\frac{6B_\ab}{sN}\Bigr)^s \leq  \sum_{s \geq 2}  2C_3 \Bigl(\frac{C}{N}\Bigr)^s
\ees
for some constant~$C$, which is $O(N^{-2})$ thanks to the missing initial terms of a convergent geometric series.
\par
\medskip
\paragraph{\textbf{Case large petal genus $G > N/4$}} Here we combine Proposition~\ref{prop:petallarge}  with the third hypothesis and use that the number of simple poles $p_{\sun}$  at the sun (for petal genera~$\bfg$) is bounded both by $p_{\sun} \leq p + r(\bfg)$ and $p_{\sun} \leq N':= N-2G$ so that we can use the estimate $p_{\sun}/\sqrt{N'} \leq 2\sqrt{N}$ for the base term in $\Lambda(p_{\sun},N') \leq (2\sqrt{N}/c_p)^{p+r(\bfg)}$. The total petal contribution is thus bounded by a constant times
\bes
\Bigr(\frac{2\sqrt{N}}{c_p}\Bigl)^{p+r(\bfg)}
\sum_{\cG > N/4} 
\sum_{\cR \geq 1} 
\frac{4^{-\cG}}{\cG} \frac{(\sqrt{N} NB_\ab/c_p)^{\cR}}{\cR! (\cR-1)!}
\ees
Since  $\sum_rx^r/(r!(r-1)!)\le xe^{2\sqrt x}$, applied here to $x~N^{3/2}$ gives a growth in order of~$\exp(N^{3/4})$, dominated (together with the $\sqrt{N}^{\sqrt{N}}$ from the prefactors) by the $\exp(-\log(2) \tfrac{N}{2})$ from the missing initial terms of the geometric series in~$\cG$.
\par
Since all these terms are in the order of at most $O(1/N)$ (and even $O(1/N^2)$ except for the first case) this concludes the proof of the theorem.



\section{Large genus asymptotics of completed volumes}
\label{sec:asymptotics}

The following three theorems match the three hypothesis of Theorem~\ref{thm:backtoMV}. In all these statements we tacitly assume~$N = (\sum a_i)/2$ to be bigger than a finite constant, as implicitly required in various steps of the proof. We start with the coarse bound.
\par
\begin{theorem} \label{thm:coarsebdsqrtpoles}
The exists a constant $c_p$ such that for all~$A$ with entries odd and $\geq 1$ and~$n$ even with a square-root bound $p \leq c_p \sqrt{N}$  on the number of simple poles the renormalized completed volume is universally bounded.
\be
\ol{\mathfrak{vol}}(A) \,\leq\, c_2 \qquad \text{for some constant $c_2$.}
\ee
\end{theorem}
\par
We restrict to these~$A$ throughout this section. Second, we prove the fine bound for completed volumes.
\par
\begin{theorem} \label{thm:finewith23error}
For every constant $c_p$ there is a constant~$c_1$ such that for any stratum of sufficiently large dimension and for any number of poles~$p$ with the condition $p \leq c_p N^{1/3}$ the renormalized completed volumes tends to one with rate
  \be
|\ol{\mathfrak{vol}}(A) -1 | \,\leq\, c_1 \cdot N^{-2/3} \,.
\ee
\end{theorem}
\par
Third, for large number of simple poles the rescaled volume will not limit to one. Instead, we use the following bound:
\par
\begin{theorem} \label{thm:poledepbound}
There is a constant~$c_3$ such that for any stratum and for any number of poles~$p$ the pole-dependent upper bound
  \be
\ol{\mathfrak{vol}}(A) \,\leq\, c_3 \Lambda(p,N), \qquad \Lambda(p,N) := \max(1,p/c_p\sqrt{N})^p\,.
\ee
holds for the rescaled completed volumes.
\end{theorem}
\par
We start with a brief overview why these estimates a possible now, starting with
the formula in Theorem~\ref{thm:ChiodoHook} involving affine coordinates and hook Schur functions as opposed to the many formulas earlier on. After absorbing
the decomposition~\eqref{eq:NewAffine} the reader may first glance over Lemma~\ref{lem:reductionprime}. Together with the rapid growth of the $b_j$'s from~\eqref{eq:bjgrowth} this lemma confirms our first numerical simulations of~\eqref{eq:CfromWHalt}, isolating a clear dominant term that allows one to ignore the alternating signs. That lemma shows that it suffices to bound the hook contributions in total absolute value~\eqref{eq:totalHook}, still the most challenging part. We motivate the strategy using an iterated application of Cauchy's formula after that lemma.
\par
Throughout this section, $C$'s and $c$'s with decoration are universal constants, independent of $g,n,A$, using~$C$ with physicist's rigour to be modified along the proof. 

\subsection{Bounding affine coordinates}
\label{sec:boundingaffine}

We start with the formula in Theorem~\ref{thm:ChiodoHook} and we abbreviate the
right hand side of~\eqref{eq:CfromWHalt}, the top Chiodo coefficient up to normalizing factors, as \emph{normalized (top Chiodo) coefficient} 
\ba \label{eq:NewAffine}
\wt{\mathsf C}_n(A) &\=
\sum_{\ell \geq 0} \frac{(-1)^{\ell-1}}{\ell} \sum_{(\alpha_i,\beta_i)_{i=1}^\ell} \Bigl(\prod_{i=1}^\ell \wt{W}^L_{\alpha_i,\beta_i}\Bigr) \Bigl\langle \prod_{i=1}^\ell s_{\alpha_{i+1}|\beta_i} \Bigr\rangle_A \\
&\,=:\, \sum_{\ell \geq 0} \frac{(-1)^{\ell-1}}{\ell} \wt{\mathsf C}_n^{[\ell]}(A)
\quad \,=:\, \sum_{\ell \geq 0} \frac{(-1)^{\ell-1}}{\ell} \sum_{d \geq 0}  \wt{\mathsf C}^{[d,\ell]}_n(A)
\ea
where $\wt{\mathsf C}_n^{[d,\ell]}(A)$ is the \emph{degree~$d$} contribution to the \emph{length~ $\ell$} summand $\wt{\mathsf C}_n^{[\ell]}(A)$ defined as follows. Recall from~\eqref{eq:gfaffinecoord} that $W^L_{\alpha_i,\beta_i}$ is defined as a polynomial expression in the $b_j$'s. Define $W_{\alpha_i,\beta_i}^{L,[d]}$ to be the degree~$d$ summand where all the $b_j$'s are given degree one and let $\wt{\mathsf C}_n^{[d,\ell]}(A)$ be the sum with $W^L_{\alpha_i,\beta_i}$ replaced by $W_{\alpha_i,\beta_i}^{L,[d]}$.
\par
We gather here some estimates related to the affine coordinates. These will be needed in Section~\ref{sec:auxhook}. For any sequence $x=(x_j)_{j\ge1}$ define the \emph{degree-$t$-term in the $r$-fold convolution} to be
\bes
(x^{\star r})_t \,:= \, \sum_{j_1+\dots+j_r=t} x_{j_1}\cdots x_{j_r}.
\ees
For our governing sequence of $b_j$'s we define  $\mathfrak b_t:=\sum_{s\ge1}2(s+1)(b^{\star s})_t$ to be the weighted sum of degree-$t$ terms in the convolutions.
\par
The rapid growth of the coefficients of~$b_j$ is the reason for most of the flexibility we have in the subsequent estimates.
\par
\begin{lemma} \label{le:scalarfactor}
The sequence $b_j$ grows like
\be \label{eq:bjgrowth}
b_j \= \Bigl(\frac{2}{\pi}\Bigr)^{2j+1} (2j-1)! \bigl((1+O(j^{-2})\bigr)
\ee
and we let $C_b^\pm$ be upper and lower bounds for the ratio.
\par
The convolution average is universally bounded compared to the coefficient, i.e.
\bes
\mathfrak b_j \,\leq\, C_{\conv} b_j\,.
\ees
\par A product of $\ell$ coefficients~$\bft = (t_1,\ldots,t_\ell)$ with $\sum_i t_i = N/2$ compares to the $N/2$-th coefficient as
\bes
\frac{\prod_{i=1}^\ell b_{t_i}}{b_{N/2}}\,\leq\,\frac{(eC_b^+)^\ell}{C_b^-}\,\sqrt{N}\,\prod_{i=1}^\ell t_i^{-1/2}\Bigl(\frac{2t_i}N\Bigr)^{2t_i}.
\ees
We call the left hand side the \emph{scalar factor} for~$\bft$.
\end{lemma}
\par
\begin{proof} The transfer theorem of singularity analysis \cite[Theorem.~VI.4]{FS09} near the singularity $z = \pi$ implies
\bes
[z^{2j}]\sqrt{z/\sin z} \= \frac{2\pi^{-2j}}{\sqrt{2\pi j}}\Bigl(1+\frac1{16j}+O(j^{-2})\Bigr).
\ees
Combined with the Stirling approximation of the double factorial, this gives the first claim.
\par
For the second claim we show that there is a~$C$ with
\be \label{eq:bstarrest}
(b^{*r})_m \,\le\, C^rm^{-2r+2}b_m\,.
\ee
Indeed, by the first claim it suffices to prove the statement for the sequence $f_j = (2j-1)!$. Since this sequence is log-convex we find
\bes
\sum_{j_1+\dots+j_s=m}\ \prod_{i=1}^s(2j_i-1)!=\sum_{i_1+\dots+i_s=m-s}\ \prod_{l=1}^s(2{i_l}+1)! \,\le \, 4^{s-1}(2m-2s+1)!,
\ees
and so one  has to check that   $(2m-1)!/(2m-2r+1)! \geq c^rm^{2r-2}$ for some $c$ uniformly (e.g. $c=1/2e$ works).
\par
With this observation we can now estimate 
\bes
\frac{\mathfrak b_j}{b_j} \,\le\, 2C\sum_{s\ge1}(s+1)\Bigl(\frac C{j^2}\Bigr)^{s-1}
\ees
and after taking out the first terms, this is bounded by a geometric series.
\par
For the third claim combine the first claim with Stirling upper and lower bounds $\sqrt{2\pi m}(m/e)^m\le m!\le e\sqrt m(m/e)^m$.
\end{proof}
\par
The following lemma records all the information we need about the affine coordinates in the subsequent estimates.
\par
\begin{lemma} \label{Wcoeffb}
Unless $\alpha$ odd and $\beta$ even and $\alpha + \beta + 1 =4t$ the coefficient
$W_{\alpha,\beta}^{L,[d]}=0$ for any~$d$. In the remaining case $\wt{W}_{\alpha,\beta}^{L,[1]} = b_{t}$ and
\be \label{eq:Wagainstconvolution}
|\wt{W}_{\alpha,\beta}^{L,[d]}| \,\leq\, (b^{\star d})_{t}\,.
\ee
\end{lemma}
\par
\begin{proof} Start with~\eqref{eq:gfaffinecoord} and expand the denominator $b(z^2) =: 1 - (-B(z^2))$ as a geometric series. This implies 
\bes 
W_{\alpha,\beta}^{L,[d]} \= [w^\alpha z^\beta] \, \frac{z\,\bigl(B(z^2)-B(w^2)\bigr)}
{(w^2-z^2)} \, B(z^2)^{d-1}\,. 
\ees
Consider the $b_j$'s as variables and expand the right hand side, picking the $b_{t_1}$-term from the numerator and the terms $b_{t_2}, \ldots, b_{t_d}$ from the $d-1$ remaining terms. This gives
\bes 
W_{\alpha,\beta}^{L,[d]} \= [w^\alpha z^\beta]
\sum_{t_1 + \cdots t_d = t}
(-1)^{d-1}\,b_{t_1}\cdots b_{t_d}\sum_{i=0}^{2t_1-1}w^{-4t_1+2i}\,z^{-(2i+1+4(t-t_1))} .
\ees
The three claims can be read off directly from this expression.
\end{proof}

\subsection{Auxiliary bounds for hook Schur functions}
\label{sec:auxhook}

The following lemma is standard, e.g.\ by specializing \cite[I.3 Example~9]{Macdonald}.
\begin{lemma} \label{le:hookgf}
The \emph{hook generating function} and its restriction to  odd times only are
\ba \label{eq:hgf}
1+(x+y)\sum_{\alpha,\beta\ge0}s_{(\alpha|\beta)}(\bft)\,x^\alpha y^\beta
&\=\exp\Bigl(\sum_{\ell\ge1}t_\ell\bigl(x^\ell-(-y)^\ell\bigr)\Bigr) \\
\sum_{\alpha,\beta}s_{(\alpha|\beta)}(\bft)x^\alpha y^\beta|_{t_{2i} = 0}
&\=\bigl(\exp(\sum_{\ell\ \mathrm{odd}}t_\ell(x^\ell+y^\ell))-1\bigr)/(x+y)
\ea
and the latter is a power series in~$x$ and~$y$. If all entries $a_i$ of $A$ are odd and $\alpha+\beta+1= \sum a_i$, then
\be \label{eq:hookchar}
\chi^{(\alpha|\beta)}(A) \=[y^\beta]\,H_A(y), \quad \text{where} \quad H_A(y) \,:=\,
\frac{\prod_{i=1}^n(1+y^{a_i})}{1+y},
\ee
\end{lemma}
\par
\begin{proof} For the second statement recall that 
$\chi^\lambda(A) \= \partial_{t_{a_1}}\cdots\partial_{t_{a_n}}s_\lambda(\bft)\big|_{\bft=0}$, which one gets by differentiating the Frobenius formula. Applying this to~\eqref{eq:hgf} and setting~$x=1$ (which we can since the exponent is determined by the total degree) gives the claim.
\end{proof}
\par
For a coarse estimate of the normalized coefficient we use the \emph{total hook masses} defined for $\ell \ge2$ and $\bft =(t_1,\dots,t_\ell)\in\Z_{\ge1}^\ell$ by
\be \label{eq:totalHook}
\mathfrak H_A(\bft)\,:=\, \sum_{\substack{(\alpha_i,\beta_i)_{i=1}^\ell\\ \alpha_i+\beta_i+1=4t_i}}\Bigl|\Bigl\langle\prod_{i=1}^\ell s_{(\alpha_{i+1}|\beta_i)}\Bigr\rangle_A \Bigr|,\qquad\alpha_{\ell+1}:=\alpha_1 .
\ee
\par
Our first step towards justifying that $\wt{\mathsf C}^{[1,1]}_n(A)$ is the dominating term is the following lemma. It also indicates how sharply we have to estimate the total hook mass in each case. 
\par
\begin{lemma} \label{lem:reductionprime}
The degree one and length one contribution  is
\bes
\wt{\mathsf C}^{[1,1]}_n(A) \= 2^{n-2}b_{N/2}\,.
\ees
The remaining length one contributions can be estimated by
\bes
\sum_{d\ge2}| \wt{\mathsf C}^{[d,1]}_n(A)|\le C\,N^{-1}\,2^{n-2}b_{N/2}
\ees
for some constant~$C$. The contributions of higher length can be estimated by
\bes
\bigl|\wt{\mathsf C}(A)-\wt{\mathsf C}^{[1,1]}_n(A)-\sum_{d\ge2} \wt{\mathsf C}^{[d,1]}_n(A)\bigr| \,\leq \, \sum_{\ell \ge2} \sum_\bft \mathfrak H_A(\bft) \prod_{i=1}^\ell \mathfrak b_{t_i}
\ees
summing over all~$\bft$ with $\sum t_i = N/2$. 
\end{lemma}
\par
\begin{proof}
The third statement follows from~\eqref{eq:Wagainstconvolution}, taking absolute value in each term in the definition of $\wt{\mathsf C}_n^{[d,\ell]}(A)$ for $\ell \geq 2$ and even dropping $1/\ell < 1$.
\par
For the first two we don't estimate affine coordinates and hooks separately but use the precise form
\bes
\wt{\mathsf C}^{[d,1]}_n(A) \= \sum_{\substack{\alpha+\beta+1=2N\\ \beta\ \mathrm{even}}}
W_{\alpha,\beta}^{L,[d]}\,\chi^{(\alpha|\beta)}(A)\,.
\ees
The claim for $[1,1]$ now follows from~\eqref{eq:hookchar} since the sum over the even coefficients of $H_A(x)$ is $\tfrac12(H_A(1) + H_A(-1)) = 2^{n-2}$ since $H_A(-1) = 0$ for $n \geq 2$. For the other $[d,1]$-terms observe that the factor $(1+x^{a_1})/(1+x)$ of~$H$ has $a_1$ summands equal to~$\pm 1$ while the other factors $\prod_{i>1}(1+x^{a_i})$ have positive coefficients of sum $2^{n-1}$, so the sum over all coefficients~$[x^\beta]$ is bounded by $a_12^{n-1}$. We may assume that $a_1$ is the minimum of the entries of~$A$, in particular $a_1 \leq N/2$. Together with~\eqref{eq:bstarrest} we get
\bes
\sum_{d\ge2}| \wt{\mathsf C}^{[d,1]}_n(A)| \,\leq \,
a_1 2^{n-1} \sum_{d \geq 2} (b^{\star d})_{N/2} \,\leq \, C\cdot a_1 2^{n-1} (2/N)^2 b_{N/2}
\ees
which gives the second claim.
\end{proof}
\par
So the goal is to control the ratio $\sum_\bft \mathfrak H_A(\bft) \prod_{i=1}^\ell \mathfrak b_{t_i} / 2^{n-2}b_{N/2}$ for $\ell \geq 2$. To explain the strategy combine Lemma~\ref{le:hookgf} and the definition~\eqref{eq:SchHookEvl} to get 
\[
\Bigl\langle\prod_{i=1}^\ell s_{(\alpha_{i+1}|\beta_i)}\Bigr\rangle_A \= \Bigl[\prod_{i=1}^\ell x_i^{\alpha_i}y_i^{\beta_i}\Bigr]\Bigl(\sum_{I\subseteq \{1,\ldots,\ell\}} (-1)^{\ell-|I|}\frac{N_I}{D}\Bigr)
\]
with numerator $N_I:=\prod_{j=1}^n\sum_{i\in I}(x_{i+1}^{a_j}+y_i^{a_j})$ and  $D:=\prod_{i=1}^\ell (x_{i+1}+y_i)$ as denominator, using $x_{k+1}=x_1$.
\par
To get a hold on the coefficient extraction in this bulky formula the idea is to use Cauchy's formula by integrating the whole $\sum_I$ against a product of $dx_idy_i/x^{\alpha_{i}+1}y^{\beta_i+1}$ over a product of circles. The advantage is that we can choose the radii of these circles. For the initial expression the value is of course independent of that choice. After expanding each denominator factor as a geometric series and taking coefficient-wise absolute values of the resulting polynomial the expression simplifies quite a bit. Now the value is radius-dependent, but for a clever choice of radii, it is still good enough for an estimate.
\par
Declare one index $i_0 \in \{1,\ldots,\ell\}$ to be \emph{big}, to be specified later. The variables $x_{i_0}, y_{i_0}$ are also big, all the other indices, and corresponding $x_i,y_i$, are \emph{non-big} variables. Nickname the variable pair $x_{i+1},y_i$ in the $i$-th factor of~$D$ to be the \emph{$i$-th hook}. For each non-big variable~$v$ choose an integration radius $\rho_v \in (0,1)$ and put $\rho_{i,\min} := \min(\rho_{x_i},\rho_{y_i})$.
\par
For each~$i$ specify a \emph{numerator variable} $u_i$ and a \emph{denominator variable~$v_i$} with the pair $\{u_i,v_i\}=\{y_i,x_{i+1}\}$ giving the $i$-th hook. If one of the variables is big, let $u_i$ be the non-big one. We then work in the iterated Laurent series ring where we may expand $1/(x_{i+1}+y_i)=\sum_{m\ge0}(-1)^m u_i^m v_i^{-m-1} =: D_i$. The following expression is the basis for tuning the radii.
\par
\begin{prop} \label{prop:radiiforH}
For any choice of radii $\rho_v$ with $\rho_{u_i} \leq \rho_{v_i}$ for $i \neq i_0$ the total hook mass is bounded above by 
\bes
\mathfrak H_A(\bft) \,\leq\, 2^{\ell+n}\, \Bigl(\prod_{i=1}^\ell \mathfrak D_i\Bigr) \Bigl(\prod_{i=1 \atop i \neq i_0 }^\ell 4t_i\,\rho_{i,\min}^{-(4t_i-1)}\Bigr)\,\prod_{j=1}^n\Bigl(1 + \tfrac12 \!\!\!\sum_{v\ \text{non-big}}\rho_v^{a_j}\Bigr).
\ees
where (writing $e_i \in \{i,i+1\}$ for the index of the $i$-th numerator variable $u_i$)
\bes 
\mathfrak D_i:=\begin{cases}\min\{(\rho_{v_i}-\rho_{u_i})^{-1},\,4t_{e_i}/\rho_{v_i}\}&\text{neither of $u_i,v_i$ is big},\\ \min\{(1-\rho_{u_i})^{-1},\,4t_{e_i}\}&\text{if $v_i$ is big}.\end{cases}
\ees
\end{prop}
\par
We nickname the terms on the right hand side (besides $2^{\ell+n}$) as the \emph{denominator factor~$\mathfrak D_i$}, \emph{Cauchy factor~$\mathfrak C_i$}, and \emph{marking factor~$\mathfrak M_j$}.
\par
\begin{proof} For an upper bound replace each $N_I$ by $N_{[\ell]}$ and the summation over all subset~$I$ by the prefactor~$2^\ell$. Consider the resulting polynomial $P = N_{[\ell]} \prod_{i=1}^\ell \wt{D_i}$ where $\wt{D_i} =  \sum_{m\ge0} u_i^m v_i^{-m-1}$ also coarsely replaces coefficients with their absolute value. Since this is a polynomial with non-negative coefficients, we get an upper bound by substituting from now on the big variables equal to one instead of making a coefficient extraction. With this substitution the $N_{[\ell]}$-contribution in Cauchy's formula can be estimated by its absolute values, which is $\prod_{j=1}^n (2 + \sum_{v\ \text{non-big}}\rho_v^{a_j})$. Taking this factor out of the Cauchy integral (and a factor~$2$ out front) we may now focus in the contributions~$\wt{D}_i$.
\par
If the $i$-th hook has no big variable then $\wt{D}_i \leq (\rho_{v_i}-\rho_{u_i})^{-1}$ as a geometric series, or at most $4t_{e_i}/\rho_{v_i}$ since we may have truncated the series at $4t_{e_i}$ knowing that higher terms will never contribute to the desired coefficient extraction.
\par
If the $i$-th hook has a big variable, necessarily $v_i$, we use the same arguments to show that $\sum_{m<4t_{e_i}}\rho_{u_i}^m \leq \min((1-\rho_{u_i})^{-1},4t_{e_i})$.
Taking these factors as $\mathfrak D_i$ also out of the Cauchy integral it remains to integrate the differential form, where each pair of non-big variables gives a 
contribution of the form
\bes
\sum_{\alpha_i+\beta_i=4t_i-1}\rho_{x_i}^{-\alpha_i}\rho_{y_i}^{-\beta_i} 
\,\le \, 4t_i\,\rho_{i,\min}^{-(4t_i-1)}
\ees
Their product is the estimate in the proposition.
\end{proof}

\subsection{Proofs of the main asymptotics results}
\label{sec:proofsasy}

Fix~$\bft$ for now. In view of Lemma~\ref{lem:reductionprime} we want to bound the ratio
\bes
R_\bft \,:= \, \frac{\mathfrak H_A(\bft) \prod_{i=1}^\ell \mathfrak b_{t_i}}{2^{n-2}b_{N/2}}
\ees
so that after summing over all~$\bft$ with $\sum t_i = N/2$ the result remains bounded, or  $O(N^{-2/3})$ under pole bounds. We need to tune the radii $\rho_V$ of Proposition~\ref{prop:radiiforH} to achieve this. This ratio~$R_\bft$ includes the 'scalar factor' of Lemma~\ref{le:scalarfactor}. The factorial gain in its estimate can compensate the growth of the Cauchy factor~$\mathfrak C_i$ if $\rho_{i,\min} \geq \sqrt{2t_i/N}$.
\par
The \emph{big} index~$i_0$ is (say) the (least) index where $t_i$ is maximal among~$\bft$. Obviously $t_{i_0} \geq N/2\ell$. The \emph{small indices~$S$} are those~$i$ where $2t_i/N$ is below a threshold $\theta \in (0,\tfrac18]$, to be fixed later. The remaining indices are \emph{medium}, let this set be~$M$. Their number is globally bounded in terms of~$\theta$, by definition $|M| \leq 1/\theta$. The sum of all terms that have (besides the big index) at least one medium index will be exponentially small in~$N$. It is the terms with only small indices that require fine estimates to pass from ``bounded'' in Theorem~\ref{thm:coarsebdsqrtpoles} to ``limit one'' in Theorem~\ref{thm:finewith23error} and that require even more work if one aims to prove more precise remainder term asymptotics.
\par
With some hindsight give every small entry an \emph{initial radius}
\bes \varpi_i = \theta^{-1/6} \sqrt{2t_i/N} \leq \theta^{1/3}
\ees
in the order of magnitude announced above. Define $\varpi(t) \,:=\, t^{1/3}$ and for the medium radii set
\be \label{eq:medradius}
\tfrac9{10} \geq \rho_{u_i} = \rho_{v_i} = \rho_{i,\min} = \varpi(2t_i/N) \geq \theta^{1/3}\,.
\ee
\par
Suppose the radii of the small entries were all about $\sqrt{t_i/N}$. Then the denominator factors are $\mathfrak D_i = (\rho_{v_i} - \rho_{u_i})^{-1}$, certainly of order $\sqrt{N/t_i}$. Since there can be in the order of~$N$ small entries we must fine tune the radii so that $\mathfrak D_i$ do not get an order of magnitude bigger. The estimates in the following lemma are immediate from the definition.
\par
\begin{lemma}\label{le:smallpackets}
Let $i_1,\dots,i_s$ be a maximal set of consecutive small entries in the cyclic order. Put
\bas
\rho_{x_{i_1}} &:=\varpi_{i_1},\quad&\rho_{x_{i_r}} &:=\max(\varpi_{i_{r-1}},\varpi_{i_r})\ (r\ge2),\\
\rho_{y_{i_r}} &:=\tfrac12\rho_{x_{i_{r+1}}}\ (r<s),\quad&\rho_{y_{i_t}}&:=\tfrac12\rho_{x_{i_t}} .
\eas
Assign numerator and denominator variables by $u_{i_r}=y_{i_r}$ and $v_{i_r}=x_{i_{r+1}}$ for $r=1,\ldots s-1$. Then $\rho_{i_r,\min} \geq \frac12\varpi_{i_r}$ for all~$r$ and the product of Cauchy factors and denominator factors is bounded above by
\bes
\prod_{r=1}^s \mathfrak C_{i_r} \,\prod_{r=1}^{s-1}\mathfrak D_{i_r}\le\prod_{r=1}^s 4t_{i_r} \Bigl(\frac2{\varpi_{i_r}}\Bigr)^{4t_{i_r}}
\ees
\end{lemma}
\par
For the proofs of the main theorem we collect the estimates we have so far. With the help of a few auxiliary estimates it will turn out that they are sharp enough to give the desired remainder term bound for the sum over all~$R_\bft$.
\par
\begin{proof}[Proof of Theorem~\ref{thm:coarsebdsqrtpoles}]
The product of Cauchy factors and denominator factors for all small entries is bounded above by Lemma~\ref{le:smallpackets} by
\be \label{eq:HADSCD}
\mathfrak H^{S,\mathfrak{CD}}_A(\bft) \,\leq \, \prod_{i \in S}   4t_{i_r} \Bigl(\frac2{\varpi_{i_r}}\Bigr)^{4t_{i_r}}
\ee
The two denominator factors adjacent to the big entry are bounded by $\mathfrak H^{B,\mathfrak{D}}_A(\bft) \leq (1-9/10)^{-1} = 10$. The Cauchy and denominator factors of the medium entries are coarsely bounded (thanks to~\eqref{eq:medradius}) by
\bes
\mathfrak H^{M,\mathfrak{C}}_A(\bft) \,\leq \, \prod_{i \in M} 2N \varpi(t_i)^{-4t_{i_r}},\qquad
\mathfrak H^{M,\mathfrak{D}}_A(\bft) \,\leq \, \prod_{i \in M} 2N \theta^{-1/3}\,.
\ees
We now address the marking factors where we split the interior sum into the small part and the medium part. The $p$ poles need special treatment. Using $(1+x)^p \leq \exp(px)$ we bound
\be \label{eq:Mforpoles}
\prod_{j: a_j = 1} \mathfrak M_j \leq \prod_{i \in M} e^{p \varpi(t_i)} \cdot \prod_{i \in S} e^{\frac{p}2(\rho_{x_i} + \rho_{y_i})} \,.
\ee
Let $Z$ denote the set of zeros, i.e. $a_j \geq 3$. For those we may use $\log(1+x^{a_j}) \leq \tfrac{a_j}3 \log(1+x^3)$ and $\sum a_j = 2N$ to bound 
\ba \label{eq:markingestimate}
\prod_{j \in Z} \mathfrak M_j &\,\leq\, \prod_{j \in Z} \, \Bigl(\prod_{i \in M} (1+ \varpi(t_i)^{a_j})  \cdot  e^{\sum_{i \in S} \frac{1}2(\rho_{x_i}^{a_j} + \rho_{y_i}^{a_j})}\Bigr) \\
 &\,\leq\,
\prod_{i \in M} (1+ \varpi(t_i)^3)^{2N/3} \,\,\cdot \,\, e^{ \sum_{i \in S} \sum_{j \in Z} \frac{1}2(\rho_{x_i}^{a_j} + \rho_{y_i}^{a_j})}
\ea
\par
We claim that the radii have been tuned so that for each $i \in S$ the contribution to the exponent is bounded by $5t_i$. To show this we bound each radius by the initial radius of some adjacent entry using the recipe of Lemma~\ref{le:smallpackets}. In this (and in view of the rules at boundary) each index is used at most five times. If we suppose $c_p \leq \tfrac23 \theta^{1/6}$ this gives 
\begin{equation} \label{eq:radest}
\begin{aligned}
& \sum_{j=1}^n \frac{1}2(\rho_{x_i}^{a_j} + \rho_{y_i}^{a_j})
\leq
\tfrac{5}2 \sum_{j=1}^n \varpi_i^{a_j}
\leq
\tfrac{5}2  \Bigl(p\varpi_i + \tfrac23 N \varpi_i^{3} \Bigr)\\
&\leq \tfrac{5}2  t_i \Bigl(p\theta^{-1/6} \sqrt{2/N} +\tfrac43\theta^{-1/2}\sqrt\theta\Bigr) \le \tfrac{5}2 t_i\bigl(\tfrac23+\tfrac43\bigr) \= 5t_i\,. 
\end{aligned}
\end{equation}
\par
We now assemble terms using Lemma~\ref{le:scalarfactor}, combine~\eqref{eq:HADSCD} with the small terms from the scalar factor, then combine all the medium terms from the Cauchy factor, the scalar factor and their contribution to~\eqref{eq:markingestimate} using the auxiliary function
\bes
h(t) \,:= \, 2t\log t-4t\log\varpi(t)+\tfrac43\log\bigl(1+\varpi(t)^3\bigr)
\= \tfrac23 t\log t + \tfrac43\log\bigl(1+t\bigr)
\ees
to collect exponents of medium terms to get (after distributing $(2eC_b^+)^\ell$ and $C_{\conv}$ over the factors)
\ba \label{eq:Rtfullestimate}
R_\bft &\,\leq \, 25 \mathfrak H^{M,\mathfrak{C}}_A(\bft) \mathfrak H^{M,\mathfrak{D}}_A(\bft) \mathfrak H^{S,\mathfrak{CD}}_A(\bft)
\prod_{j=1}^n \mathfrak M_j \frac{(2eC_b^+)^\ell}{C_b^-}\,\sqrt{N}\,\prod_{i=1}^\ell t_i^{-1/2}\Bigl(\frac{2t_i}N\Bigr)^{2t_i} \\
&\,\leq\, C_1 \prod_{i \in S} 4t_i^{1/2}(16\theta^{2/3})^{t_i} \cdot
\prod_{i \in M} 2N e^p e^{\frac{N}2 h(\frac{2t_i}N)} \cdot \prod_{i \in S} e^{5t_i} \cdot \Bigl(\frac{2t_{i_0}}N\Bigr)^{2t_{i_0}} \cdot \prod_{i \in M} 2N \theta^{-1/3} \\
&\,\leq\, C_2 C_M^{|M|} N^{3|M| +1} e^{|M|p} \theta^{-2m/3} \cdot \prod_{i \in S} C_S 4t_i^{1/2}(16\theta^{2/3})^{t_i} e^{5t_i} \cdot \prod_{i \in M} e^{\frac{N}2 h(\frac{2t_i}N)} \cdot \Bigl(\frac{2t_{i_0}}N\Bigr)^{2t_{i_0}}\!\!\!\!\!\!.
\ea
We can now fix~$\theta$, namely so that the argument of the $\prod_{i \in S}$ is bounded by $16^{-t}$ for all~$t$.
\par
We first consider the contribution of~$\bft$ without medium terms. For each of them $R_\bft$ is bounded by $O(16^{-\wt{t}})$ where $\wt{t} = N/2-t_{i_0}$. Such a~$\bft$ is specified by the position of~$i_0$ (giving $\ell$ choices) and an ordered composition of~$\wt t$, so there are at most
\bes
\sum_{\ell=2}^{\wt{t}+1}k\binom{\wt{t}-1}{\ell-2}
\=\sum_{q=0}^{\wt{t}-1}(q+2)\binom{\wt{t}-1}q
\=(\wt{t}-1) 2^{\wt{t}-2} +2\cdot2^{\wt{t}-1}
\=(\wt{t}+3)\,2^{\wt{t}-2} \leq 4^{\wt{t}}
\ees
choices. The total summation gives a convergent geometric series, hence a global constant. 
\par
Next we claim that the contribution to~\eqref{eq:Rtfullestimate} of  $\prod_{i \in M}$ and the $i_0$-factor is bounded by $e^{-\theta N/6}$. Assuming this, we estimate the possible~$\bft$'s: Given $m := |M|$ there are at most $N^{m+1}$ choices for
the non-small values~$t_i$ and there are at most $k \leq N$ possibilities for the position of~$i_0$. Between any two non-small entries there is a string of small entries $t_1,\ldots,t_s$. Given how we fixed~$\theta$ their contribution to the estimate of $R_\bft$ is at most
\bes
\sum_{s \geq 0} \sum_{t_1,\ldots,t_s} \prod_{i=1}^s 16^{-t_i} \= \sum_{s\ge0}\Bigl(\sum_{t\ge1}16^{-t}\Bigr)^s \=\sum_{s\ge0} 15^{-s} \=\frac{15}{14}\,\leq\,2\,.
\ees
Since there are at most $m+1$ of these strings we find that
\bas
\sum_\bft R_\bft &\,\leq \,
\sum_{m=1}^{\lfloor1/\theta\rfloor}N^{m+2}2^{m+1}C_M^{m+1}N^{3m+1}\theta^{-2m/3}e^{mp}e^{-\theta N/6} \\
&\,\le\,(CN)^{C/\theta}\exp\Bigl(\frac{c_p\sqrt N}\theta-\frac{\theta N}6\Bigr),
\eas
where we use $p \leq c_p\sqrt{N}$ and $m \leq 1/\theta$ for the last estimate. This term is exponentially small in~$N$ (for our fixed~$\theta$). 
\par
To justify the final claim about the medium entry factor, we collect what is left to show. Since factors $N/2$ have been taken out, we need to prove that for $0<\theta\le e^{-2}$, if we let $\ol{t}_{\max}\in(0,1]$ and $\ol{t}_1,\dots,\ol{t}_m\in(\theta,\ol{t}_{\max}]$ with $\ol{t}_{\max}+\sum_i \ol{t}_i \le1$,  then
\bes
L\,:=\, 2\ol{t}_{\max}\log \ol{t}_{\max}+\sum_{i=1}^m h(\ol{t}_i)\leq  - \theta/3 .
\ees
We can estimate this by
$L \leq 2\ol{t}_{\max} \log \ol{t}_{\max}+\tfrac23 (\sum_{i=1}^m \ol{t}_i) (\log \ol{t}_{\max} + 2)$. If $\log \ol{t}_{\max} + 2 \leq 0$, we get this estimate by just dropping this term. Otherwise the expression is increasing in $s:= \sum_{i=1}^m \ol{t}_i$ and we just need to verify that the estimate holds for the maximum value $s = 1-\ol{t}_{\max}$, which is a quick analysis exercise. 
\end{proof}
\par
The pole-dependent bound follows simply by tracing this proof.
\par
\begin{proof}[Proof of Theorem~\ref{thm:poledepbound}] Write $1+\nu:=\max(1,p/(c_p\sqrt N))$ and now $\ol{p} := p/(1+\nu) \leq c_p \sqrt{N}$. Instead of the estimate that lead to~\eqref{eq:Mforpoles} we use (take log and apply concavity!) that
\bes (1+x)^p \leq (1+\nu)^p e^{\ol{p}x}\,.
\ees
Then the remainder of the proof applies since $\ol{p}$ meets the hypotheses and we have to carry along the factor $(1+\nu)^p$, which is also the claim of the theorem. 
\end{proof}
\par
\begin{proof}[Proof of Theorem~\ref{thm:finewith23error}] We start with~$\theta$ as in the proof of Theorem~\ref{thm:coarsebdsqrtpoles} and decrease it eventually. Moreover, we will take $N$ large enough several times, e.g. so that $N^{1/3} \leq c_p \sqrt{N}$. From this proof we also see that the only remaining taks is to bound the sum of $R_\bft$ over all~$\bft$ \emph{without medium entries} by $O(N^{-2/3})$, since the other terms are smaller.
\par
For this purpose we change the initial radius for \emph{very small} entries $t_i \leq N^{1/3}/16$ to $\varpi_{vs}(t_i) = N^{-1/3}$, while keeping the previous initial radius for the remaining small radii. The contribution $u(t)$ of such a (not very) small entry to $R_\bft$ can still be bounded above by $16^{-t}$ by the above choice of~$\theta$. We observe that
\be
\sum_{t \geq N^{1/3}/16} u(t) \leq \frac{16}{15} 16^{-N^{1/3}/16} \leq N^{-2/3}\,.
\ee
For the very small entries we revisit~\eqref{eq:radest} and find now that thanks to the bounded number of poles 
\be
\sum_{j=1}^n \frac{1}2(\rho_{x_i}^{a_j} + \rho_{x_i}^{a_j}) \leq
\tfrac{5}2  \Bigl(p\varpi_i + \tfrac23 N \varpi_i^{3} \Bigr) \leq \frac{25}3
\ee 
is independent of~$t$. Collecting the other contributions we deduce that the contribution of a very small entry is
\be
u(t) \leq t^{1/2}  \Bigl(\frac{2t}N\Bigr)^{2t}\Bigl(\frac2{\varpi_{vs}(t)}\Bigr)^{4t}
\leq  C \,t^{1/2}\cdot64t^2N^{-2/3}\cdot4^{-(t-1)}
\ee
The geometric series controls the $t$-dependence so that 
\be
\sum_{0 \leq t  \leq N^{1/3}/16} u(t) \leq \sum_{t \geq 0}  C \,t^{1/2}\cdot64t^2N^{-2/3}\cdot4^{-(t-1)}  \leq \wt{C} N^{-2/3}
\ee
Let now $U = \sum_{t \geq 0} u(t)$. Overcounting by including entries that are possibly medium we can bound the total contribution of a word of length~$\ell$ (with $\ell$ possibilities for the location of the big entry) by
\be
\sum_{\ell \geq 2} \ell U^{\ell-1} \leq 4U \leq 4(\wt{C}+1)N^{-2/3}\,.
\ee
This provides a bound with the required error term.
\end{proof}


\begin{appendix}
  \section{Table of volumes and completed volumes}
\label{sec:app}

The following table lists volumes, completed volumes and \cite{ADGZZconj}-normalized volumes for quadratic strata of REL zero up to (unprojectivized) dimension~$N=10$. This table was produced using the formula~\eqref{eq:CfromWHalt} and cross-checks also the passage to completed volumes from \cite{MPcomplete}, see~\eqref{eq:Qvol3} in renormalized convention. Three values disagree with \cite{Goujardexplicit}, where the latter has typos: 
\begin{itemize}
\item $\mathcal Q(3^2,1^2,-1^4)$: printed $\frac{8302}{136080}$, should be $\frac{8203}{136080}$;
\item $\mathcal Q(7,1^2,-1^5)$: printed $\frac{1697}{10080}$, should be $\frac{1679}{10080}$;
\item $\mathcal Q(5,3^2,-1^3)$: printed $\frac{6029}{777760}$, should be $\frac{6029}{77760}$.
\end{itemize}
\providecommand{\Vbar}{\overline{\mathrm{Vol}}}
\providecommand{\Rbar}{\overline{\mathcal R}}

\begingroup
\small
\setlength{\LTpre}{\medskipamount}
\setlength{\LTpost}{\medskipamount}

\begin{longtable}{rrllllr}

\hline
$N$ & $g$ & stratum & $A$ & $\mathrm{Vol}(A)/\pi^N$ & $\Vbar(A)/\pi^N$ &
$\ol{\mathfrak{vol}}(A)$\\ \hline
\endhead
\hline
\endfoot
\hline
\endlastfoot
2 & 0 & $\mathcal Q(-1^{4})$ & $(1^{4})$ & $2$ & $2$ & 0.968946 \\
4 & 0 & $\mathcal Q(1,-1^{5})$ & $(3,1^{5})$ & $1$ & $1$ & 0.896542 \\
4 & 1 & $\mathcal Q(3,-1^{3})$ & $(5,1^{3})$ & $5/9$ & $2/3$ & 0.996158 \\
4 & 1 & $\mathcal Q(1^{2},-1^{2})$ & $(3^{2},1^{2})$ & $1/3$ & $1/3$ & 0.896542 \\
4 & 2 & $\mathcal Q(5,-1)$ & $(7,1)$ & $28/135$ & $1/2$ & 1.045966 \\
6 & 0 & $\mathcal Q(3,-1^{7})$ & $(5,1^{7})$ & $3/4$ & $3/4$ & 0.691290 \\
6 & 0 & $\mathcal Q(1^{2},-1^{6})$ & $(3^{2},1^{6})$ & $1/2$ & $1/2$ & 0.829548 \\
6 & 1 & $\mathcal Q(5,-1^{5})$ & $(7,1^{5})$ & $7/10$ & $3/4$ & 0.967806 \\
6 & 1 & $\mathcal Q(3,1,-1^{4})$ & $(5,3,1^{4})$ & $1/3$ & $7/20$ & 0.967806 \\
6 & 1 & $\mathcal Q(1^{3},-1^{3})$ & $(3^{3},1^{3})$ & $11/60$ & $11/60$ & 0.912503 \\
6 & 2 & $\mathcal Q(7,-1^{3})$ & $(9,1^{3})$ & $27/50$ & $217/360$ & 1.000067 \\
6 & 2 & $\mathcal Q(5,1,-1^{2})$ & $(7,3,1^{2})$ & $7/30$ & $1/4$ & 0.967806 \\
6 & 2 & $\mathcal Q(3^{2},-1^{2})$ & $(5^{2},1^{2})$ & $53/270$ & $13/60$ & 0.998530 \\
6 & 2 & $\mathcal Q(3,1^{2},-1)$ & $(5,3^{2},1)$ & $1/9$ & $7/60$ & 0.967806 \\
6 & 2 & $\mathcal Q(1^{4})$ & $(3^{4})$ & $1/15$ & $1/15$ & 0.995458 \\
6 & 3 & $\mathcal Q(9,-1)$ & $(11,1)$ & $15224/42525$ & $61/120$ & 1.030791 \\
6 & 3 & $\mathcal Q(7,1)$ & $(9,3)$ & $18/175$ & $79/360$ & 1.092239 \\
6 & 3 & $\mathcal Q(5,3)$ & $(7,5)$ & $14/243$ & $73/420$ & 1.121426 \\
8 & 0 & $\mathcal Q(5,-1^{9})$ & $(7,1^{9})$ & $5/8$ & $5/8$ & 0.497493 \\
8 & 0 & $\mathcal Q(3,1,-1^{8})$ & $(5,3,1^{8})$ & $3/8$ & $3/8$ & 0.639634 \\
8 & 0 & $\mathcal Q(1^{3},-1^{7})$ & $(3^{3},1^{7})$ & $1/4$ & $1/4$ & 0.767561 \\
8 & 1 & $\mathcal Q(7,-1^{7})$ & $(9,1^{7})$ & $45/56$ & $5/6$ & 0.852845 \\
8 & 1 & $\mathcal Q(5,1,-1^{6})$ & $(7,3,1^{6})$ & $3/8$ & $65/168$ & 0.923916 \\
8 & 1 & $\mathcal Q(3^{2},-1^{6})$ & $(5^{2},1^{6})$ & $13/42$ & $9/28$ & 0.913763 \\
8 & 1 & $\mathcal Q(3,1^{2},-1^{5})$ & $(5,3^{2},1^{5})$ & $13/72$ & $31/168$ & 0.944221 \\
8 & 1 & $\mathcal Q(1^{4},-1^{4})$ & $(3^{4},1^{4})$ & $1/10$ & $1/10$ & 0.921073 \\
8 & 2 & $\mathcal Q(9,-1^{5})$ & $(11,1^{5})$ & $9383/12600$ & $63/80$ & 0.985036 \\
8 & 2 & $\mathcal Q(7,1,-1^{4})$ & $(9,3,1^{4})$ & $429/1400$ & $77/240$ & 0.985036 \\
8 & 2 & $\mathcal Q(5,3,-1^{4})$ & $(7,5,1^{4})$ & $17/72$ & $1/4$ & 0.994986 \\
8 & 2 & $\mathcal Q(5,1^{2},-1^{3})$ & $(7,3^{2},1^{3})$ & $47/360$ & $17/126$ & 0.966558 \\
8 & 2 & $\mathcal Q(3^{2},1,-1^{3})$ & $(5^{2},3,1^{3})$ & $104/945$ & $97/840$ & 0.984833 \\
8 & 2 & $\mathcal Q(3,1^{3},-1^{2})$ & $(5,3^{3},1^{2})$ & $23/378$ & $157/2520$ & 0.956405 \\
8 & 2 & $\mathcal Q(1^{5},-1)$ & $(3^{5},1)$ & $29/840$ & $29/840$ & 0.953968 \\
8 & 3 & $\mathcal Q(11,-1^{3})$ & $(13,1^{3})$ & $4506281/7144200$ & $341/504$ & 1.000175 \\
8 & 3 & $\mathcal Q(9,1,-1^{2})$ & $(11,3,1^{2})$ & $9383/37800$ & $21/80$ & 0.985036 \\
8 & 3 & $\mathcal Q(7,3,-1^{2})$ & $(9,5,1^{2})$ & $51/280$ & $211/1080$ & 0.999724 \\
8 & 3 & $\mathcal Q(7,1^{2},-1)$ & $(9,3^{2},1)$ & $143/1400$ & $77/720$ & 0.985036 \\
8 & 3 & $\mathcal Q(5^{2},-1^{2})$ & $(7^{2},1^{2})$ & $421/2520$ & $5/28$ & 0.994986 \\
8 & 3 & $\mathcal Q(5,3,1,-1)$ & $(7,5,3,1)$ & $17/216$ & $1/12$ & 0.994986 \\
8 & 3 & $\mathcal Q(5,1^{3})$ & $(7,3^{3})$ & $49/1080$ & $71/1512$ & 1.009200 \\
8 & 3 & $\mathcal Q(3^{3},-1)$ & $(5^{3},1)$ & $4499/68040$ & $179/2520$ & 1.009651 \\
8 & 3 & $\mathcal Q(3^{2},1^{2})$ & $(5^{2},3^{2})$ & $859/22680$ & $5/126$ & 1.015292 \\
8 & 4 & $\mathcal Q(13,-1)$ & $(15,1)$ & $25/49$ & $180323/302400$ & 1.017114 \\
8 & 4 & $\mathcal Q(11,1)$ & $(13,3)$ & $2197/12250$ & $14333/60480$ & 1.050991 \\
8 & 4 & $\mathcal Q(9,3)$ & $(11,5)$ & $8261/71442$ & $821/4800$ & 1.069728 \\
8 & 4 & $\mathcal Q(7,5)$ & $(9,7)$ & $12/125$ & $3023/20160$ & 1.074230 \\
10 & 0 & $\mathcal Q(7,-1^{11})$ & $(9,1^{11})$ & $35/64$ & $35/64$ & 0.345239 \\
10 & 0 & $\mathcal Q(5,1,-1^{10})$ & $(7,3,1^{10})$ & $5/16$ & $5/16$ & 0.460318 \\
10 & 0 & $\mathcal Q(3^{2},-1^{10})$ & $(5^{2},1^{10})$ & $9/32$ & $9/32$ & 0.493198 \\
10 & 0 & $\mathcal Q(3,1^{2},-1^{9})$ & $(5,3^{2},1^{9})$ & $3/16$ & $3/16$ & 0.591838 \\
10 & 0 & $\mathcal Q(1^{4},-1^{8})$ & $(3^{4},1^{8})$ & $1/8$ & $1/8$ & 0.710205 \\
10 & 1 & $\mathcal Q(9,-1^{9})$ & $(11,1^{9})$ & $385/432$ & $175/192$ & 0.703264 \\
10 & 1 & $\mathcal Q(7,1,-1^{8})$ & $(9,3,1^{8})$ & $5/12$ & $245/576$ & 0.805557 \\
10 & 1 & $\mathcal Q(5,3,-1^{8})$ & $(7,5,1^{8})$ & $139/432$ & $95/288$ & 0.809819 \\
10 & 1 & $\mathcal Q(5,1^{2},-1^{7})$ & $(7,3^{2},1^{7})$ & $113/576$ & $115/576$ & 0.882276 \\
10 & 1 & $\mathcal Q(3^{2},1,-1^{7})$ & $(5^{2},3,1^{7})$ & $47/288$ & $1/6$ & 0.876796 \\
10 & 1 & $\mathcal Q(3,1^{3},-1^{6})$ & $(5,3^{3},1^{6})$ & $1159/12096$ & $391/4032$ & 0.918288 \\
10 & 1 & $\mathcal Q(1^{5},-1^{5})$ & $(3^{5},1^{5})$ & $163/3024$ & $163/3024$ & 0.918757 \\
10 & 2 & $\mathcal Q(11,-1^{7})$ & $(13,1^{7})$ & $35113/36288$ & $385/384$ & 0.914243 \\
10 & 2 & $\mathcal Q(9,1,-1^{6})$ & $(11,3,1^{6})$ & $4037/10080$ & $119/288$ & 0.956439 \\
10 & 2 & $\mathcal Q(7,3,-1^{6})$ & $(9,5,1^{6})$ & $491/1680$ & $1049/3456$ & 0.958083 \\
10 & 2 & $\mathcal Q(7,1^{2},-1^{5})$ & $(9,3^{2},1^{5})$ & $1679/10080$$^{\dagger}$ & $443/2592$ & 0.971052 \\
10 & 2 & $\mathcal Q(5^{2},-1^{6})$ & $(7^{2},1^{6})$ & $233/864$ & $565/2016$ & 0.963258 \\
10 & 2 & $\mathcal Q(5,3,1,-1^{5})$ & $(7,5,3,1^{5})$ & $37/288$ & $803/6048$ & 0.977871 \\
10 & 2 & $\mathcal Q(5,1^{3},-1^{4})$ & $(7,3^{3},1^{4})$ & $103/1440$ & $7/96$ & 0.966668 \\
10 & 2 & $\mathcal Q(3^{3},-1^{5})$ & $(5^{3},1^{5})$ & $3247/30240$ & $751/6720$ & 0.979872 \\
10 & 2 & $\mathcal Q(3^{2},1^{2},-1^{4})$ & $(5^{2},3^{2},1^{4})$ & $8203/136080$$^{\dagger}$ & $937/15120$ & 0.978045 \\
10 & 2 & $\mathcal Q(3,1^{4},-1^{3})$ & $(5,3^{4},1^{3})$ & $403/12096$ & $227/6720$ & 0.959622 \\
10 & 2 & $\mathcal Q(1^{6},-1^{2})$ & $(3^{6},1^{2})$ & $337/18144$ & $337/18144$ & 0.949758 \\
10 & 3 & $\mathcal Q(13,-1^{5})$ & $(15,1^{5})$ & $12725/14112$ & $113971/120960$ & 0.991363 \\
10 & 3 & $\mathcal Q(11,1,-1^{4})$ & $(13,3,1^{4})$ & $7476157/21432600$ & $8767/24192$ & 0.991363 \\
10 & 3 & $\mathcal Q(9,3,-1^{4})$ & $(11,5,1^{4})$ & $16819/68040$ & $497/1920$ & 0.998634 \\
10 & 3 & $\mathcal Q(9,1^{2},-1^{3})$ & $(11,3^{2},1^{3})$ & $372713/2721600$ & $2443/17280$ & 0.981756 \\
10 & 3 & $\mathcal Q(7,5,-1^{4})$ & $(9,7,1^{4})$ & $259/1200$ & $781/3456$ & 0.998634 \\
10 & 3 & $\mathcal Q(7,3,1,-1^{3})$ & $(9,5,3,1^{3})$ & $2027/20160$ & $67/640$ & 0.991328 \\
10 & 3 & $\mathcal Q(7,1^{3},-1^{2})$ & $(9,3^{3},1^{2})$ & $4211/75600$ & $8891/155520$ & 0.974449 \\
10 & 3 & $\mathcal Q(5^{2},1,-1^{3})$ & $(7^{2},3,1^{3})$ & $1859/20160$ & $145/1512$ & 0.988831 \\
10 & 3 & $\mathcal Q(5,3^{2},-1^{3})$ & $(7,5^{2},1^{3})$ & $6029/77760$$^{\dagger}$ & $41/504$ & 0.998574 \\
10 & 3 & $\mathcal Q(5,3,1^{2},-1^{2})$ & $(7,5,3^{2},1^{2})$ & $167/3888$ & $403/9072$ & 0.981525 \\
10 & 3 & $\mathcal Q(5,1^{4},-1)$ & $(7,3^{4},1)$ & $13/540$ & $11/448$ & 0.976532 \\
10 & 3 & $\mathcal Q(3^{3},1,-1^{2})$ & $(5^{3},3,1^{2})$ & $1843/51030$ & $2279/60480$ & 0.991180 \\
10 & 3 & $\mathcal Q(3^{2},1^{3},-1)$ & $(5^{2},3^{3},1)$ & $16459/816480$ & $3761/181440$ & 0.981438 \\
10 & 3 & $\mathcal Q(3,1^{5})$ & $(5,3^{5})$ & $13/1134$ & $703/60480$ & 0.990623 \\
10 & 4 & $\mathcal Q(15,-1^{3})$ & $(17,1^{3})$ & $3075526457/3857868000$ & $1217359/1451520$ & 1.000077 \\
10 & 4 & $\mathcal Q(13,1,-1^{2})$ & $(15,3,1^{2})$ & $12725/42336$ & $113971/362880$ & 0.991363 \\
10 & 4 & $\mathcal Q(11,3,-1^{2})$ & $(13,5,1^{2})$ & $32116747/154314720$ & $15917/72576$ & 0.999931 \\
10 & 4 & $\mathcal Q(11,1^{2},-1)$ & $(13,3^{2},1)$ & $7476157/64297800$ & $8767/72576$ & 0.991363 \\
10 & 4 & $\mathcal Q(9,5,-1^{2})$ & $(11,7,1^{2})$ & $34133/194400$ & $71/384$ & 0.998634 \\
10 & 4 & $\mathcal Q(9,3,1,-1)$ & $(11,5,3,1)$ & $16819/204120$ & $497/5760$ & 0.998634 \\
10 & 4 & $\mathcal Q(9,1^{3})$ & $(11,3^{3})$ & $23881/510300$ & $1253/25920$ & 1.007074 \\
10 & 4 & $\mathcal Q(7^{2},-1^{2})$ & $(9^{2},1^{2})$ & $42083/252000$ & $164227/933120$ & 0.999956 \\
10 & 4 & $\mathcal Q(7,5,1,-1)$ & $(9,7,3,1)$ & $259/3600$ & $781/10368$ & 0.998634 \\
10 & 4 & $\mathcal Q(7,3^{2},-1)$ & $(9,5^{2},1)$ & $1523/25200$ & $1985/31104$ & 1.007199 \\
10 & 4 & $\mathcal Q(7,3,1^{2})$ & $(9,5,3^{2})$ & $37/1080$ & $1849/51840$ & 1.013248 \\
10 & 4 & $\mathcal Q(5^{2},3,-1)$ & $(7^{2},5,1)$ & $755/13608$ & $59/1008$ & 1.005880 \\
10 & 4 & $\mathcal Q(5^{2},1^{2})$ & $(7^{2},3^{2})$ & $268/8505$ & $85/2592$ & 1.014405 \\
10 & 4 & $\mathcal Q(5,3^{2},1)$ & $(7,5^{2},3)$ & $1541/58320$ & $419/15120$ & 1.020493 \\
10 & 4 & $\mathcal Q(3^{4})$ & $(5^{4})$ & $407867/18370800$ & $21293/907200$ & 1.028970 \\
10 & 5 & $\mathcal Q(17,-1)$ & $(19,1)$ & $2778996658/3978426375$ & $17459/23040$ & 1.009902 \\
10 & 5 & $\mathcal Q(15,1)$ & $(17,3)$ & $3719141/14553000$ & $1253239/4354560$ & 1.029552 \\
10 & 5 & $\mathcal Q(13,3)$ & $(15,5)$ & $19615/116424$ & $1076569/5443200$ & 1.040489 \\
10 & 5 & $\mathcal Q(11,5)$ & $(13,7)$ & $618346469/4546773000$ & $3953/24192$ & 1.043002 \\
10 & 5 & $\mathcal Q(9,7)$ & $(11,9)$ & $54527/441000$ & $57169/380160$ & 1.044283 \\
\end{longtable}
\endgroup

\end{appendix}


\printbibliography

@article{DYZ,
 author = {Dubrovin, Boris and Yang, Di and Zagier, Don},
 title = {On tau-functions for the {KdV} hierarchy},
 fjournal = {Selecta Mathematica. New Series},
 journal = {Sel. Math., New Ser.},
 issn = {1022-1824},
 volume = {27},
 number = {1},
 pages = {48},
 note = {Id/No 12},
 year = {2021},
 language = {English},
 doi = {10.1007/s00029-021-00620-x},
 zbMATH = {7327160},
 Zbl = {1458.14061}
}

@article{KLPS19,
 author = {Kramer, R. and Lewanski, D. and Popolitov, A. and Shadrin, S.},
 title = {Towards an orbifold generalization of {Zvonkine}'s {{\(r\)}}-{ELSV} formula},
 fjournal = {Transactions of the American Mathematical Society},
 journal = {Trans. Am. Math. Soc.},
 issn = {0002-9947},
 volume = {372},
 number = {6},
 pages = {4447--4469},
 year = {2019},
 language = {English},
 doi = {10.1090/tran/7793},
 zbMATH = {7110630},
 Zbl = {1430.14073}
}

@article{DGZZrandom,
 author = {Delecroix, Vincent and Goujard, {\'E}lise and Zograf, Peter and Zorich, Anton},
 title = {Large genus asymptotic geometry of random square-tiled surfaces and of random multicurves},
 fjournal = {Inventiones Mathematicae},
 journal = {Invent. Math.},
 issn = {0020-9910},
 volume = {230},
 number = {1},
 pages = {123--224},
 year = {2022},
 language = {English},
 doi = {10.1007/s00222-022-01123-y},
 zbMATH = {7585646},
 Zbl = {1498.14074}
}

@incollection{MulaseKP,
 author = {Mulase, Motohico},
 title = {Algebraic theory of the {KP} equations},
 booktitle = {Perspectives in mathematical physics. Taiwan, Summer 1992 and Los Angeles, Winter 1992},
 isbn = {1-57146-009-8},
 pages = {151--217},
 year = {1994},
 publisher = {Boston, MA: International Press},
 language = {English},
 zbMATH = {776039},
 Zbl = {0837.35132}
}

@misc{MRR,
 author = {Howard Masur and Kasra Rafi and Anja Randecker},
 title = {Lengths of saddle connections on random translation surfaces of large genus},
 year = {2025},
     eprint = {2412.08727},
     eprinttype ={arXiv},
 url = {https://arxiv.org/abs/2412.08727},
 arXiv = {arXiv:2412.08727}
}

@article{CL12,
 author = {Chang, Huai-Liang and Li, Jun},
 title = {Gromov-{Witten} invariants of stable maps with fields},
 fjournal = {IMRN. International Mathematics Research Notices},
 journal = {Int. Math. Res. Not.},
 issn = {1073-7928},
 volume = {2012},
 number = {18},
 pages = {4163--4217},
 year = {2012},
 language = {English},
 doi = {10.1093/imrn/rnr186},
 zbMATH = {6099065},
 Zbl = {1253.14053}
}

@article{BF97,
 author = {Behrend, K. and Fantechi, B.},
 title = {The intrinsic normal cone},
 fjournal = {Inventiones Mathematicae},
 journal = {Invent. Math.},
 issn = {0020-9910},
 volume = {128},
 number = {1},
 pages = {45--88},
 year = {1997},
 language = {English},
 doi = {10.1007/s002220050136},
 zbMATH = {1026479},
 Zbl = {0909.14006}
}

@article{BDY,
 author = {Bertola, Marco and Dubrovin, Boris and Yang, Di},
 title = {Correlation functions of the {KdV} hierarchy and applications to intersection numbers over {{\(\overline{\mathcal{M}}_{g, n}\)}}},
 fjournal = {Physica D},
 journal = {Physica D},
 issn = {0167-2789},
 volume = {327},
 pages = {30--57},
 year = {2016},
 language = {English},
 doi = {10.1016/j.physd.2016.04.008},
 zbMATH = {6797710},
 Zbl = {1373.37153}
}

@book{Macdonald,
 author = {Macdonald, Ian Grant},
 title = {Symmetric functions and {Hall} polynomials.},
 edition = {2nd ed.},
 isbn = {0-19-853489-2},
 year = {1995},
 publisher = {Oxford: Clarendon Press},
 language = {English},
 zbMATH = {739282},
 Zbl = {0824.05059}
}

@article{CJ18,
 author = {Clader, Emily and Janda, Felix},
 title = {Pixton's double ramification cycle relations},
 fjournal = {Geometry \& Topology},
 journal = {Geom. Topol.},
 issn = {1465-3060},
 volume = {22},
 number = {2},
 pages = {1069--1108},
 year = {2018},
 language = {English},
 doi = {10.2140/gt.2018.22.1069},
 zbMATH = {6828604},
 Zbl = {1387.14079}
}

@article{SegalWilson,
 author = {Segal, Graeme and Wilson, George},
 title = {Loop groups and equations of {KdV} type},
 fjournal = {Publications Math{\'e}matiques},
 journal = {Publ. Math., Inst. Hautes {\'E}tud. Sci.},
 issn = {0073-8301},
 volume = {61},
 pages = {5--65},
 year = {1985},
 language = {English},
 doi = {10.1007/BF02698802},
 url = {https://eudml.org/doc/104004},
 zbMATH = {3951165},
 Zbl = {0592.35112}
}

@misc{Sato,
 author = {Sato, Mikio and Sato, Yasuko},
 title = {Soliton equations as dynamical systems on infinite dimensional {Grassmann} manifold},
 year = {(1983)},
 language = {English},
 howpublished = {Nonlinear partial differential equations in applied science, {Proc}. {U}.{S}. - {Jap}. {Semin}., {Tokyo} 1982, {North}-{Holland} {Math}. {Stud}. 81, 259-271 },

}

@misc{GNYZ,
 author = {Jindong Guo and Paul Norbury and Di Yang and Don Zagier},
 title = {Combinatorics and large genus asymptotics of the {Br{\'e}zin}--{Gross}--{Witten} numbers},
 year = {2025},
    Eprint = {2412.20388},
Eprinttype = {arxiv},
 url = {https://arxiv.org/abs/2412.20388},
 arXiv = {arXiv:2412.20388}
}

@book{HarBal,
 author = {Harnad, John and Balogh, Ferenc},
 title = {Tau functions and their applications},
 fseries = {Cambridge Monographs on Mathematical Physics},
 series = {Camb. Monogr. Math. Phys.},
 isbn = {978-1-108-49268-3; 978-1-108-61090-2},
 year = {2021},
 publisher = {Cambridge: Cambridge University Press},
 language = {English},
 doi = {10.1017/9781108610902},
 zbMATH = {7227254},
 Zbl = {1482.37001}
}

@article{YangZhou,
 author = {Yang, Di and Zhou, Jian},
 title = {From {Toda} hierarchy to {KP} hierarchy},
 fjournal = {SIGMA. Symmetry, Integrability and Geometry: Methods and Applications},
 journal = {SIGMA, Symmetry Integrability Geom. Methods Appl.},
 issn = {1815-0659},
 volume = {21},
 pages = {paper 068, 25},
 year = {2025},
 language = {English},
 doi = {10.3842/SIGMA.2025.068},
 zbMATH = {8098756},
 Zbl = {1586.37077}
}

@article{BaloghYang,
 author = {Balogh, Ferenc and Yang, Di},
 title = {Geometric interpretation of {Zhou}'s explicit formula for the {Witten}-{Kontsevich} tau function},
 fjournal = {Letters in Mathematical Physics},
 journal = {Lett. Math. Phys.},
 issn = {0377-9017},
 volume = {107},
 number = {10},
 pages = {1837--1857},
 year = {2017},
 language = {English},
 doi = {10.1007/s11005-017-0965-8},
 zbMATH = {6793831},
 Zbl = {1381.37088}
}

@article{DKPS,
 author = {Dunin-Barkowski, Petr and Kramer, Reinier and Popolitov, Alexandr and Shadrin, Sergey},
 title = {Loop equations and a proof of {Zvonkine}'s {{\(qr\)}}-{ELSV} formula},
 fjournal = {Annales Scientifiques de l'{\'E}cole Normale Sup{\'e}rieure. Quatri{\`e}me S{\'e}rie},
 journal = {Ann. Sci. {\'E}c. Norm. Sup{\'e}r. (4)},
 issn = {0012-9593},
 volume = {56},
 number = {4},
 pages = {1199--1229},
 year = {2023},
 language = {English},
 doi = {10.24033/asens.2553},
 zbMATH = {7785199},
 Zbl = {1529.14033}
}

@misc{RZmanysimple,
 author = {Kasra Rafi and Anton Zorich},
 title = {Asymptotics of {Masur}-{Veech} volume of strata of quadratic differentials with many simple poles},
 year = {2026},
    Eprint = {2610.28963},
Eprinttype = {arxiv},
 url = {https://arxiv.org/abs/2610.28963},
 arXiv = {arXiv:2610.28963}
}

@misc{MPcomplete,
 author = {Martin M{\"o}ller and Miguel Prado},
 title = {Completed volumes and the {DR}-cycle},
 year = {2026},
     Eprint = {2610.27611},
Eprinttype = {arxiv},
 url = {https://arxiv.org/abs/2605.27611},
 arXiv = {arXiv:2605.27611}
}

@article{SSZ,
 author = {Shadrin, S. and Spitz, L. and Zvonkine, D.},
 title = {On double {Hurwitz} numbers with completed cycles},
 fjournal = {Journal of the London Mathematical Society. Second Series},
 journal = {J. Lond. Math. Soc., II. Ser.},
 issn = {0024-6107},
 volume = {86},
 number = {2},
 pages = {407--432},
 year = {2012},
 language = {English},
 doi = {10.1112/jlms/jds010},
 zbMATH = {6099082},
 Zbl = {1252.05218}
}

@article {LMS,
    AUTHOR = {Bainbridge, M. and Chen, D. and Gendron, Q. and
              Grushevsky, S. and M\"oller, M.},
     TITLE = {The moduli space of multi-scale differentials},
   JOURNAL = {Commun. Am. Math. Soc.},
  FJOURNAL = {Communications of the American Mathematical Society},
    VOLUME = {6},
      YEAR = {2026},
     PAGES = {1329--1458},
      ISSN = {2692-3688},
   MRCLASS = {99-06},
  MRNUMBER = {5146454},
       DOI = {10.1090/cams/78},
       URL = {https://doi.org/10.1090/cams/78},
shorthand={BCGGM3}       
}

@article {kdiff,
    AUTHOR = {Bainbridge, M. and Chen, D. and Gendron, Q. and
              Grushevsky, S. and M\"{o}ller, M.},
     TITLE = {Strata of {$k$}-differentials},
   JOURNAL = {Algebr. Geom.},
  FJOURNAL = {Algebraic Geometry},
    VOLUME = {6},
      YEAR = {2019},
    NUMBER = {2},
     PAGES = {196--233},
      ISSN = {2214-2584},
   MRCLASS = {30F30 (14H15 32J05)},
  MRNUMBER = {3914751},
shorthand = {BCGGM2}
}

@article {SauvagetMinimal,
    AUTHOR = {Sauvaget, A.},
     TITLE = {Volumes and {S}iegel--{V}eech constants of
     {$\mathcal{H}(2{g}-2)$} and {H}odge integrals},
   JOURNAL = {Geom. Funct. Anal.},
  FJOURNAL = {Geometric and Functional Analysis},
    VOLUME = {28},
      YEAR = {2018},
    NUMBER = {6},
     PAGES = {1756--1779},
      ISSN = {1016-443X},
}

@book{FS09,
 author = {Flajolet, Philippe and Sedgewick, Robert},
 title = {Analytic combinatorics},
 isbn = {978-0-521-89806-5},
 year = {2009},
 publisher = {Cambridge: Cambridge University Press},
 language = {English},
 zbMATH = {5485323},
 Zbl = {1165.05001}
}

@book {Fulton,
    AUTHOR = {Fulton, W.},
     TITLE = {Intersection theory},
    SERIES = {Ergebnisse der Mathematik und ihrer Grenzgebiete. 3. Folge. A
              Series of Modern Surveys in Mathematics},
    VOLUME = {2},
   EDITION = {Second},
 PUBLISHER = {Springer-Verlag, Berlin},
      YEAR = {1998},
     PAGES = {xiv+470},
}

@article{KontAiry,
 author = {Kontsevich, Maxim},
 title = {Intersection theory on the moduli space of curves and the matrix {Airy} function},
 fjournal = {Communications in Mathematical Physics},
 journal = {Commun. Math. Phys.},
 issn = {0010-3616},
 volume = {147},
 number = {1},
 pages = {1--23},
 year = {1992},
 language = {English},
 doi = {10.1007/BF02099526},
 zbMATH = {95397},
 Zbl = {0756.35081}
}

@article{CMZquasi,
 author = {Chen, Dawei and M{\"o}ller, Martin and Zagier, Don},
 title = {Quasimodularity and large genus limits of {Siegel}-{Veech} constants},
 fjournal = {Journal of the American Mathematical Society},
 journal = {J. Am. Math. Soc.},
 issn = {0894-0347},
 volume = {31},
 number = {4},
 pages = {1059--1163},
 year = {2018},
 language = {English},
 doi = {10.1090/jams/900},
 zbMATH = {6916498},
 Zbl = {1404.32025}
}

@article {CMSZ,
    AUTHOR = {Chen, D. and M\"{o}ller, M. and Sauvaget, A. and
              Zagier, D.},
     TITLE = {Masur-{V}eech volumes and intersection theory on moduli spaces
              of {A}belian differentials},
   JOURNAL = {Invent. Math.},
  FJOURNAL = {Inventiones Mathematicae},
    VOLUME = {222},
    shorthand = {CMSZ20},
      YEAR = {2020},
    NUMBER = {1},
     PAGES = {283--373},
      ISSN = {0020-9910},
   MRCLASS = {14H15},
  MRNUMBER = {4145791},
       DOI = {10.1007/s00222-020-00969-4},
       URL = {https://doi.org/10.1007/s00222-020-00969-4},
}

@article{MirzWKconj,
 author = {Mirzakhani, Maryam},
 title = {Weil-{Petersson} volumes and intersection theory on the moduli space of curves},
 fjournal = {Journal of the American Mathematical Society},
 journal = {J. Am. Math. Soc.},
 issn = {0894-0347},
 volume = {20},
 number = {1},
 pages = {1--23},
 year = {2007},
 language = {English},
 doi = {10.1090/S0894-0347-06-00526-1},
 zbMATH = {5120452},
 Zbl = {1120.32008}
}

@article{KazLando,
 author = {Kazarian, M. E. and Lando, S. K.},
 title = {An algebro-geometric proof of {Witten}'s conjecture},
 fjournal = {Journal of the American Mathematical Society},
 journal = {J. Am. Math. Soc.},
 issn = {0894-0347},
 volume = {20},
 number = {4},
 pages = {1079--1089},
 year = {2007},
 language = {English},
 doi = {10.1090/S0894-0347-07-00566-8},
 zbMATH = {5177854},
 Zbl = {1155.14004}
}

@article{To2,
 author = {Chen, Dawei and Grushevsky, Samuel and Holmes, David and M{\"o}ller, Martin and Schmitt, Johannes},
 title = {A tale of two moduli spaces: logarithmic and multi-scale differentials},
 fjournal = {{\'E}pijournal de G{\'e}om{\'e}trie Alg{\'e}brique. EPIGA},
 journal = {{\'E}pijournal de G{\'e}om. Alg{\'e}br., EPIGA},
 issn = {2491-6765},
 volume = {9},
 pages = {51},
 note = {Id/No 21},
 year = {2025},
 language = {English},
 doi = {10.46298/epiga.2025.11278},
 zbMATH = {8159511}
}

@misc{ChiodoHolmes,
 author = {Chiodo, Alessandro and Holmes, David},
 title = {The {Hodge}-{Double}-{Ramification} conjecture and {Mumford}'s formula on the universal {Picard} stack},
 year = {(2024)},
    eprint = {2407.09086},
     eprinttype ={arXiv},
 url = {https://arxiv.org/abs/2407.09086},
 arXiv = {arXiv:2407.09086}
}

@misc{DGY,
 author = {Duryev, Eduard and Goujard, Elise and Yakovlev, Ivan},
 title = {Volumes of odd strata of quadratic differentials},
 year = {(2025)},
    eprint = {2502.13121},
     eprinttype ={arXiv},
 url = {https://arxiv.org/abs/2502.13121},
 arXiv = {arXiv:2502.13121}
}

@article{JPPZ,
 author = {Janda, F. and Pandharipande, R. and Pixton, A. and Zvonkine, D.},
 title = {Double ramification cycles on the moduli spaces of curves},
 fjournal = {Publications Math{\'e}matiques},
 journal = {Publ. Math., Inst. Hautes {\'E}tud. Sci.},
 issn = {0073-8301},
 volume = {125},
 pages = {221--266},
 year = {2017},
 language = {English},
 doi = {10.1007/s10240-017-0088-x},
 zbMATH = {6766883},
 Zbl = {1370.14029}
}

@article{Chiodo,
 author = {Chiodo, Alessandro},
 title = {Towards an enumerative geometry of the moduli space of twisted curves and {{\(r\)}}th roots},
 fjournal = {Compositio Mathematica},
 journal = {Compos. Math.},
 issn = {0010-437X},
 volume = {144},
 number = {6},
 pages = {1461--1496},
 year = {2008},
 language = {English},
 doi = {10.1112/S0010437X08003709},
 zbMATH = {5382620},
 Zbl = {1166.14018}
}

@article {CMSprincipal,
    AUTHOR = {Chen, Dawei and M\"oller, Martin and Sauvaget, Adrien},
     TITLE = {Masur-{V}eech volumes and intersection theory: the principal
              strata of quadratic differentials},
   JOURNAL = {Duke Math. J.},
  FJOURNAL = {Duke Mathematical Journal},
    VOLUME = {172},
      YEAR = {2023},
    NUMBER = {9},
     PAGES = {1735--1779},
      ISSN = {0012-7094,1547-7398},
   MRCLASS = {32G15},
  MRNUMBER = {4608330},
MRREVIEWER = {Yumin\ Zhong},
       DOI = {10.1215/00127094-2022-0063},
       URL = {https://doi.org/10.1215/00127094-2022-0063},
note = {With an appendix by G. Borot, A. Giacchetto, and D. Lewa\'nski}
}

@article{MarcusWiseLog,
	author = {Marcus, Steffen and Wise, Jonathan},
	doi = {10.1112/plms.12365},
	fjournal = {Proceedings of the London Mathematical Society. Third Series},
	issn = {0024-6115},
	journal = {Proc. Lond. Math. Soc. (3)},
	mrclass = {14D20 (14C17 14D23 14T20)},
	mrnumber = {4133706},
	number = {5},
	pages = {1207--1250},
	title = {Logarithmic compactification of the {A}bel-{J}acobi section},
	url = {https://doi.org/10.1112/plms.12365},
	volume = {121},
	year = {2020}}

@misc{DGZZmeanderhigher,
 author = {Delecroix, Vincent and Goujard, Elise and Zograf, Peter and Zorich, Anton},
 title = {Higher genus meanders and {Masur}-{Veech} volumes},
 year = {(2023)},
     eprint = {2304.02567},
     eprinttype ={arXiv},
 url = {https://arxiv.org/abs/2304.02567},
 arXiv = {arXiv:2304.02567}
}

@article{ADGZZconj,
 author = {Aggarwal, Amol and Delecroix, Vincent and Goujard, {\'E}lise and Zograf, Peter and Zorich, Anton},
 title = {Conjectural large genus asymptotics of {Masur}-{Veech} volumes and of area {Siegel}-{Veech} constants of strata of quadratic differentials},
 fjournal = {Arnold Mathematical Journal},
 journal = {Arnold Math. J.},
 issn = {2199-6792},
 volume = {6},
 number = {2},
 pages = {149--161},
 year = {2020},
 language = {English},
 doi = {10.1007/s40598-020-00139-7},
 zbMATH = {7270221},
 Zbl = {1452.14026}
}

@misc{GYZ,
 author = {Jindong Guo and Di Yang and Don Zagier},
 title = {On uniform large genus asymptotics of {Witten}'s intersection numbers},
 year = {2026},
      eprint = {2603.15233},
     eprinttype ={arXiv},
 url = {https://arxiv.org/abs/2603.15233},
 arXiv = {arXiv:2603.15233}
}

@article{Agg21,
 author = {Aggarwal, Amol},
 title = {Large genus asymptotics for intersection numbers and principal strata volumes of quadratic differentials},
 fjournal = {Inventiones Mathematicae},
 journal = {Invent. Math.},
 issn = {0020-9910},
 volume = {226},
 number = {3},
 pages = {897--1010},
 year = {2021},
 language = {English},
 doi = {10.1007/s00222-021-01059-9},
 zbMATH = {7433733},
 Zbl = {1480.14020}
}

@article{Agg20,
 author = {Aggarwal, Amol},
 title = {Large genus asymptotics for volumes of strata of abelian differentials},
 fjournal = {Journal of the American Mathematical Society},
 journal = {J. Am. Math. Soc.},
 issn = {0894-0347},
 volume = {33},
 number = {4},
 pages = {941--989},
 year = {2020},
 language = {English},
 doi = {10.1090/jams/947},
 zbMATH = {7268735},
 Zbl = {1452.14025}
}

@article{OP06,
 author = {Okounkov, A. and Pandharipande, R.},
 title = {Gromov-{Witten} theory, {Hurwitz} theory, and completed cycles},
 fjournal = {Annals of Mathematics. Second Series},
 journal = {Ann. Math. (2)},
 issn = {0003-486X},
 volume = {163},
 number = {2},
 pages = {517--560},
 year = {2006},
 language = {English},
 doi = {10.4007/annals.2006.163.517},
 zbMATH = {5049020},
 Zbl = {1105.14076}
}

@article{EO01,
 author = {Eskin, Alex and Okounkov, Andrei},
 title = {Asymptotics of numbers of branched coverings of a torus and volumes of moduli spaces of holomorphic differentials},
 fjournal = {Inventiones Mathematicae},
 journal = {Invent. Math.},
 issn = {0020-9910},
 volume = {145},
 number = {1},
 pages = {59--103},
 year = {2001},
 language = {English},
 doi = {10.1007/s002220100142},
 zbMATH = {1655741},
 Zbl = {1019.32014}
}

@article{FWY,
 author = {Fan, Honglu and Wu, Long Ting and You, Fenglong},
 title = {Higher genus relative {Gromov}-{Witten} theory and double ramification cycles},
 fjournal = {Journal of the London Mathematical Society. Second Series},
 journal = {J. Lond. Math. Soc., II. Ser.},
 issn = {0024-6107},
 volume = {103},
 number = {4},
 pages = {1547--1576},
 year = {2021},
 language = {English},
 doi = {10.1112/jlms.12417},
 zbMATH = {7381847},
 Zbl = {1468.14098}
}

@article{Goujardexplicit,
 author = {Goujard, Elise},
 title = {Volumes of strata of moduli spaces of quadratic differentials: getting explicit values},
 fjournal = {Annales de l'Institut Fourier},
 journal = {Ann. Inst. Fourier},
 issn = {0373-0956},
 volume = {66},
 number = {6},
 pages = {2203--2251},
 year = {2016},
 language = {English},
 doi = {10.5802/aif.3062},
 zbMATH = {6679663},
 Zbl = {1368.30020}
}

@incollection{Witten2dgrav,
 author = {Witten, Edward},
 title = {Two-dimensional gravity and intersection theory on moduli space},
 booktitle = {Surveys in differential geometry. Vol. I: Cambridge, MA, USA, April 27-29, 1990},
 isbn = {0-8218-0168-6},
 pages = {243--310},
 year = {1991},
 publisher = {AMS},
 language = {English},
 zbMATH = {65525},
 Zbl = {0757.53049}
}

@article{SauvagetLarge,
 author = {Sauvaget, Adrien},
 title = {The large genus asymptotic expansion of {Masur}-{Veech} volumes},
 fjournal = {IMRN. International Mathematics Research Notices},
 journal = {Int. Math. Res. Not.},
 issn = {1073-7928},
 volume = {2021},
 number = {20},
 pages = {15894--15910},
 year = {2021},
 language = {English},
 doi = {10.1093/imrn/rnz276},
 zbMATH = {7456020},
 Zbl = {1486.30116}
}

@incollection{BV,
 author = {Berline, Nicole and Vergne, Mich{\`e}le},
 title = {Analytic continuation of a parametric polytope and wall-crossing},
 booktitle = {Configuration spaces. Geometry, combinatorics and topology},
 isbn = {978-88-7642-430-4; 978-88-7642-431-1},
 pages = {111--172},
 year = {2012},
 publisher = {Pisa: Edizioni della Normale},
 language = {English},
 zbMATH = {6154233},
 Zbl = {1303.52003}
}

@article{L88,
  author  = {Jim Lawrence},
  title   = {Valuations and polarity},
  journal = {Discrete \& Computational Geometry},
  volume  = {3},
  pages   = {307--324},
  year    = {1988},
  doi     = {10.1007/BF02187915}
}

@book{Sch86,
  author    = {Alexander Schrijver},
  title     = {Theory of Linear and Integer Programming},
  publisher = {John Wiley \& Sons},
  year      = {1986}
}

@article{CJM,
 author = {Cavalieri, Renzo and Johnson, Paul and Markwig, Hannah},
 title = {Wall crossings for double {Hurwitz} numbers},
 fjournal = {Advances in Mathematics},
 journal = {Adv. Math.},
 issn = {0001-8708},
 volume = {228},
 number = {4},
 pages = {1894--1937},
 year = {2011},
 language = {English},
 doi = {10.1016/j.aim.2011.06.021},
 zbMATH = {5965607},
 Zbl = {1231.14023}
}

@article{YZZ,
 author = {Yang, Di and Zagier, Don and Zhang, Youjin},
 title = {Masur-{Veech} volumes of quadratic differentials and their asymptotics},
 fjournal = {Journal of Geometry and Physics},
 journal = {J. Geom. Phys.},
 issn = {0393-0440},
 volume = {158},
 pages = {12},
 note = {Id/No 103870},
 year = {2020},
 language = {English},
 doi = {10.1016/j.geomphys.2020.103870},
 zbMATH = {7264829},
 Zbl = {1452.14034}
}

@misc{SauVirt,
 author = {Adrien Sauvaget},
 title = {Virtual volumes of strata of meromorphic differentials with simple poles},
 year = {2025},
     Eprint = {2512.20819},
Eprinttype = {arxiv},
 url = {https://arxiv.org/abs/2512.20819},
 arXiv = {arXiv:2512.20819}
}

@article{GSV,
 author = {Gibbons, J. and Stokes, A. and Veselov, A. P.},
 title = {Delay {Painlev{\'e}}-{I} equation, associated polynomials and {Masur}-{Veech} volumes},
 fjournal = {Journal of Geometry and Physics},
 journal = {J. Geom. Phys.},
 issn = {0393-0440},
 volume = {202},
 pages = {24},
 note = {Id/No 105225},
 year = {2024},
 language = {English},
 doi = {10.1016/j.geomphys.2024.105225},
 zbMATH = {7873698},
 Zbl = {1545.37053}
}

\end{document}